\documentclass[10pt]{amsart}
\usepackage[matrix,arrow]{xy}
\usepackage{amssymb}
\usepackage{amsmath}
\usepackage{amsfonts}
\usepackage{epsfig}
\usepackage{color}
\usepackage{epstopdf}
\usepackage{graphicx}
\usepackage{amsthm}
\usepackage{enumerate}
\usepackage[mathscr]{eucal}
\usepackage{verbatim}
\usepackage{bm}
\usepackage{mathtools}

\makeatletter
\g@addto@macro\bfseries{\boldmath}
\makeatother

\usepackage[bookmarks=true,hyperindex,pdftex,colorlinks,citecolor=blue,
linkcolor=blue,urlcolor=blue]{hyperref}
\usepackage{tikz}
\usetikzlibrary{matrix,arrows.meta,calc}
\definecolor{cA}{RGB}{0,114,178}
\definecolor{cB}{RGB}{213,94,0}
\definecolor{cG}{RGB}{107,107,107}

\usepackage{orcidlink}

\numberwithin{equation}{section}

\newtheorem{theorem}{Theorem}[section]
\newtheorem{lemma}[theorem]{Lemma}
\newtheorem{proposition}[theorem]{Proposition}
\newtheorem{corollary}[theorem]{Corollary}

\theoremstyle{remark}
\newtheorem{remark}[theorem]{Remark}
\theoremstyle{definition}

\newcommand{\dist}{\operatorname{dist}}
\newcommand{\co}{\mathrm{conv}}

\newcommand{\ip}[2]{\left\langle #1,#2\right\rangle}
\newcommand{\N}{\mathbb{N}}

\newcommand{\R}{\mathbb{R}}

\newcommand{\cD}{\overline{\mathbb{D}}}

\newcommand{\sgn}{\operatorname{sign}}

\newcommand{\spn}{\operatorname{span}}
\newcommand{\re}{\operatorname{Re}}
\newcommand{\im}{\operatorname{Im}}

\newcommand{\C}{\mathbb{C}}
\newcommand{\T}{\mathbb{T}}

\newcommand{\Pol}{\mathcal{P}}
\newcommand{\linf}[1]{\ell_\infty^{#1}}
\newcommand{\ct}{c_{\mathrm t}}
\newcommand{\cb}{c_{\mathrm b}}
\newcommand{\normT}[1]{\left\|#1\right\|_{\mathrm T}}
\newcommand{\normB}[1]{\left\|#1\right\|_{\mathrm B}}
\newcommand{\Cl}{\operatorname{Cl}_2}
\newcommand{\eps}{\varepsilon}

\newcommand{\tP}{\widetilde P}
\newcommand{\calA}{\mathcal{A}}
\newcommand{\mE}{m_{n,E}}
\newcommand{\bhd}{H_{\R,\infty}}
\title[Asymptotic behavior of complexified polynomials on real Banach spaces]
{Asymptotic behavior of complexified polynomials on real Banach spaces}

\author[G. A. Mu\~noz-Fern\'andez]{Gustavo A. Mu\~noz-Fern\'andez\orcidlink{0000-0002-8256-8569}}
\address[G. A. Muñoz-Fernández]{Instituto de Matem\'atica Interdisciplinar (IMI), Facultad de Ciencias Matem\'{a}ticas, Plaza de Ciencias 3, Universidad Complutense de Madrid, Madrid, 28040, Spain.
\newline
\href{https://orcid.org/0000-0002-8256-8569}{ORCID: \texttt{0000-0002-8256-8569} }}
\email{\texttt{gustavo@ucm.es}}

\author[D.~L.~Rodríguez-Vidanes]{Daniel L.\ Rodríguez-Vidanes\orcidlink{0000-0002-1016-096X}}
\address[D. L. Rodríguez-Vidanes]{Grupo de Investigación de Análisis Matemático y Aplicaciones (AMA), Departamento de Matemática Aplicada a la Ingeniería Industrial, Escuela Técnica Superior de Ingeniería y Diseño Industrial, Universidad Politécnica de Madrid, Ronda de Valencia 3, Madrid, 28012, Spain
\newline
\href{https://orcid.org/0000-0002-1016-096X}{ORCID: \texttt{0000-0002-1016-096X} }}
\email{\texttt{dl.rodriguez.vidanes@upm.es}}



\begin{document}
	
\begin{abstract}
For a real Banach space $E$ with complexification $\widetilde E=E\oplus iE$, we study how much the modulus of a real homogeneous polynomial of norm one can grow when it is extended to $\widetilde E$, as the degree tends to infinity. We show that, at each point $z=x+iy\in\widetilde E$, the exponential growth rate is the geometric mean of $2\|x\cos t+y\sin t\|$ over $t\in[0,\pi]$, that is, the geometric mean width of a planar convex body associated with $z$. This yields the asymptotic complexification constant of every reasonable complexification norm. For the Taylor norm, the smallest of them, the constant is $2$ in every infinite-dimensional space and, in finite dimensions, exactly in the spaces containing an isometric copy of the Euclidean plane; on $\ell_1^d$ and $\linf{d}$ it is $\beta_d=\exp\bigl(\frac d\pi\Cl(\pi-\frac\pi d)\bigr)$, where $\Cl$ is Clausen's function. Consequently, $\beta_d$ is the exponential growth rate of the optimal constants of the real polynomial Bohnenblust--Hille inequality in $d$ variables; for $d=2$ it equals $e^{2G/\pi}\approx1.7916$, where $G$ is Catalan's constant, and we construct an explicit asymptotically extremal sequence. For the Bochnak norm, the largest reasonable norm, the constant is at most $4/\pi$, with equality exactly for non-superreflexive spaces, and it is $1$ exactly for Hilbert spaces. On $\ell_1^d$ and $\linf{d}$ it equals $\gamma_d=\beta_d/(d\sin\frac{\pi}{2d})$, the largest possible value among $d$-dimensional spaces, which is also their asymptotic polarization constant. Finally, the constant of analyticity of a real Banach space is the reciprocal of a two-term version of its Bochnak constant. Hence, it lies between $\sqrt2\,e^{-2G/\pi}\approx0.7893$ and $1$, with equality exactly for the spaces containing almost isometric copies of $\ell_1^2$ and for Hilbert spaces, respectively.
\end{abstract}

\maketitle

%%%%%%%%%%%%%%%%%%%%%%%%%%%%%
%%%%%%%%%%%%%%%%%%%%%%%%%%%%%
%%%%%%%%%%%%%%%%%%%%%%%%%%%%%
%%%%%%%%%%%%%%%%%%%%%%%%%%%%%
%%%%%%%%%%%%%%%%%%%%%%%%%%%%%

\begin{center}
\begin{minipage}{.8\textwidth}
  \centering
\parskip=0ex
    \tableofcontents
\end{minipage}
\end{center}

%%%%%%%%%%%%%%%%%%%%%%%%%%%%%
%%%%%%%%%%%%%%%%%%%%%%%%%%%%%
%%%%%%%%%%%%%%%%%%%%%%%%%%%%%
%%%%%%%%%%%%%%%%%%%%%%%%%%%%%
%%%%%%%%%%%%%%%%%%%%%%%%%%%%%

\section{Introduction}\label{sec:intro}

If $E$ is a normed space we say that $P:E\rightarrow {\mathbb K}$ (here ${\mathbb K}={\mathbb R}$ or ${\mathbb C}$) is a homogeneous polynomial of degree $n$ on $E$ if there exists an $n$-multilinear mapping $L:E^n\rightarrow {\mathbb K}$ such that
    $$
    P(x)=L(x,\ldots,x)
    $$
for every $x\in E$. In that case it is customary to write $P={\widehat L}$. We will denote the space of continuous $n$-homogeneous polynomials on $E$, the space of continuous $n$-linear forms on $E$ and the space of continuous symmetric $n$-linear forms on $E$, respectively, as ${\mathcal P}(^nE)$, ${\mathcal L}(^nE)$ and ${\mathcal L}^s(^nE)$.

Many results on polynomials and holomorphic mappings depend on techniques that are specific to complex scalars, and the standard way to make them available on a real Banach space $E$ is to pass to its complexification $\widetilde E:=E\oplus iE$. On the algebraic level there is nothing to choose: $\widetilde E$ is unique up to isomorphism, and multilinear forms and polynomials extend to it in only one way. Indeed, every continuous $n$-linear form $L$ on $E$ has a unique complex $n$-linear extension $\widetilde L$ to $\widetilde E$, namely
\[
\widetilde L(x_1^0+ix_1^1,\ldots,x_n^0+ix_n^1):=\sum_{\eps_1,\ldots,\eps_n\in\{0,1\}}i^{\eps_1+\cdots+\eps_n}L(x_1^{\eps_1},\ldots,x_n^{\eps_n}),
\]
for $x_k^0,x_k^1\in E$, as observed by Bochnak and Siciak; see~\cite[Theorem~3]{BochnakSiciak} and~\cite[Section~3]{MST}. Consequently, if $P$ is a continuous $n$-homogeneous polynomial on $E$ and $L$ is its \emph{polar}, that is, the unique continuous symmetric $n$-linear form on $E$ such that $P(x)=L(x,\ldots,x)$ for every $x\in E$, then $\tP(z)=\widetilde L(z,\ldots,z)$ is the unique complex $n$-homogeneous polynomial on $\widetilde E$ that extends $P$. Explicitly,
\[
\tP(x+iy)=\sum_{k=0}^n\binom nk i^k\,L(\underbrace{x,\ldots,x}_{n-k},\underbrace{y,\ldots,y}_{k}),
\]
for $x,y\in E$, see also~\cite[p.~313]{Taylor}. If $E=\R^N$, this is simply the polynomial $P(x_1+iy_1,\ldots,x_N+iy_N)$ in $N$ complex variables.

The analytic side is less canonical. For classical spaces such as $C(K)$ and $L_p(\mu)$ the lattice structure determines a norm on $\widetilde E$, but a general real Banach space carries no distinguished one, and different norms have been used by different authors, among them Taylor~\cite{Taylor}, Alexiewicz and Orlicz~\cite{AO}, Bochnak~\cite{Bochnak}, and Lindenstrauss and Tzafriri~\cite{LT}. A unified treatment was given by Sarantopoulos, Tonge and the first author~\cite{MST}, whose framework we adopt.

A complex norm $\|\cdot\|_\nu$ on $\widetilde E$ is called \emph{reasonable} if $\|x\|_\nu=\|x\|$ for every $x\in E$ and $\|x+iy\|_\nu=\|x-iy\|_\nu$ for all $x,y\in E$. There are infinitely many reasonable norms on $\widetilde E$. They are all equivalent, and two of them are singled out by an extremal property. The smallest one is the Taylor norm
\[
\normT{x+iy}:=\sup_{t\in\R}\|x\cos t+y\sin t\|,
\]
and every reasonable norm satisfies $\normT{\cdot}\leq\|\cdot\|_\nu\leq2\normT{\cdot}$~\cite[Proposition~3]{MST}. The largest one is the Bochnak norm $\normB{\cdot}$, whose closed unit ball is the closed complex absolutely convex hull of the closed unit ball of $E$; indeed, a reasonable norm is at most one on the closed unit ball of $E$, hence on that hull. If $\widetilde E$ is identified with $E\otimes\ell_2^2$, then the reasonable norms are reasonable crossnorms, and the Taylor and Bochnak norms are the injective and the projective tensor norms, respectively~\cite[Propositions~8 and~10 and p.~12]{MST}. The Taylor norm gives the usual complex $C(K)$ spaces and the Bochnak norm the usual complex $L_1(\mu)$ spaces, and the constant $2$ above is attained by the Bochnak norm on the Euclidean plane~\cite[pp.~6 and~12]{MST}. Neither norm is suited to all purposes. For instance, the Taylor complexification respects subspaces but not quotients, whereas for the Bochnak complexification it is the other way around~\cite[pp.~14--15]{MST}.

The norm of the extension $\tP$ depends on the choice of $\|\cdot\|_\nu$, since $\|\tP\|_\nu=\sup_{\|z\|_\nu\leq1}|\tP(z)|$. One always has $\|P\|\leq\|\tP\|_\nu$, and equality is the exception~\cite[Section~3]{MST}. How much can the norm of a real homogeneous polynomial increase when its variables are allowed to take complex values? The answer is measured by the constants
\[
c_\nu(n,E):=\sup_{\|P\|\leq1}\|\tP\|_\nu,
\]
where the supremum is taken over the $n$-homogeneous polynomials on $E$, and by their exponential rate
    $$
    c_\nu(E)=\lim_{n\to\infty}c_\nu(n,E)^{1/n},
    $$ 
see~\cite{Rodriguez}. The norm $\|\cdot\|_\nu$ enters only through its unit ball, and a larger norm has a smaller unit ball. Hence the Taylor norm, which has the largest unit ball among the reasonable norms, produces the largest possible increase, and the Bochnak norm, which has the smallest one, produces the smallest:
    \begin{equation}\label{equ:orderreasonable}
        \cb(n,E)\le c_\nu(n,E)\le\ct(n,E).
    \end{equation}
for every reasonable norm $\|\cdot\|_\nu$, where the subscripts $\mathrm t$ and $\mathrm b$ refer to the Taylor and Bochnak norms. Thus these two constants bracket what can happen for any reasonable complexification, and they are partially the subject of this paper.

Taylor~\cite{Taylor} initiated the study of this question. For the Taylor norm, Sarantopoulos, Tonge and the first author~\cite[Proposition~18 and Example~1]{MST} proved that the norm increases by a factor of at most $2^{n-1}$ in degree $n$ and that this bound is sharp on the Euclidean plane. Rodr\'iguez~\cite{Rodriguez} studied the dependence of the optimal factor on the underlying space and on the complexification norm.

We first fix the point of evaluation. If $z=x+iy$, the norm of the real polynomial controls its complexification at $z$ through the ellipse parametrized by $x\cos t+y\sin t$. Theorem~\ref{thm:point} shows that the logarithmic average of the norm along this ellipse determines the exact exponential rate. In particular, passage to the real subspace spanned by $x$ and $y$ preserves the rate, even when there is no norm-one projection onto that subspace.

For the unit ball of a real normed plane, Baran~\cite[Theorem~2.1]{Baran} obtained a Poisson integral formula for the homogeneous extremal function. The difficulty in higher dimensions is that a polynomial on a plane need not extend to the ambient space with the same norm. We show that the logarithmic average is plurisubharmonic on the complexification of each finite-dimensional cube. The key step is the identity~\eqref{eq:positivity} in Lemma~\ref{lem:psh}. Siciak's homogeneous extremal theorem and a finite-dimensional approximation then give the result for arbitrary real Banach spaces.

One motivation comes from the polynomial Bohnenblust--Hille inequality. Campos et al.~\cite{CJMPS} obtained the exponential rate $2$ over the reals when the number of variables is unrestricted. Jim\'enez-Rodr\'iguez, Murillo-Arcila, Seoane-Sep\'ulveda and the first author~\cite[Section~3]{JMMS} asked whether two variables already give this rate. We compute the rate for every fixed number of variables in Theorem~\ref{thm:BH}. It increases strictly to $2$ and is approximately $1.79162$ in two variables.

At the other extreme, Section~\ref{sec:Bochnak} deals with the Bochnak norm. Here the exponential rate never exceeds $4/\pi$, whatever the space, and it equals $4/\pi$ exactly when $E$ is not superreflexive (Theorem~\ref{thm:Bochnak-superreflexive}). We compute it for $\ell_1^d$ and $\linf{d}$ (Theorem~\ref{thm:bochnak}), show that these values are the largest possible in dimension $d$ (Theorem~\ref{thm:Bochnak-dimension}), and prove that the rate is one, that is, there is no exponential increase at all, precisely for Hilbert spaces (Theorem~\ref{thm:Bochnak-Hilbert}).

A further motivation is the radius of analyticity of power series. Let $f=\sum_{n=0}^\infty P_n$ be a power series about the origin on a Banach space $E$, where each $P_n$ is a continuous $n$-homogeneous polynomial, and assume that its radius of uniform convergence is $R(f,0)=1$. For $\|a\|<1$, let $R(f,a)$ be the radius of uniform convergence of the Taylor series of $f$ at $a$. If $E$ is a complex Banach space, the Cauchy integral formula gives $R(f,a)\geq1-\|a\|$, so that $f$ is analytic, with uniformly convergent Taylor series, as far as the unit ball allows: the radius of analyticity of $f$ coincides with its radius of uniform convergence. The same is true for real Hilbert spaces, as a consequence of Banach's theorem~\cite{Banach} that on such a space a polynomial and its polar have the same norm; see~\cite{PS}. On a general real Banach space the Cauchy integral formula is not available, and the problem is to determine how much of the unit ball may be lost, that is, to find the largest constant $\calA(E)$ such that
\[
\|a\|+R(f,a)\geq\calA(E)
\]
for all such $f$ and $a$. This is the \emph{constant of analyticity} of $E$; see Section~\ref{sec:analyticity} for the precise definitions.

This formulation is equivalent to the one in terms of the radius of analyticity used in~\cite{PS}. There, a power series $f$ as above is said to be \emph{fully analytic} in the open ball $rB$ of radius $r\leq1$ centered at the origin if, for every $a\in rB$, the Taylor series of $f$ at $a$ converges uniformly on every closed ball centered at $a$ and contained in $rB$, and the \emph{radius of analyticity} $\rho_A(f)$ is the largest such $r$. The closed balls in question are those of radius $s<r-\|a\|$, so $f$ is fully analytic in $rB$ if and only if $R(f,a)\geq r-\|a\|$ for every $\|a\|<r$. Since the inequality $\|a\|+R(f,a)\geq r$ is trivial when $r\leq\|a\|<1$, we conclude that
\[
\rho_A(f)=\inf_{\|a\|<1}\bigl(\|a\|+R(f,a)\bigr),
\]
which is the quantity $R_{\mathrm A}(f,0)$ of Section~\ref{sec:analyticity} and of~\cite{Rodriguez-anal}, where both descriptions are given. Hence, $\calA(E)$ is the infimum of the radii of analyticity of the power series on $E$ with unit radius of uniform convergence, and, by homogeneity, an estimate $\rho_A\geq c\rho$ between the radius of analyticity and the radius of uniform convergence $\rho$, valid for all power series on $E$, is the same as $\calA(E)\geq c$.

Whether $\calA(E)=1$ for every real Banach space $E$ was a long-standing question; see~\cite[Problem~1.177]{HJ} and~\cite{Rodriguez-anal}. The constant of analyticity itself goes back to~\cite{BRS,Nguyen}. As for lower bounds, Taylor~\cite{Taylor} showed that $\calA(E)\geq1/(e\sqrt2)$ (see~\cite{Rodriguez-anal}), the estimate $\calA(E)\geq1/e$ can be found in~\cite{Chae}, and complexification improves it to $1/2$~\cite{MST,PS}. Nguyen~\cite{Nguyen} obtained $1/\sqrt e$ by means of Hoeffding's inequality, and Papadiamantis and Sarantopoulos~\cite{PS} and, independently, H\'ajek and Johanis~\cite{HJ} proved that $\calA(E)\geq1/\sqrt2$ for every real Banach space $E$. On the other hand, Boyd, Ryan and Snigireva~\cite{BRS} showed that $\calA(\ell_1)\leq\calA(E)$ for every real Banach space $E$, as recalled in~\cite{Rodriguez-anal}, so that $\ell_1$ is the worst case. Rodr\'iguez~\cite[Theorem~2.1]{Rodriguez-anal} then answered the question in the negative by proving that
\[
\frac1{\cb(\ell_1^2)}\leq\calA(\ell_1^2)\leq\frac12+\frac1{2\cb(\ell_1^2)}<1,
\]
which was the first nontrivial upper bound for a constant of analyticity. He also pointed out that his method would give $\calA(\ell_1^2)=1/\cb(\ell_1^2)$ under an additional assumption on the polynomials involved.

In Theorem~\ref{thm:analyticity}, we prove that $\calA(E)$ is the reciprocal of a two-term version of the Bochnak complexification constant. In particular, $\calA(\ell_1^2)=1/\cb(\ell_1^2)=\sqrt2\,e^{-2G/\pi}$, so the lower bound in the preceding display is the exact value. More generally,
\[
0.7893\approx\sqrt2\,e^{-2G/\pi}\leq\calA(E)\leq1
\]
for every real Banach space $E$. Both bounds are sharp: the lower one is attained exactly by the spaces containing almost isometric copies of $\ell_1^2$, among them $\ell_1^d$ and $\linf{d}$ for $d\geq2$, $\ell_1$, $\ell_\infty$ and $c_0$, and the upper one exactly by the Hilbert spaces.

%%%%%%%%%%%%%%%%%%%%%%%%%%%%%
%%%%%%%%%%%%%%%%%%%%%%%%%%%%%
%%%%%%%%%%%%%%%%%%%%%%%%%%%%%
%%%%%%%%%%%%%%%%%%%%%%%%%%%%%
%%%%%%%%%%%%%%%%%%%%%%%%%%%%%

\section{Preliminaries}\label{sec:pre}

For the rest of the paper, we denote  the closed unit ball of a Banach space $E$ by $B_E$, whereas $S_E$ represents the unit sphere of $E$. We will also denote by $E^*$ the topological dual of $E$.

For $z=x+iy\in \widetilde E$, define
    $$
    \mE(z) := \sup\{|\tP(z)| \colon P\in\Pol({}^nE),\ \|P\|\le1\}
    $$
and
    $$
    U_E(z) := \frac1\pi\int_0^\pi \log(2\|x\cos t+y\sin t\|)\,dt = \log 2+\frac1\pi\int_0^\pi \log\|x\cos t+y\sin t\|\,dt.
    $$
We take the convention that $\log 0=-\infty$ and $e^{-\infty}=0$. Note that for each $z\in \widetilde E$ with $\|z\|_\nu\leq 1$, we have $c_\nu(n,E)\geq m_{n,E}(z)$.

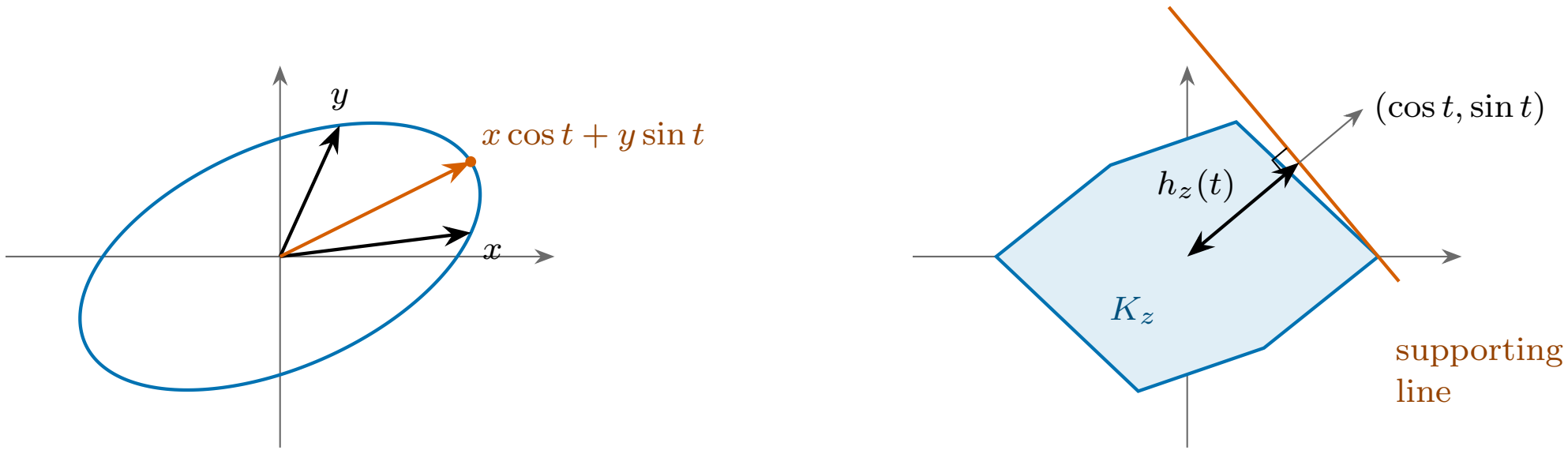
\begin{figure}[ht]
\centering
\begin{tikzpicture}[>=Stealth,font=\footnotesize]
\begin{scope}
  \draw[cG,->] (-2.3,0)--(2.3,0);
  \draw[cG,->] (0,-1.6)--(0,1.6);
  \draw[cA,thick,domain=0:360,samples=120,smooth,variable=\t]
     plot ({1.6*cos(\t)+0.5*sin(\t)},{0.2*cos(\t)+1.1*sin(\t)});
  \draw[->,thick] (0,0)--(1.6,0.2) node[below right=-1pt]{$x$};
  \draw[->,thick] (0,0)--(0.5,1.1) node[above]{$y$};
  \coordinate (W) at ({1.6*cos(35)+0.5*sin(35)},{0.2*cos(35)+1.1*sin(35)});
  \draw[->,cB,thick] (0,0)--(W);
  \fill[cB] (W) circle (1.3pt) node[above right=-1pt,cB!70!black]{$x\cos t+y\sin t$};
  \node[align=center] at (0,-2.1) {The curve $t\mapsto x\cos t+y\sin t$ in $\operatorname{span}_\R\{x,y\}$;\\ $h_z(t)$ is the norm in $E$ of the marked point.};
\end{scope}
\begin{scope}[xshift=7.6cm]
  \draw[cG,->] (-2.3,0)--(2.3,0);
  \draw[cG,->] (0,-1.6)--(0,1.6);
  \coordinate (z1) at (0:1.6); \coordinate (z2) at (70:1.2); \coordinate (z3) at (130:1.0);
  \draw[cA,thick,fill=cA!12] (z1)--(z2)--(z3)--($-1*(z1)$)--($-1*(z2)$)--($-1*(z3)$)--cycle;
  \node[cA!70!black] at (-0.45,-0.45) {$K_z$};
  \pgfmathsetmacro{\h}{1.6*cos(40)}
  \draw[cB,thick] ($(40:\h)+(130:1.7)$)--($(40:\h)+(-50:1.3)$);
  \draw[<->,thick] (0,0)--(40:\h) node[midway,above left=-2pt]{$h_z(t)$};
  \draw[->,cG] (40:\h)--(40:\h+0.7) node[right=-1pt,black]{$(\cos t,\sin t)$};
  \draw (40:\h) ++(130:0.16) -- ++(220:0.16) -- ++(310:0.16);
  \node[cB!70!black,align=left] at (2.45,-0.95) {supporting\\ line};
  \node[align=center] at (0,-2.1) {$h_z$ is the support function of $K_z$.};
\end{scope}
\end{tikzpicture}
\caption{The function $h_z$ for $z=x+iy$. Left: $h_z(t)$ is the norm of the point $x\cos t+y\sin t$. Right: the planar convex body $K_z$ of Remark~\ref{rem:Bochnak-geometric}, whose support function is $h_z$.}\label{fig:Bochnak-geometric}
\end{figure}

Let us give a geometric interpretation of $U_E$. For $z=x+iy\in\widetilde E$, put 
    $$
    h_z(t):=\|x\cos t+y\sin t\|.
    $$
Observe that the map $t\mapsto x\cos t+y\sin t$ from $\R$ to $E$ parametrizes the boundary of an ellipse centered at the origin in the plane $\operatorname{span}_{\mathbb R}\{x,y\}$ and $h_z(t)$ gives us the distance to the origin of the boundary points of the ellipse. Now consider the set
    \[
    K_z:=\{(f(x),f(y))\colon f\in B_{E^*}\}\subseteq\R^2
    \]
which is compact, convex and centrally symmetric, and by the Hahn--Banach theorem
    \[
    \max_{v\in K_z}\ip{v}{(\cos t,\sin t)}=\sup_{f\in B_{E^*}}f(x\cos t+y\sin t)=h_z(t).
    \]
Then $h_z$ is the support function of $K_z$. Geometrically, $h_z(t)$ is the distance from the origin to the supporting line of $K_z$ with outer normal $(\cos t,\sin t)$; see Figure~\ref{fig:Bochnak-geometric} and~\cite[Section~1.7]{Schneider}. Since $K_z$ is centrally symmetric, its width in this direction, that is, the distance $h_z(t)+h_z(t+\pi)$ between its two supporting lines perpendicular to $(\cos t,\sin t)$, is $2h_z(t)$ (see~\cite[Section~2]{GuanNi} for the width function). Hence,
    \begin{equation}\label{equ:gmw}
    \overline w_{\mathrm g}(K_z):=\exp\Bigl(\frac1\pi\int_0^\pi\log\bigl(2h_z(t)\bigr)\,dt\Bigr)=e^{U_E(z)},
\end{equation}
where $\overline w_{\mathrm g}(K_z)$ denotes the geometric mean width of $K_z$ (for geometric means of functions, see the classical reference~\cite[Chapter~VI]{HLP}). Equivalently, $U_E(z)=\log2+\mathcal E(K_z)$, where $\mathcal E$ is the entropy of Firey~\cite{Firey} and Guan--Ni~\cite{GuanNi}.    

To conclude this section, we provide the following lemma.

\begin{lemma}\label{lem:continuity-U}
Let $E$ be a real Banach space. Then $e^{U_E}$ is continuous on
$\widetilde E$, and $U_E$ is continuous on
$\widetilde E\setminus\{0\}$. Moreover, for every
$f\in S_{E^*}$ and $z\in\widetilde E$, we have
    \begin{equation}\label{eq:funcbound}
        U_E(z)\ge\log|\widetilde f(z)|.
    \end{equation}
Furthermore, for all $z\in \widetilde E$, $\lambda\in\C$ and $x\in E$, we have
    \begin{equation}\label{eq:hom}
        e^{U_E(\lambda z)}=|\lambda|e^{U_E(z)} \qquad \text{and} \qquad
        \qquad e^{U_E(x)}=\|x\|.
    \end{equation}
\end{lemma}

\begin{proof}
Equation \ref{eq:hom} is a simple consequence of a change of variable and the identity $\int_0^\pi\log|\cos t|\,dt=-\pi\log2$. 

Let $z=x+iy\in \widetilde E$. Let us show that $U_E$ is upper semicontinuous. Let $z_j=x_j+iy_j\to z$. For every $t\in[0,\pi]$, we have
    \[
    \log\|x_j\cos t+y_j\sin t\| \longrightarrow \log\|x\cos t+y\sin t\|.
    \]
Since $(x_j)_{j=1}^\infty$ and $(y_j)_{j=1}^\infty$ are bounded, the integrands on the left are bounded above uniformly in $j$ and $t$. The reverse Fatou inequality therefore gives
    \[
    \limsup_{j\to\infty}U_E(z_j)\le U_E(z).
    \]

Assume that $x$ and $y$ are linearly independent. Then $\|x\cos t+y\sin t\|>0$ for every $t\in[0,\pi]$. If $z_j\to z$, the integrands defining $U_E(z_j)$ converge uniformly to the integrand defining $U_E(z)$. Thus $U_E$ is continuous at $z$.

Now assume that $z\ne0$ and $x,y$ are linearly dependent. Write $z=\lambda x_0$, where $x_0\in E\setminus\{0\}$ and $\lambda\in \C\setminus \{0\}$, and choose $f\in S_{E^*}$ such that $f(x_0)=\|x_0\|$ by Hahn--Banach theorem. For every $w=u+iv\in\widetilde E$, the inequality $|f(u\cos t+v\sin t)|\le\|u\cos t+v\sin t\|$ and $\int_0^\pi\log|\cos t|\,dt=-\pi\log 2$ give
    \[
    U_E(w)\ge\log|\widetilde f(w)|.
    \]
At $w=z$, equality holds as $|\widetilde f(z)|=|\lambda|\|x_0\|=e^{U_E(z)}$ by \eqref{eq:hom}. Since $\widetilde f(z)\ne0$, the function $\log|\widetilde f|$ is continuous near $z$. Hence,
    \[
    \liminf_{\xi\to z}U_E(\xi)
    \ge\log|\widetilde f(z)|=U_E(z).
    \]
Together with upper semicontinuity, this proves continuity at all $z\in \widetilde E\setminus \{0\}$.

Finally, $e^{U_E(0)}=0$, and the definition of $U_E$ gives $0\le e^{U_E(x+iy)} \le 2\bigl(\|x\|+\|y\|\bigr)$. Thus $e^{U_E}$ is continuous at the origin as well.
\end{proof}

%%%%%%%%%%%%%%%%%%%%%%%%%%%%%
%%%%%%%%%%%%%%%%%%%%%%%%%%%%%
%%%%%%%%%%%%%%%%%%%%%%%%%%%%%
%%%%%%%%%%%%%%%%%%%%%%%%%%%%%
%%%%%%%%%%%%%%%%%%%%%%%%%%%%%

\section{Pointwise growth of complexified polynomials}\label{sec:point}

The main goal of this section is to prove the following theorem, which determines the exponential growth of complexified homogeneous polynomials at each point of the complexification of a real Banach space. More precisely, we show that this growth is given by $\overline w_{\mathrm g}(K_z)=e^{U_E(z)}$ (see \eqref{equ:gmw}). Consequently, we obtain a formula for the asymptotic complexification constant associated with any reasonable norm. This result is central to the paper and will be used to prove the main results of the subsequent sections on Taylor and Bochnak complexification constants, the polynomial Bohnenblust–Hille inequality, and the constant of analyticity.

\begin{theorem}\label{thm:point}
For every nonzero real Banach space $E$ and $z\in\widetilde E$, we have
\begin{equation}\label{eq:point}
    \lim_{n\to\infty}\mE(z)^{1/n}
    =\sup_{n\ge1}\mE(z)^{1/n}=\overline w_{\mathrm g}(K_z).
\end{equation}
The same formula holds if the suprema defining $\mE$ are restricted to polynomials depending on finitely many continuous linear functionals. For every reasonable norm $\|\cdot\|_\nu$, we have
\begin{equation}\label{eq:constants}
    c_\nu(E)=\sup_{n\ge1}c_\nu(n,E)^{1/n}
    =\sup_{\|z\|_\nu\le1}\overline w_{\mathrm g}(K_z).
\end{equation}
\end{theorem}

We will use the following lemma to prove the lower estimate in~\eqref{eq:point}.

\begin{lemma}\label{lem:psh}
The function $U_{\ell_\infty^d}$ is plurisubharmonic on $\C^d$.
\end{lemma}

\begin{proof}
For each $m\in \N$, let $E_m:=(\R^d,N_m)$, where
    \[
    N_m(v)=\|v\|_{2m}+\frac1m\|v\|_2.
    \]
for all $v\in \R^d$. We will first prove that $U_{E_m}$ is plurisubharmonic on $\C^d$ and then
pass to the limit as $m\to\infty$.

Fix $m\in \N$. Since $2m$ is even, $N_m$ is of class $C^2$ on $\R^d\setminus\{0\}$. Moreover,
    \begin{equation}\label{eq:transverse}
        D^2N_m(w)[r,r]>0,
    \end{equation}
for every $w\in\R^d\setminus\{0\}$ and $r\in\R^d\setminus\R w$. Indeed, the Hessian of $\|\cdot\|_{2m}$ is positive semidefinite by
convexity. For the Euclidean summand, we have that $D^2\|\cdot\|_2(w)[r,r] = g''(0)$, where $g(t):=\|w+tr\|_2$. Since $g(t)^2=\|w\|_2^2+2t\langle w,r\rangle+t^2\|r\|_2^2$, then $g(t)g'(t)=\langle w,r\rangle+t\|r\|_2^2$ and $g'(t)^2+g(t)g''(t)=\|r\|_2^2$. Hence, it is easy to show now that 
    \[
    D^2\|\cdot\|_2(w)[r,r]
    =\frac{\|w\|_2^2\|r\|_2^2-\langle w,r\rangle^2}{\|w\|_2^3}>0,
    \]
for every $r\in\R^d\setminus\R w$, where the last inequality holds by Cauchy--Schwarz.

Take $z=x+iy\in\C^d$ with $x,y\in\R^d$ linearly independent, and put $w(t):=x\cos t+y\sin t$ and let us study the restriction of $U_{E_m}$ to any complex line through $z$. Fix $a,b\in\R^d$ and write $\zeta=s+i\tau\in \C$.
Since $z+(s+i\tau)(a+ib)=(x+sa-\tau b)+i(y+sb+\tau a)$, we have
    \[
    U_{E_m}\left(z+\zeta(a+ib)\right) = \log 2+\frac1\pi\int_0^\pi
    \log N_m\left(w(t)+s\,p_1(t)+\tau\,p_2(t)\right)\,dt,
    \]
where
    \[
    p_1(t):=a\cos t+b\sin t,\qquad
    p_2(t):=a\sin t-b\cos t.
    \]
The linear independence of $x$ and $y$ yield $w(t)\ne0$ for all $t\in[0,\pi]$. Hence $\min_{t\in[0,\pi]}\|w(t)\|_2>0$. Since $p_1$ and $p_2$ are bounded, there is $\varepsilon>0$ such that $\{w(t)+sp_1(t)+\tau p_2(t) \colon t\in [0,\pi],\ |s|,|\tau|\le\varepsilon\}$ is contained in a compact subset of $\R^d\setminus\{0\}$. Notice that the first and second derivatives of $\log N_m$ are bounded on this set, so we may differentiate twice with respect to $s$ and $\tau$ inside the integral. Writing $\Delta_\zeta:=\partial_s^2+\partial_\tau^2$, the chain rule gives
    \begin{align*}
    \Delta_\zeta & U_{E_m}(z+\zeta(a+ib))|_{\zeta=0} \\ 
    & = \frac1\pi\int_0^\pi \Bigl(D^2(\log N_m)(w(t))[p_1(t),p_1(t)] + D^2(\log N_m)(w(t))[p_2(t),p_2(t)]\Bigr)\,dt\\
    & = \frac1\pi\int_0^\pi \Bigl(D^2(\log N_m)(w(t))[a,a] + D^2(\log N_m)(w(t))[b,b]\Bigr)\,dt\\
    & = \frac{I(a)+I(b)}{\pi},
    \end{align*}
where
    \[
    I(v):=\int_0^\pi D^2(\log N_m)(w(t))[v,v]\,dt.
    \]
It therefore suffices to show that $I(v)\ge0$ for every $v\in\R^d$.

Fix $v\in\R^d$ and write
    \[
    h(t) := N_m(w(t)), \qquad
    A(t) := DN_m(w(t))[v],\qquad H(t) := D^2N_m(w(t)).
    \]
Since $w(t+\pi)=-w(t)$ and $N_m$ is even, we have $A(t+\pi)=-A(t)$. Thus, by continuity, $A$ has a zero $t_0\in [0,\pi]$. Also, notice that the integrand in $I(v)$ is $\pi$-periodic, so we may replace $w(t)$ by $w(t+t_0)$ without changing $I(v)$. For simplicity, we will keep the notation $w$ for the shifted curve. Then $A(0)=A(\pi)=0$. This shift is made
separately for each fixed $v$.

Set
    \[
    c:=\frac{h'(0)}{h(0)},\qquad u:=w'(0)-c\,w(0),\qquad q(t):=\cos t+c\sin t,\qquad B(t):=DN_m(w(t))[u].
    \]
Since $w(t)=w(0)\cos t+w'(0)\sin t$, it is easy to show that $u=q(t)w'(t)-q'(t)w(t)$. For each fixed $t$, we have $N_m(\lambda w(t))=\lambda N_m(w(t))$ for $\lambda>0$, so differentiating with respect to $\lambda$ at $\lambda=1$ yields $DN_m(w(t))[w(t)]=h(t)$.
Also, since $N_m(\lambda (w(t)+\delta r))=\lambda N_m(w(t)+\delta r)$ for every $r\in\R^d$ and $\delta\in \R$, differentiating with respect to $\delta$ at $\delta=0$ gives $DN_m(\lambda w(t))[r]=DN_m(w(t))[r]$, and then differentiating with respect to $\lambda$ at $\lambda=1$ we have $H[w(t),r]=0$. Thus, as $A'=H[w',v]$, we obtain
\begin{equation}\label{eq:tangent}
        B=qh'-q'h,\quad \left(\frac{q}{h}\right)'=-\frac{B}{h^2},\quad B'=qH[w',w'],\quad H[v,u]=qA',\quad H[u,u]=qB'.
\end{equation}
Hence, since $q(0)=1$, $q'(0)=c$, $q(\pi)=-1$, $q'(\pi)=-c$ and $h(\pi)=h(0)$, we have 
    \begin{equation}\label{equ:Bpi0}
        B(\pi)=-B(0)=0.
    \end{equation}

The vectors $w(t)$ and $w'(t)$ are linearly independent for every $t$, so~\eqref{eq:transverse} gives $H[w',w']>0$. Since $q$ changes from positive to negative exactly once on $(0,\pi)$, the identity $B'=qH[w',w']$ shows that $B$ first increases and then
decreases. Together with \eqref{equ:Bpi0}, this gives $B>0$ on
$(0,\pi)$. Moreover, $q(0)=1$ and $q(\pi)=-1$, so both endpoint
zeros of $B$ are simple.

For $t\in (0,\pi)$, we claim that
\begin{equation}\label{eq:positivity}
    D^2(\log N_m)(w)[v,v]
    =\frac1h H\left[v-\frac{A}{B}u,v-\frac{A}{B}u\right]
    +\frac{d}{dt}\left(\frac{qA^2}{hB}\right).
\end{equation}
Indeed, by \eqref{eq:tangent}, it is easy to show that
    \[
    \frac{d}{dt}\left(\frac{qA^2}{hB}\right)
    =-\frac{A^2}{h^2}+\frac{2qAA'}{hB}
      -\frac{qA^2B'}{hB^2}.
    \]
Expanding the quadratic form in~\eqref{eq:positivity} and using
\eqref{eq:tangent}, we have
    $$
    \frac1h H\left[v-\frac{A}{B}u,v-\frac{A}{B}u\right] = \frac{H[v,v]}{h}-\frac{2qAA'}{hB}+\frac{qA^2B'}{hB^2}.
    $$
Hence,
    $$
    \frac1h H\left[v-\frac{A}{B}u,v-\frac{A}{B}u\right]
    +\frac{d}{dt}\left(\frac{qA^2}{hB}\right) = \frac1hH[v,v]-\frac{A^2}{h^2}=D^2(\log N_m)(w)[v,v],
    $$
as claimed.

We know that at each endpoint $t_*\in\{0,\pi\}$, $A$ vanishes and $B$ has a simple zero. Hence, as $t$ approaches $t_*$ from within $(0,\pi)$, using Taylor's expansion
    \[
    A(t)=A'(t_*)(t-t_*)+o(|t-t_*|),\qquad
    B(t)=B'(t_*)(t-t_*)+o(|t-t_*|).
    \]
Since $B'(t_*)\ne0$, it follows that
    \[
    \frac{A(t)}{B(t)}\longrightarrow \frac{A'(t_*)}{B'(t_*)},
    \]
which is finite. Moreover, $q/h$ has a finite limit at $t_*$ since $h(t_*)=N_m(w(t_*))>0$. Consequently,
    \[
    \frac{qA^2}{hB} =\frac{q}{h}\,A\,\frac{A}{B}
    \longrightarrow 0.
    \]
Integrating~\eqref{eq:positivity} over $[\delta,\pi-\delta]$ and
letting $\delta\to 0^+$, we obtain
    \[
    I(v)=\int_0^\pi\frac1h
    H\left[v-\frac{A}{B}u,v-\frac{A}{B}u\right]\,dt\ge0
    \]
by convexity of $N_m$. Thus every complex-line restriction has
nonnegative Laplacian whenever the real and imaginary parts are
linearly independent. Since independence is an open condition, the
restriction is subharmonic locally at each such point.

It remains to consider the points with linearly dependent real and imaginary parts. By Lemma~\ref{lem:continuity-U}, $U_{E_m}$ is upper semicontinuous and satisfies \eqref{eq:funcbound}.

At a nonzero point with dependent real and imaginary parts, write $z=\lambda x_0$ with $x_0\in\R^d\setminus\{0\}$ and $\lambda\in\C\setminus\{0\}$, and choose by the Hahn--Banach theorem $f\in S_{E_m^*}$ such that $f(x_0)=N_m(x_0)$. By \eqref{eq:hom}, we obtain
    \[
    U_{E_m}(z) = \log\left(|\lambda|N_m(x_0)\right) = \log|\widetilde f(z)|.
    \]
As a consequence, by \eqref{eq:funcbound}, $\log|\widetilde f|$ agrees with $U_{E_m}$ at the centre of each complex-line disc through $z$ and is bounded above by $U_{E_m}$ on its boundary. Hence, applying the submean inequality, for every
$\rho>0$, we have
    \[
    U_{E_m}(z) = \log|\widetilde f(z)| \le \frac1{2\pi}\int_0^{2\pi} \log|\widetilde f(z+\rho e^{i\theta}v)|\,d\theta \le \frac1{2\pi}\int_0^{2\pi} U_{E_m}(z+\rho e^{i\theta}v)\,d\theta.
    \]
At the origin the inequality is automatic since $U_{E_m}(0)=-\infty$. This proves that $U_{E_m}$ is plurisubharmonic on $\C^d$ for every $m\in\N$.

Finally, note that $N_m$ decreases to $\|\cdot\|_\infty$ as $m\to \infty$, and
    \[
    \|v\|_\infty\le N_m(v)\le
    \left(d^{1/(2m)}+\frac{\sqrt d}{m}\right)\|v\|_\infty.
    \]
For $z\in \C^d \setminus \{0\}$, using the previous inequalities it can be proved that
    \[
    0\le U_{E_m}(z)-U_{\ell_\infty^d}(z)
    \le \log\left(d^{1/(2m)}+\frac{\sqrt d}{m}\right).
    \]
At $z=0$ all these functions take the value $-\infty$. Hence, $U_{E_m}$ decreases pointwise to $U_{\ell_\infty^d}$. By \cite[Theorem~2.9.14(ii)]{K}, $U_{\ell_\infty^d}$ is plurisubharmonic on $\C^d$.
\end{proof}

In order to prove Theorem~\ref{thm:point}, we will use the following form of Siciak's theorem~\cite{Siciak} from \cite[Theorem~5.1.6(i)]{K}. For a compact set $K\subset\C^d$, the \textit{Siciak extremal function} of $K$ is defined as
    \[
    \Psi_K(z) := \sup\left\{|Q(z)|^{1/n} \colon n\in\N,\ Q\in\Pol({}^n\C^d),\
    \|Q\|_K\le1\right\},
    \]
where $Q$ has complex coefficients and $\|Q\|_K=\sup_K|Q|$. Then $\Psi_K$ is the pointwise supremum of all nonnegative plurisubharmonic functions $F$ on $\C^d$ such that $F(\lambda z)=|\lambda|F(z)$ and $F|_K\le1$.

\begin{proof}[Proof of Theorem~\ref{thm:point}]
Let $P\in\Pol({}^nE)$ with $\|P\|\le1$ and $z=x+iy\in \widetilde E\setminus \{0\}$. For the upper estimate, we may assume that $\tP(z)\ne0$. Applying the submean inequality at zero to the logarithm of the modulus of $\zeta\mapsto\tP(z+\zeta\bar z)$ and homogeneity, we have
\begin{equation}\label{eq:upper}
    \log|\tP(z)| \le \frac1\pi\int_0^\pi\log|\tP(z+e^{2it}\bar z)|\,dt = \frac1\pi\int_0^\pi\log|\tP(2e^{it}(x\cos t+y\sin t)|\,dt \le nU_E(z).
\end{equation}

Write
    $$
    M_E(z):=\sup_{n\ge1}\mE(z)^{1/n}.
    $$

First take $E=\linf{d}$ and $K=[-1,1]^d$. By Lemma~\ref{lem:psh}, \eqref{eq:hom} and Siciak's theorem applied to $e^{U_{\ell_\infty^d}}$ we have $e^{U_{\ell_\infty^d}}\le\Psi_K$. To pass to real coefficients, let $Q$ satisfy the definition of $\Psi_K$ and set $Q^k:=\widetilde A_k+i\widetilde B_k$ by splitting its coefficients into real and imaginary parts. Since $K$ is real, $\|A_k\|,\|B_k\|\le1$. Note that at least one of the two extensions has modulus at least $|Q(z)|^k/2$ at $z$. Thus,
    \[
    M_{\ell_\infty^d}(z)\ge m_{kn,\ell_\infty^d}^{1/(kn)} \geq \left(\frac{|Q(z)|^k}{2}  \right)^{1/(kn)} = 2^{-1/(kn)}|Q(z)|^{1/n}.
    \]
Letting $k\to\infty$ and taking the supremum over $Q$ gives $M_{\ell_\infty^d}\ge\Psi_K$. Together with~\eqref{eq:upper}, this proves $M_{\ell_\infty^d}=\Psi_K=e^{U_{\ell_\infty^d}}$ on $\C^d$.

For general $E$, let $L:=\spn_{\R}\{x,y\}$ and $0<\eps<1$. By Hahn--Banach theorem, the relatively open sets $\{w\in S_L \colon |f(w)|>1-\eps\}$, for $f\in S_{E^*}$, cover $S_L$; and by compactness, finitely many of them cover $S_L$. Thus, we can choose $f_1,\ldots,f_m\in S_{E^*}$ such that $T:E\to\linf{m}$ defined by $Tv:=(f_j(v))_{j=1}^m$ satisfies that $\|T\|\leq 1$
    $$
    \|Tw\|_\infty\ge (1-\eps)w,
    $$
for every $w\in L$.
Using
    $$
    U_{\linf{m}}(\widetilde Tz) = \log 2+\frac1\pi\int_0^\pi\log\|T(x\cos t+y\sin t)\|_\infty\,dt \ge \log(1-\eps)+U_E(z).
    $$
and composing polynomials on $\linf{m}$ with $T$ yields
    \[
    M_E(z)\ge M_{\linf{m}}(\widetilde Tz) = e^{U_{\linf{m}}(\widetilde Tz)}\ge(1-\eps)e^{U_E(z)}.
    \]
Letting $\eps\to 0^+$, yields the lower estimate and it uses only polynomials depending on finitely many functionals.

We have proven the right equality in \eqref{eq:point}. Now let us prove the left equality. For $z\in \widetilde E\setminus \{0\}$, powers of a real functional whose complexification does not vanish at $z$ give $\mE(z)>0$. Also, multiplication of polynomials gives $\log m_{n+k,E}(z)\ge \log m_{n,E}(z) + \log m_{k,E}(z)$, so by Fekete's lemma we have the limit (and also for the restricted class). The case when $z=0$ is trivial.

Finally, \eqref{eq:upper} bounds every $c_\nu(n,E)^{1/n}$ by the last supremum in~\eqref{eq:constants}. For each $z$ with $\|z\|_\nu\le1$, \eqref{eq:point} gives
$\liminf_n c_\nu(n,E)^{1/n}\ge e^{U_E(z)}$. Taking the supremum over $z$ with $\|z\|_\nu\leq 1$ completes the proof.
\end{proof}

The pointwise formula in Theorem~\ref{thm:point} shows that the asymptotic growth at $z=x+iy$ depends only on the norm of the subspace spanned by $x$ and $y$. In particular, passing to a closed subspace containing $x$ and $y$ does not change this growth rate as the following corollary shows.

\begin{corollary}\label{cor:plane}
    If $F$ is a closed subspace of $E$ and $z\in\widetilde F\setminus \{0\}$, then $m_{n,E}(z)\le m_{n,F}(z)$ and 
    $$
    \log\frac{m_{n,F}(z)}{m_{n,E}(z)}=o(n).
    $$
    Moreover,
    \[
    \ct(E)=\sup\{\ct(F) \colon F\subseteq E,\ 1\le\dim F\le2\}.
    \]
\end{corollary}

\begin{proof}
    Restriction gives the inequality. The logarithmic estimate follows from Theorem~\ref{thm:point} since $U_F(z)=U_E(z)$. The Taylor norm also agrees on $\widetilde F$, and each $z=x+iy$ belongs to the complexification of $\spn_{\R}\{x,y\}$.
\end{proof}

As another consequence of Theorem~\ref{thm:point}, we characterize when the Taylor complexification constant attains its largest possible value.

\begin{corollary}\label{cor:Euclidean}
Every infinite-dimensional real Banach space $E$ satisfies $\ct(E)=2$. For finite-dimensional $E$, we have $\ct(E)=2$ if and only if $E$ contains an isometric copy of $\ell_2^2$.
\end{corollary}

\begin{proof}
Let $z=x+iy$ belong to the Taylor unit ball. Then $\|x\cos t+y\sin t\|\le1$ for every $t\in\R$, and hence $e^{U_E(z)}\le2$. By continuity on $t$, equality holds if and only if $\|x\cos t+y\sin t\|=1$ for every $t\in\R$. Equivalently, the map $(s,t)\mapsto sx+ty$ is an isometry from $\ell_2^2$ into $E$.

Assume first that $E$ is finite-dimensional. Its Taylor unit ball is compact, and $e^{U_E}$ is continuous by Lemma~\ref{lem:continuity-U}. Thus, $e^{U_E}$ attains its supremum which is equal to $c_t(E)$ by Theorem~\ref{thm:point}. Consequently, if $c_t(E)=2$, the equality criterion above gives an isometric copy of $\ell_2^2$ in $E$. Conversely, the existence of such a copy gives $c_t(E)=2$.

Now assume that $E$ is infinite-dimensional. For every $0<\eps<1$, Dvoretzky's theorem guarantees the existence of an operator $S\colon\ell_2^2\to E$ such that $(1-\eps)\|w\|_2\le\|Sw\|\le\|w\|_2$ for every $w\in\ell_2^2$. Taking $x=Se_1$ and $y=Se_2$, we obtain $\normT{x+iy}\le1$ and $e^{U_E(x+iy)}\ge2(1-\eps)$. Letting $\eps\to0^+$ and applying Theorem~\ref{thm:point} yields $c_t(E)=2$, concluding the proof.
\end{proof}

\section{Taylor complexification constants}\label{sec:cubes}

In this section, we apply Theorem~\ref{thm:point} to determine the Taylor complexification constant of $\ell_\infty^d$ for every $d\in\mathbb N$, and also study its behavior as $d\to\infty$. To express these constants, we will use Clausen's function \cite{Lewin} which is given by
    \[
    \Cl(\theta) := \sum_{k=1}^\infty\frac{\sin(k\theta)}{k^2} = -\int_0^\theta\log\left|2\sin\left(\frac{t}{2}\right)\right|\,dt,
    \]
Observe that the case when $\theta=\pi/2$ gives us Catalan's constant
    $$
    G:=\sum_{j=0}^\infty (-1)^j \frac{1}{(2j+1)^2}.
    $$
Set
\begin{equation}\label{eq:beta}
    \beta_d:=\exp\left(\frac d\pi\Cl\left(\pi-\frac{\pi}{d}\right)\right),
\end{equation}
and
    $$
    z_d^*:=\left(1,e^{i\pi/d},e^{2i\pi/d},\ldots,e^{(d-1)i\pi/d}\right)\in\C^d.
    $$
Note that $\beta_2=e^{2G/\pi}$ and $\beta_1=1$.

\begin{theorem}\label{thm:cube}
For every $d\in\N$, we have
    \[
    \ct(\linf{d})=e^{U_{\linf{d}}(z_d^*)}=\beta_d.
    \]
The sequence $(\beta_d)_{d=1}^\infty$ increases strictly to $2$ with
    \[
    \beta_d=2-\frac{\pi^2}{12d^2}+O(d^{-4}).
    \]
\end{theorem}

\begin{proof}
Fix $d\in \N$. Let $z=(z_1,\ldots,z_d)=(r_1e^{i\theta_1},\ldots,r_de^{i\theta_d})\in \cD^d$ where $0\le r_j\le1$ and $0\leq \theta_j\leq 2\pi$ for every $1\leq j\leq d$ (if $r_j=0$ for some $1\leq j\leq d$, choose $\theta_j$ arbitrarily). For every $t\in\R$, we have 
    $$
    \|\re z\cos t+\im z\sin t\|_\infty = \max_{1\le j\le d}r_j|\cos(t-\theta_j)|.
    $$
Note that increasing the radii $r_j$ to one cannot decrease the latter quantity. Thus, to maximize $U_{\linf{d}}$ over $\cD^d$, we may restrict our attention to $\T^d$. Now, since each $|\cos(t-\theta_j)|$ depends only on $\theta_j$ modulo $\pi$, choose representatives, listed with multiplicities, such that
    $$
    \theta_1\le\cdots\le\theta_d<\theta_1+\pi=:\theta_{d+1}.
    $$
Writing 
    $$
    L_j:=\theta_{j+1}-\theta_j
    $$
the consecutive distances between the arguments, we clearly have $L_j\ge0$ for every $1\leq j\leq d$ and $\sum_{j=1}^d L_j=\pi$. Observe that for every $t\in[\theta_j,\theta_{j+1}]$, the closest of these points on $\R/\pi\mathbb Z$ is one of the endpoints of $[\theta_j,\theta_{j+1}]$. Consequently,
    \[
    \max_{1\le k\le d}|\cos(t-\theta_k)| = \cos\!\left(\min\{t-\theta_j,\theta_{j+1}-t\}\right).
    \] 
It follows that
    $$
    U_{\linf{d}}(z)=\log2+\frac1\pi\sum_{j=1}^d f(L_j),
    $$
with
    $$
    f(L) := 2\int_0^{L/2}\log\cos t\,dt = -L\log2+\Cl(\pi-L) 
    $$
defined in $[0,\pi]$ and where the last equality is obtained using standard integral calculations. Now, it is easy to show that $f''(L)=-\frac12\tan(L/2)<0$ for $0<L<\pi$, so strict concavity gives
    \begin{equation}\label{equ:logbetad}
        U_{\linf{d}}(z)\le\log2+\frac d\pi f\left(\frac{\pi}{d}\right)=\log\beta_d
    \end{equation}
with equality attained at the endpoints of $\T^d$ whose coordinate arguments are equally spaced modulo $\pi$. To finish the first part, apply Theorem~\ref{thm:point}.

Finally, since $f(0)=0$ and $f$ is strictly concave, for $0<L_1<L_2\leq\pi$ we have
    \[
    f(L_1) > \frac{L_1}{L_2}f(L_2)+\left(1-\frac{L_1}{L_2}\right)f(0) = \frac{L_1}{L_2}f(L_2).
    \]
Thus, $f(L)/L$ is strictly decreasing on $(0,\pi]$. By the equality in \eqref{equ:logbetad}, it follows that $(\beta_d)_{d=1}^\infty$ is strictly increasing. Separately, substituting the Taylor expansion of $f(L)=-L^3/24+O(L^5)$ into \eqref{equ:logbetad} with $L=\pi/d$ gives
    \[
    \log\beta_d = \log 2-\frac{\pi^2}{24d^2}+O(d^{-4}).
    \]
Exponentiating and using the Taylor expansion completes the proof.
\end{proof}

\begin{figure}[ht]
\centering
\begin{tikzpicture}[>=Stealth,font=\footnotesize]
\begin{scope}[xscale=1.0,yscale=1.4]
  \draw[cG,->] (0,0)--(6.75,0) node[right,black]{$\theta$};
  \draw[cG,->] (0,-1.2)--(0,1.3) node[above,black]{$\Cl(\theta)$};
  \foreach \x/\l in {1.0472/{\pi/3},3.14159/\pi,4.71239/{3\pi/2}} \draw[cG] (\x,0.04)--(\x,-0.04) node[below,black]{$\l$};
  \draw[cG] (6.28319,0.04)--(6.28319,-0.04) node[below right=-1pt,black]{$2\pi$};
  \foreach \y in {-1,1} \draw[cG] (0.06,\y)--(-0.06,\y) node[left,black]{$\y$};
  \draw[cA,very thick] plot[smooth] coordinates {(0.00000,0.00000) (0.03491,0.15202) (0.06981,0.25566) (0.10472,0.34103) (0.13963,0.41456) (0.17453,0.47928) (0.20944,0.53699) (0.24435,0.58887) (0.27925,0.63578) (0.31416,0.67834) (0.34907,0.71705) (0.38397,0.75229) (0.41888,0.78440) (0.45379,0.81363) (0.48869,0.84023) (0.52360,0.86438) (0.55851,0.88625) (0.59341,0.90600) (0.62832,0.92376) (0.66323,0.93963) (0.69813,0.95374) (0.73304,0.96617) (0.76794,0.97702) (0.80285,0.98636) (0.83776,0.99426) (0.87266,1.00079) (0.90757,1.00602) (0.94248,1.00999) (0.97738,1.01277) (1.01229,1.01441) (1.04720,1.01494) (1.08210,1.01442) (1.11701,1.01289) (1.15192,1.01038) (1.18682,1.00693) (1.22173,1.00258) (1.25664,0.99735) (1.29154,0.99129) (1.32645,0.98443) (1.36136,0.97678) (1.39626,0.96837) (1.43117,0.95925) (1.46608,0.94942) (1.50098,0.93891) (1.53589,0.92776) (1.57080,0.91597) (1.60570,0.90357) (1.64061,0.89058) (1.67552,0.87702) (1.71042,0.86292) (1.74533,0.84829) (1.78024,0.83314) (1.81514,0.81750) (1.85005,0.80139) (1.88496,0.78482) (1.91986,0.76780) (1.95477,0.75036) (1.98968,0.73250) (2.02458,0.71425) (2.05949,0.69562) (2.09440,0.67663) (2.12930,0.65728) (2.16421,0.63759) (2.19911,0.61758) (2.23402,0.59726) (2.26893,0.57665) (2.30383,0.55575) (2.33874,0.53457) (2.37365,0.51314) (2.40855,0.49146) (2.44346,0.46955) (2.47837,0.44742) (2.51327,0.42508) (2.54818,0.40254) (2.58309,0.37981) (2.61799,0.35691) (2.65290,0.33384) (2.68781,0.31063) (2.72271,0.28727) (2.75762,0.26378) (2.79253,0.24018) (2.82743,0.21646) (2.86234,0.19265) (2.89725,0.16876) (2.93215,0.14479) (2.96706,0.12076) (3.00197,0.09667) (3.03687,0.07254) (3.07178,0.04838) (3.10669,0.02419) (3.14159,0.00000) (3.17650,-0.02419) (3.21141,-0.04838) (3.24631,-0.07254) (3.28122,-0.09667) (3.31613,-0.12076) (3.35103,-0.14479) (3.38594,-0.16876) (3.42085,-0.19265) (3.45575,-0.21646) (3.49066,-0.24018) (3.52557,-0.26378) (3.56047,-0.28727) (3.59538,-0.31063) (3.63028,-0.33384) (3.66519,-0.35691) (3.70010,-0.37981) (3.73500,-0.40254) (3.76991,-0.42508) (3.80482,-0.44742) (3.83972,-0.46955) (3.87463,-0.49146) (3.90954,-0.51314) (3.94444,-0.53457) (3.97935,-0.55575) (4.01426,-0.57665) (4.04916,-0.59726) (4.08407,-0.61758) (4.11898,-0.63759) (4.15388,-0.65728) (4.18879,-0.67663) (4.22370,-0.69562) (4.25860,-0.71425) (4.29351,-0.73250) (4.32842,-0.75036) (4.36332,-0.76780) (4.39823,-0.78482) (4.43314,-0.80139) (4.46804,-0.81750) (4.50295,-0.83314) (4.53786,-0.84829) (4.57276,-0.86292) (4.60767,-0.87702) (4.64258,-0.89058) (4.67748,-0.90357) (4.71239,-0.91597) (4.74730,-0.92776) (4.78220,-0.93891) (4.81711,-0.94942) (4.85202,-0.95925) (4.88692,-0.96837) (4.92183,-0.97678) (4.95674,-0.98443) (4.99164,-0.99129) (5.02655,-0.99735) (5.06145,-1.00258) (5.09636,-1.00693) (5.13127,-1.01038) (5.16617,-1.01289) (5.20108,-1.01442) (5.23599,-1.01494) (5.27089,-1.01441) (5.30580,-1.01277) (5.34071,-1.00999) (5.37561,-1.00602) (5.41052,-1.00079) (5.44543,-0.99426) (5.48033,-0.98636) (5.51524,-0.97702) (5.55015,-0.96617) (5.58505,-0.95374) (5.61996,-0.93963) (5.65487,-0.92376) (5.68977,-0.90600) (5.72468,-0.88625) (5.75959,-0.86438) (5.79449,-0.84023) (5.82940,-0.81363) (5.86431,-0.78440) (5.89921,-0.75229) (5.93412,-0.71705) (5.96903,-0.67834) (6.00393,-0.63578) (6.03884,-0.58887) (6.07375,-0.53699) (6.10865,-0.47928) (6.14356,-0.41456) (6.17847,-0.34103) (6.21337,-0.25566) (6.24828,-0.15202) (6.28319,0.00000)};
  \fill[cA] (1.0472,1.01494) circle (1.2pt) node[above right=-1pt,cA!70!black]{max.\ $\approx1.0149$};
  \fill[cA] (1.5708,0.91597) circle (1.2pt) node[right=1pt,cA!70!black]{$G$};
  \draw[cG,densely dotted] (1.0472,0)--(1.0472,1.01494);
\end{scope}
\begin{scope}[xshift=2.9cm,xscale=3.3,yscale=2.6]
  \begin{scope}
  \clip (1.40,-0.12) rectangle (3.35,1.18);
  \draw[cG,->] (1.40,0)--(3.33,0);
  \draw[cA,very thick] plot[smooth] coordinates {(1.43117,0.95925) (1.46608,0.94942) (1.50098,0.93891) (1.53589,0.92776) (1.57080,0.91597) (1.60570,0.90357) (1.64061,0.89058) (1.67552,0.87702) (1.71042,0.86292) (1.74533,0.84829) (1.78024,0.83314) (1.81514,0.81750) (1.85005,0.80139) (1.88496,0.78482) (1.91986,0.76780) (1.95477,0.75036) (1.98968,0.73250) (2.02458,0.71425) (2.05949,0.69562) (2.09440,0.67663) (2.12930,0.65728) (2.16421,0.63759) (2.19911,0.61758) (2.23402,0.59726) (2.26893,0.57665) (2.30383,0.55575) (2.33874,0.53457) (2.37365,0.51314) (2.40855,0.49146) (2.44346,0.46955) (2.47837,0.44742) (2.51327,0.42508) (2.54818,0.40254) (2.58309,0.37981) (2.61799,0.35691) (2.65290,0.33384) (2.68781,0.31063) (2.72271,0.28727) (2.75762,0.26378) (2.79253,0.24018) (2.82743,0.21646) (2.86234,0.19265) (2.89725,0.16876) (2.93215,0.14479) (2.96706,0.12076) (3.00197,0.09667) (3.03687,0.07254) (3.07178,0.04838) (3.10669,0.02419) (3.14159,0.00000) (3.17650,-0.02419) (3.21141,-0.04838) (3.24631,-0.07254) (3.28122,-0.09667)};
  \draw[cG,thick,dashed] (1.45,1.17252)--(3.30,-0.10980);
  \draw[cB,thick] (1.57080,0.91597)--(3.14159,0); \fill[cB] (1.57080,0.91597) circle (0.7pt);
  \draw[cB,thick] (2.09440,0.67663)--(3.14159,0); \fill[cB] (2.09440,0.67663) circle (0.7pt);
  \draw[cB,thick] (2.35619,0.52389)--(3.14159,0); \fill[cB] (2.35619,0.52389) circle (0.7pt);
  \draw[cB,thick] (2.61799,0.35691)--(3.14159,0); \fill[cB] (2.61799,0.35691) circle (0.7pt);
  \draw[|<->|,cG] (1.5708,0.92397)--(1.5708,1.08879);
  \end{scope}
  \node[right,black] at (3.33,0) {$\theta$};
  \foreach \x/\l in {1.5708/{\pi/2},2.0944/{2\pi/3},2.35619/{3\pi/4},3.14159/\pi} \draw[cG] (\x,0.015)--(\x,-0.015) node[below,black]{$\l$};
  \node[cB!70!black,below left=0pt] at (1.57080,0.91597) {$d=2$};
  \node[cB!70!black,below left=0pt] at (2.09440,0.67663) {$d=3$};
  \node[cB!70!black,below left=0pt] at (2.35619,0.52389) {$d=4$};
  \node[cB!70!black,below left=0pt] at (2.61799,0.35691) {$d=6$};
  \node[cG!60!black,left] at (1.5708,1.03) {$-f(\pi/2)$};
  \node[cG!60!black,align=left] at (2.72,0.98) {tangent at $\pi$,\\ slope $-\log2$};
  \node[cB!70!black,align=left] at (2.95,0.55) {chords,\\ slope $-\log\beta_d$};
\end{scope}
\end{tikzpicture}
\caption{Clausen's function. Left: $\Cl$ on one period, with its maximum at $\pi/3$ and the value $\Cl(\pi/2)=G$. Right: detail near $\pi$. The chords join $(\pi,0)$ with $(\pi-\pi/d,\Cl(\pi-\pi/d))$ for $d=2,3,4,6$; their slopes are $-\log\beta_d$ and tend to the slope $-\log2$ of the tangent at $\pi$ (dashed), as in Remark~\ref{rem:Clausen}. The vertical distance between the tangent and the graph at $\pi-L$ is $-f(L)$, marked for $L=\pi/2$.}\label{fig:Clausen}
\end{figure}
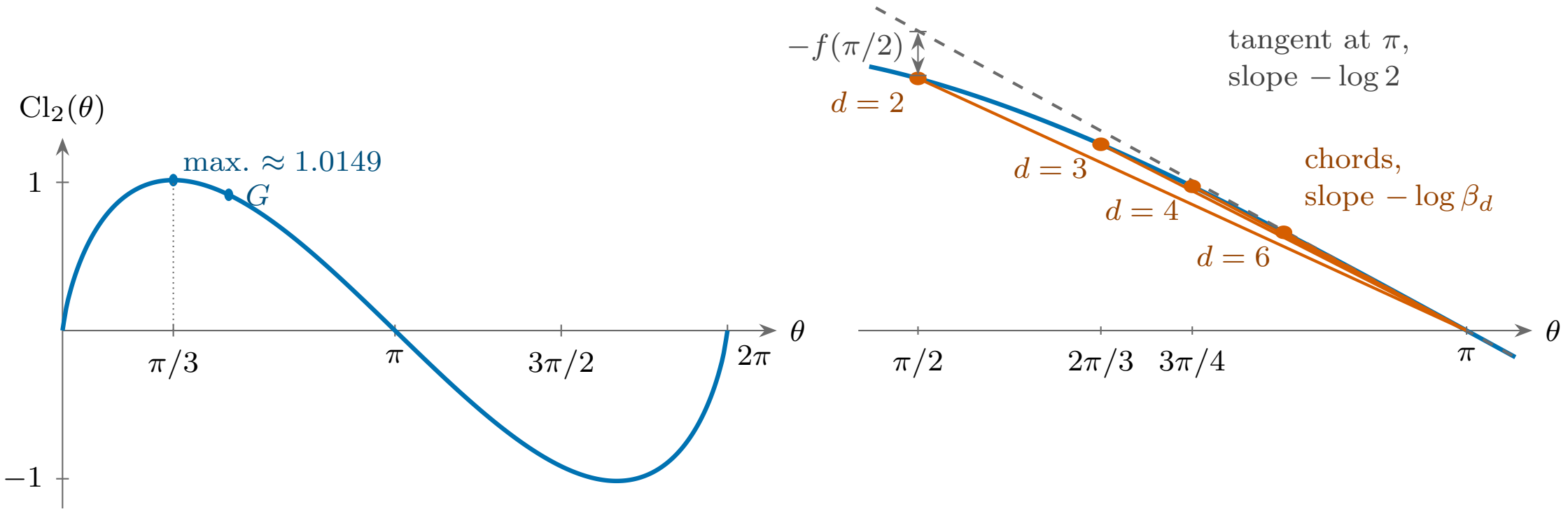

\begin{remark}\label{rem:Clausen}
Since $\Cl(\pi)=0$, we have $\log\beta_d=\Cl(\pi-L)/L$ with $L=\pi/d$, that is, $-\log\beta_d$ is the slope of the chord of the graph of $\Cl$ joining $\pi-\pi/d$ and $\pi$ (see Figure~\ref{fig:Clausen}). As $\Cl''(\theta)=-\frac12\cot(\theta/2)<0$ on $(0,\pi)$, these chords become steeper as $d$ increases, and their slopes tend to $\Cl'(\pi)=-\log2$. This gives a geometric view of the fact that $(\beta_d)_{d=1}^\infty$ increases strictly to $2$. In the same way, $-f(L)=L\log2-\Cl(\pi-L)$ is the vertical distance between the tangent line to the graph of $\Cl$ at $\pi$ and the graph itself at $\pi-L$.
\end{remark}

In the two-dimensional case, Theorem~\ref{thm:cube} gives the following consequence for both $\ell_1^2$ and $\ell_\infty^2$.

\begin{corollary}\label{cor:square}
    For $E\in \{\ell_1^2,\linf{2}\}$, every reasonable norm $\|\cdot\|_\nu$ and $n\in \N$, we have
        \[
        c_\nu(n,E)\le e^{2Gn/\pi}
        \]
\end{corollary}

\begin{proof}
    The map $(s,t)\mapsto(s+t,s-t)$ is a surjective linear isometry from $\ell_1^2$ onto $\linf{2}$. The result follows from Theorems~\ref{thm:point} and~\ref{thm:cube} and \eqref{equ:orderreasonable}.
\end{proof}

\begin{remark}\label{rem:slice}
The maximizing point in Theorem~\ref{thm:cube} also allows us to compare the pointwise growth of complexified polynomials on $\ell_\infty^d$ with their growth on a suitable two-dimensional subspace. Indeed, for $d\geq2$, write $z_d^*:=x_d+iy_d\in \C^d$ and set $L_d:=\spn_{\R}\{x_d,y_d\}$. In the coordinates $(s,t)\mapsto sx_d+ty_d$, the unit ball of $L_d$ is the regular
$2d$-gon (see Figure~\ref{fig:slice})
    \[
    B_{L_d} = \left\{(s,t)\in\R^2 \colon \left|s\cos\frac{j\pi}{d}+t\sin\frac{j\pi}{d}\right| \leq 1
    \text{ for }1\leq j\leq d\right\}.
    \]
Since $U_{L_d}(z_d^*)=U_{\linf{d}}(z_d^*)=\log\beta_d$, where the last equality comes from Theorem~\ref{thm:cube}, we have by Corollary~\ref{cor:plane} and Theorems~\ref{thm:point} and~\ref{thm:cube} that
    \[
    m_{n,\linf{d}}(z_d^*) \leq m_{n,L_d}(z_d^*) \leq \beta_d^n, \qquad \lim_{n\to\infty}m_{n,\linf{d}}(z_d^*)^{1/n}=\beta_d.
    \]
Hence,
    \[
    \lim_{n\to\infty} \left(\frac{m_{n,L_d}(z_d^*)}{m_{n,\linf{d}}(z_d^*)}\right)^{1/n}=1.
    \]
\end{remark}
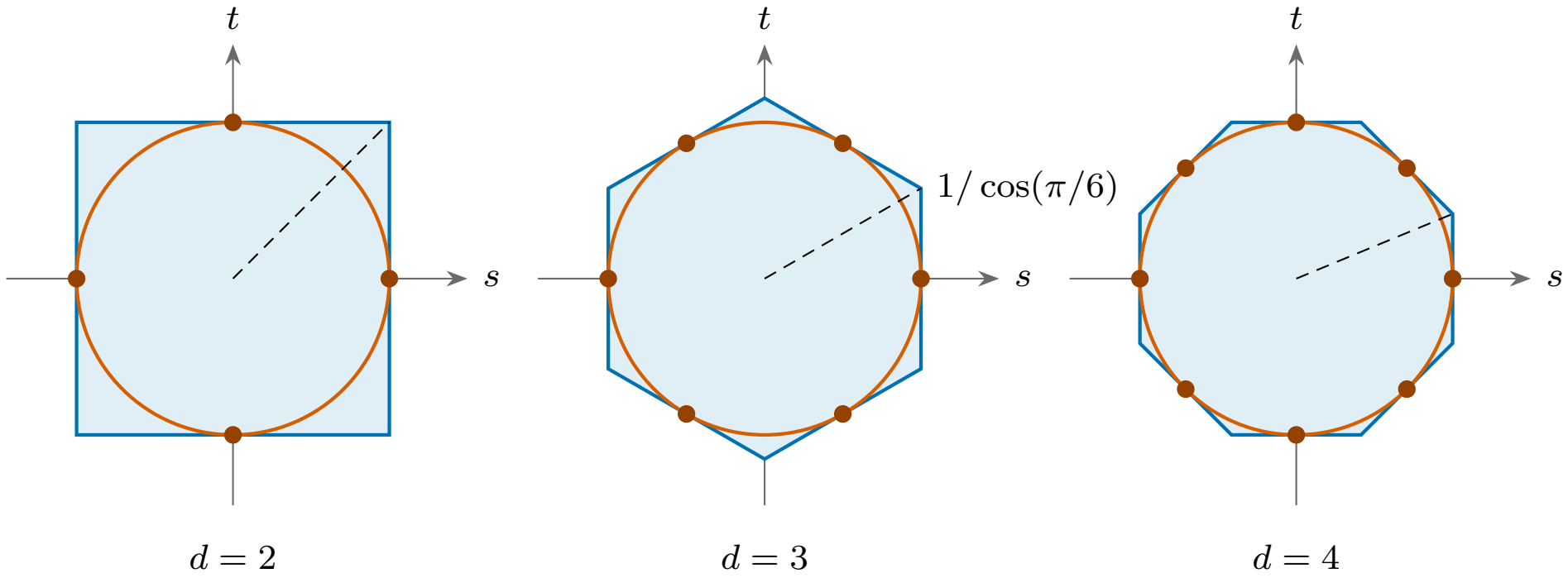
\begin{figure}[ht]
\centering
\begin{tikzpicture}[>=Stealth,font=\footnotesize,scale=1.25]
\foreach \d/\xs in {2/0,3/3.4,4/6.8}{
\begin{scope}[xshift=\xs cm]
  \pgfmathsetmacro{\R}{1/cos(90/\d)}
  \draw[cG,->] (-1.45,0)--(1.5,0) node[right,black]{$s$};
  \draw[cG,->] (0,-1.45)--(0,1.5) node[above,black]{$t$};
  \pgfmathtruncatemacro{\N}{2*\d-1}
  \draw[cA,thick,fill=cA!12] ({90/\d}:\R) \foreach \k in {1,...,\N}{ -- ({(2*\k+1)*90/\d}:\R) } -- cycle;
  \draw[cB,thick] (0,0) circle (1);
  \foreach \k in {1,...,\d}{
    \fill[cB!70!black] ({cos(\k*180/\d)},{sin(\k*180/\d)}) circle (1.6pt);
    \fill[cB!70!black] ({-cos(\k*180/\d)},{-sin(\k*180/\d)}) circle (1.6pt);}
  \draw[densely dashed] (0,0) -- ({90/\d}:\R);
  \node[below] at (0,-1.6) {$d=\d$};
  \ifnum\d=3 \node[right] at ({90/\d}:\R) {$1/\cos(\pi/6)$}; \fi
\end{scope}}
\end{tikzpicture}
\caption{The unit ball $B_{L_d}$ of Remark~\ref{rem:slice} in the coordinates $(s,t)\mapsto sx_d+ty_d$, for $d=2,3,4$: the regular $2d$-gon with inradius one and circumradius $1/\cos(\pi/(2d))$ (dashed). The circle is the curve $t\mapsto(\cos t,\sin t)$, which corresponds to $x_d\cos t+y_d\sin t$; it touches the boundary at the $2d$ marked points $\pm(\cos\frac{j\pi}{d},\sin\frac{j\pi}{d})$, where the norm equals one.}\label{fig:slice}
\end{figure}

%%%%%%%%%%%%%%%%%%%%%%%%%%%%%
%%%%%%%%%%%%%%%%%%%%%%%%%%%%%
%%%%%%%%%%%%%%%%%%%%%%%%%%%%%
%%%%%%%%%%%%%%%%%%%%%%%%%%%%%
%%%%%%%%%%%%%%%%%%%%%%%%%%%%%

\section{Bochnak complexification constants}\label{sec:Bochnak}

We now turn to the largest reasonable complexification norm. The complex absolutely convex hull of $B_E$ contains $\frac12(B_E+iB_E)$, which is a neighbourhood of the origin in $\widetilde E$. Hence, its Minkowski functional coincides with that of its closure, and the description of the Bochnak unit ball in Section~\ref{sec:intro} gives
\begin{equation}\label{eq:Bochnak-decomposition}
        \normB{z}=\inf\left\{\sum_{j=1}^m a_j \colon z=\sum_{j=1}^m a_j e^{i\theta_j}u_j,\ a_j\geq0,\ \theta_j\in\R,\ u_j\in B_E,\ m\in\N\right\}.
\end{equation}
If $z$ has a representation as in \eqref{eq:Bochnak-decomposition}, then
    \[
    h_z(t)\leq\sum_{j=1}^m a_j|\cos(t-\theta_j)|
    \]
(Recall the definition of $h_z$ and $K_z$ in Section~\ref{sec:pre}.)
Integrating over $[0,\pi]$ and taking the infimum over all such representations, we obtain
\begin{equation}\label{eq:Bochnak-mean}
        \frac1\pi\int_0^\pi h_z(t)\,dt\leq\frac2\pi\normB{z}.
\end{equation}
It follows from Jensen's inequality for the logarithm and Theorem~\ref{thm:point} that
\begin{equation}\label{eq:Bochnak-universal}
        e^{U_E(z)}\leq \frac4\pi\normB{z},\qquad \cb(E)\leq\frac4\pi.
\end{equation}

\begin{remark}\label{rem:Bochnak-geometric}
Inequality \eqref{eq:Bochnak-mean} has a simple geometric meaning. For $z=x+iy\in\widetilde E$, by Cauchy's formula for the perimeter of a planar convex body, $\operatorname{per}(K_z)=\int_0^{2\pi}h_z(t)\,dt=2\int_0^\pi h_z(t)\,dt$, where the perimeter of a segment is understood to be twice its length. Hence, \eqref{eq:Bochnak-mean} is equivalent to
    \[
    \normB{z}\geq\frac14\operatorname{per}(K_z).
    \]
For $E=\linf{d}$, the set $K_z$ is the polygon $\co\{\pm z_j\colon 1\leq j\leq d\}$ and equality holds; see \eqref{eq:Bochnak-perimeter} below.
\end{remark}

\subsection{The constants of \texorpdfstring{$\ell_1^d$}{l1(d)} and \texorpdfstring{$\linf{d}$}{linfinity(d)}}

With $\beta_d$ as in \eqref{eq:beta}, set
\begin{equation}\label{eq:gamma}
        \gamma_d:=\frac{\beta_d}{d\sin(\pi/(2d))},
\end{equation}
for every $d\in \N$.

\begin{lemma}\label{lem:Bochnak-angles}
    Let $d\in\N$, let $r_j\geq0$ and $\theta_j\in\R$ for every $1\leq j\leq d$ and assume that $\sum_{j=1}^d r_j=1$. Then
    \[
    2\exp\left(\frac1\pi\int_0^\pi\log\left(\sum_{j=1}^d r_j|\cos(t-\theta_j)|\right)\,dt\right)\leq\gamma_d,
    \]
    with equality if and only if $r_j=1/d$ for every $1\leq j\leq d$ and the angles $\theta_1,\ldots,\theta_d$ are equally spaced modulo $\pi$. Moreover, $(\gamma_d)_{d=1}^\infty$ increases strictly to $4/\pi$ with
    \[
    \gamma_d=\frac4\pi-\frac{\pi^3}{360d^4}+O(d^{-6}).
    \]
\end{lemma}

\begin{proof}
Put 
    $$
    h(t):=\sum_{j=1}^d r_j|\cos(t-\theta_j)|.
    $$
Since $h$ is $\pi$-periodic, its integral, and that of $\log h$, over any interval of length $\pi$ is the same; in particular $\int_0^\pi h(t)\,dt=2$. Let $\tau$ be a zero of one of the cosines with positive weight, and partition $[\tau,\tau+\pi]$ at the zeros of the cosines corresponding to positive weights. Denote the resulting interval lengths by $L_j$ (adding zero lengths if necessary so that there are $d$ terms). On the interior of an interval of positive length $L$, each cosine with positive weight has constant sign. Therefore, in the coordinate $s$ centered at the midpoint of the interval, we have $h(s)=A\cos s+A'\sin s$ for some $A,A'\in\R$. Moreover $A>0$, because $h$ is positive in the interior of the interval and $2A\cos s=h(s)+h(-s)$. If $M$ denotes the integral of $h$ over that interval, then $M=2A\sin(L/2)$. By concavity of the logarithm, for every $s\in(-L/2,L/2)$,
    \[
    \frac{\log h(s)+\log h(-s)}2\le\log\frac{h(s)+h(-s)}2=\log(A\cos s).
    \]
Integrating over $(-L/2,L/2)$ and using that $\int_{-L/2}^{L/2}\log h(-s)\,ds=\int_{-L/2}^{L/2}\log h(s)\,ds$, we obtain
    \begin{align*}
        \int_{-L/2}^{L/2}\log h(s)\,ds
        &\leq\int_{-L/2}^{L/2}\log(A\cos s)\,ds=L\log A+2\int_0^{L/2}\log\cos s\,ds\\
        &=L\log\frac M{2\sin(L/2)}+f(L)=L\log\frac ML+g(L),
    \end{align*}
where, with $f$ as in the proof of Theorem~\ref{thm:cube}, we put
    \[
    g(L):=\begin{cases}
        f(L)+L\log\left(\dfrac{L}{2\sin(L/2)}\right), & \text{if } L>0,\\[3mm]
        0, & \text{if } L=0.
    \end{cases}
    \]
Equality holds precisely when $A'=0$, since the logarithm is strictly concave. A direct computation gives
    \[
    g'(L)=\log q(L)+1-q(L),\qquad q(L):=\frac L2\cot\frac L2.
    \]
Since $q(L)$ is strictly decreasing from $1$ to $0$, and $q\mapsto\log q+1-q$ is strictly increasing on $(0,1)$, the function $g$ is strictly concave on $[0,\pi]$.

Let $M_j$ denote the integral over the interval of length $L_j$ whenever $L_j>0$. Since $\sum_j L_j=\pi$ and $\sum_{L_j>0}M_j=2$, applying Jensen's inequality first with weights $L_j/\pi$ and then to $g$ with equal weights, we obtain
    \begin{align*}
        \log 2+\frac1\pi\int_0^\pi\log h(t)\,dt
        &\leq \log 2+\frac1\pi\sum_{L_j>0}L_j\log\left(\frac{M_j}{L_j}\right)+\frac1\pi\sum_{j=1}^d g(L_j)\\
        &\leq \log\left(\frac4\pi\right)+\frac d\pi g\left(\frac{\pi}{d}\right)
        =\log\gamma_d,
    \end{align*}
where the last equality follows from \eqref{equ:logbetad} and \eqref{eq:gamma}. For equality, strict concavity implies that all lengths equal $\pi/d$ and all integrals equal $2/d$. Since all $d$ lengths are positive, the partition has exactly $d$ points. Hence every $r_j$ is positive and the angles $\theta_j$ are pairwise distinct modulo $\pi$, so that each partition point is the zero of exactly one cosine. Moreover, on each interval we must have $A'=0$. Thus $h$ has the same expression $A\cos s$ in the centered coordinate of each interval. Its derivative has the same jump at each endpoint and, since the jump at the zero of the $j$th cosine is $2r_j$, all weights are equal. Conversely, if the angles are equally spaced and all weights equal $1/d$, reflection about the midpoint of each interval preserves $h$, so all the preceding inequalities are equalities.

Finally, as in the proof of Theorem~\ref{thm:cube}, the strict concavity of $g$ and $g(0)=0$ imply that $g(L)/L$ is strictly decreasing. Hence $(\gamma_d)$ is strictly increasing.

Using the Taylor expansion $\log\cos t=-\dfrac{t^2}2-\dfrac{t^4}{12}+O(t^6)$, we obtain, with $x=L/2$,
    \[
    f(L)=2\int_0^x\Bigl(-\frac{t^2}2-\frac{t^4}{12}\Bigr)dt+O(x^7)=-\frac{x^3}3-\frac{x^5}{30}+O(x^7)=-\frac{L^3}{24}-\frac{L^5}{960}+O(L^7),
    \]
so that
    \[
    \frac{f(L)}L=-\frac{L^2}{24}-\frac{L^4}{960}+O(L^6).
    \]
Similarly, since $\sin x=x-\frac{x^3}6+\frac{x^5}{120}+O(x^7)$,
    \[
    \frac x{\sin x}=\frac1{1-\frac{x^2}6+\frac{x^4}{120}+O(x^6)}=1+\frac{x^2}6+\frac{7x^4}{360}+O(x^6),
    \]
and, since $\log(1+u)=u-u^2/2+O(u^3)$,
    \[
    \log\frac x{\sin x}=\frac{x^2}6+\frac{7x^4}{360}-\frac12\cdot\frac{x^4}{36}+O(x^6)=\frac{x^2}6+\frac{x^4}{180}+O(x^6).
    \]
Putting $x=L/2$, so that $\frac L{2\sin(L/2)}=\frac x{\sin x}$, we arrive at
    \[
    \log\frac L{2\sin(L/2)}=\frac{L^2}{24}+\frac{L^4}{2880}+O(L^6).
    \]
Adding this to the expansion of $f(L)/L$, the terms in $L^2$ cancel and
    \[
    \frac{g(L)}L=\Bigl(-\frac1{960}+\frac1{2880}\Bigr)L^4+O(L^6)=-\frac{L^4}{1440}+O(L^6).
    \]
Since $\log\gamma_d=\log(4/\pi)+g(L)/L$ with $L=\pi/d$, this gives
    \[
    \log\gamma_d=\log\left(\frac4\pi\right)-\frac{\pi^4}{1440d^4}+O(d^{-6}),
    \]
and exponentiating,
    \[
    \gamma_d=\frac4\pi\Bigl(1-\frac{\pi^4}{1440d^4}\Bigr)+O(d^{-6})=\frac4\pi-\frac{\pi^3}{360d^4}+O(d^{-6}).
    \]
\end{proof}

\begin{figure}[ht]
\centering
\begin{tikzpicture}[>=Stealth,font=\footnotesize,scale=1.55]
\begin{scope}
  \coordinate (O) at (0,0);
  \coordinate (z1) at (0:1.6); \coordinate (z2) at (70:1.2); \coordinate (z3) at (130:1.0);
  \draw[cA,thick,fill=cA!12] (z1)--(z2)--(z3)--($-1*(z1)$)--($-1*(z2)$)--($-1*(z3)$)--cycle;
  \node[cA!70!black] at (-0.5,-0.4) {$Z$};
  \fill (O) circle (0.8pt) node[below right=-1pt]{$0$};
  % supporting line through p=z2 with normal direction 95 degrees
  \pgfmathsetmacro{\h}{1.2*cos(95-70)}
  \draw[cB,thick] ($(z2)+(5:1.5)$)--($(z2)+(185:1.7)$);
  \draw[<->,thick] (O)--(95:\h) node[pos=0.45,left=-1pt]{$h(t)$};
  \draw (95:\h) ++(5:0.1) -- ++(275:0.1) -- ++(185:0.1);
  % normal cone at p
  \draw[->,cG,thick] (z2)--++(46.5:0.95);
  \draw[->,cG,thick] (z2)--++(109:0.95);
  \draw[densely dashed] (z2)--++(77.75:1.2);
  \draw ($(z2)+(46.5:0.42)$) arc (46.5:109:0.42);
  \node at ($(z2)+(62:0.58)$) {$L$};
  \fill (z2) circle (1pt);
  \node at ($(z2)+(-18:0.2)$) {$p$};
  \node[cB!70!black,align=left] at (2.05,0.95) {supporting\\ line};
\end{scope}
\begin{scope}[xshift=5.4cm]
  \coordinate (O) at (0,0);
  \draw[cA,thick,fill=cA!12] (30:1.25)--(90:1.25)--(150:1.25)--(210:1.25)--(270:1.25)--(330:1.25)--cycle;
  \fill (O) circle (0.8pt) node[below right=-1pt]{$0$};
  \coordinate (p) at (90:1.25);
  \draw[densely dashed] (O)--(p)--++(90:0.95);
  \draw[->,cG,thick] (p)--++(60:0.95);
  \draw[->,cG,thick] (p)--++(120:0.95);
  \draw ($(p)+(60:0.42)$) arc (60:120:0.42);
  \node at ($(p)+(42:0.72)$) {$\pi/d$};
  \fill (p) circle (1pt);
  \node at ($(p)+(-12:0.2)$) {$p$};
\end{scope}
\end{tikzpicture}
\caption{The proof of Lemma~\ref{lem:Bochnak-angles} read on the zonogon $Z$. Left: while the direction $t$ runs between the outer normals (grey arrows) of the two edges meeting at a vertex $p$, the supporting line turns around $p$ and $h(t)$ is its distance from the origin; the angle $L$ between these normals is the exterior angle at $p$, and the dashed ray is the bisector of the normal cone. Right: the extremal case, a regular $2d$-gon (here $d=3$), where every vertex lies on the bisector of its normal cone and all exterior angles equal $\pi/d$.}\label{fig:Bochnak-vertex}
\end{figure}
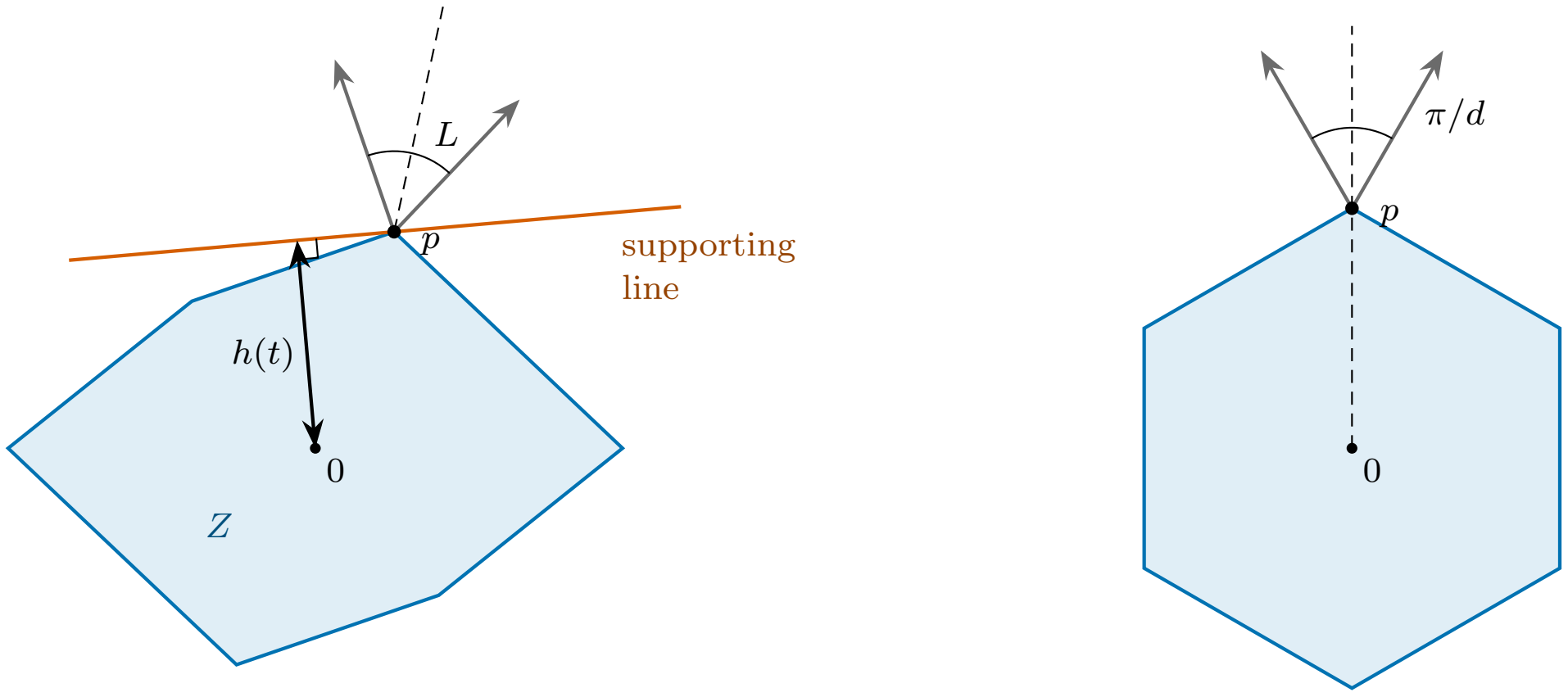

\begin{remark}\label{rem:Firey}
    Lemma~\ref{lem:Bochnak-angles} can be read as an extremal property of regular polygons. The function $h(t)=\sum_{j=1}^d r_j|\cos(t-\theta_j)|$ is the support function of the zonogon $Z=\sum_{j=1}^d[-r_je^{i\theta_j},r_je^{i\theta_j}]\subset\C$, whose perimeter is $4\sum_{j=1}^dr_j$, and every centrally symmetric convex polygon with at most $2d$ sides is of this form. On the other hand, for an origin-symmetric planar convex body $K$ with support function $h_K$, the quantity $\frac1\pi\int_0^\pi\log h_K(t)\,dt$ is the entropy of $K$ introduced by Firey~\cite{Firey} and studied by Guan and Ni~\cite{GuanNi} in connection with the Gauss curvature flow (for symmetric bodies, the supremum over the base point in the definition of~\cite{GuanNi} is attained at the origin, by concavity and symmetry). Thus $U_E(z)-\log2$ is the entropy of the body $K_z$ of Remark~\ref{rem:Bochnak-geometric}, the bound \eqref{eq:Bochnak-universal} expresses the fact that discs maximize the entropy among bodies of given perimeter, and Lemma~\ref{lem:Bochnak-angles} states that, among the centrally symmetric convex polygons with at most $2d$ sides and given perimeter, the regular $2d$-gons are the only maximizers of the entropy. We have not found this statement in the literature.

    In more elementary terms, $\frac12e^{U_E(z)}$ is the geometric mean, over all directions, of the distance from the origin to the supporting lines of $K_z$, whereas by Cauchy's formula the corresponding arithmetic mean is $\operatorname{per}(K_z)/(2\pi)$. The inequality between the two means gives \eqref{eq:Bochnak-universal}, with equality only for discs, and the gap $4/\pi-\gamma_d$ measures how far a centrally symmetric polygon with $2d$ sides is from being a disc in this sense. In particular, $\beta_d/2$ and $\gamma_d/2$ are the geometric means of the support functions of the regular $2d$-gon of circumradius one, which is $K_{z_d^*}$ for $E=\linf{d}$, and of the regular $2d$-gon of perimeter four, respectively; the factor $d\sin(\pi/(2d))$ in \eqref{eq:gamma} is one quarter of the perimeter of the former.

    The proof of Lemma~\ref{lem:Bochnak-angles} has the same geometric content and follows the classical pattern for extremal properties of regular polygons. The zeros of the cosines are the outer normal directions of the edges of $Z$. On an interval between two consecutive ones the supporting line turns around a vertex $p$ of $Z$, so that $h(s)=A\cos s+A'\sin s$ is the inner product of $p$ with the unit vector of direction $s$; the length $L$ of the interval is the exterior angle of $Z$ at $p$, and $A'=0$ means that $p$ lies on the bisector of its normal cone; see Figure~\ref{fig:Bochnak-vertex}. The first step of the proof compares each vertex with one in this symmetric position having the same value of $M$, and the second step, a sum of values of a concave function of the exterior angles together with Jensen's inequality, equalizes these angles. For other extremal problems on zonotopes with a prescribed number of generators we refer to~\cite{JoosLangi}.
\end{remark}

\begin{theorem}\label{thm:bochnak}
    For every $d\in\N$, we have
    \[
    \cb(\ell_1^d)=\cb(\linf{d})=\gamma_d.
    \]
    Moreover,
    \[
    \cb(\ell_1)=\cb(\ell_\infty)=\cb(c_0)=\frac4\pi.
    \]
\end{theorem}

\begin{proof}
    As observed in the Introduction, the Bochnak norm on the complexification of $\ell_1^d$ is the complex $\ell_1$ norm, that is, $\normB{z}=\sum_{j=1}^d|z_j|$ for $z=(z_j)_{j=1}^d\in\C^d$. Let $z\in\C^d$ with $\normB{z}\leq1$ and write $z_j=r_je^{i\theta_j}$ with $r_j\geq0$. Since $\re(z_j)\cos t+\im(z_j)\sin t=r_j\cos(t-\theta_j)$, we have
    \[
    h_z(t)=\|\re z\cos t+\im z\sin t\|_1=\sum_{j=1}^dr_j|\cos(t-\theta_j)|.
    \]
    If $\sum_jr_j=1$, Lemma~\ref{lem:Bochnak-angles} gives $e^{U_{\ell_1^d}(z)}\leq\gamma_d$. If $0<\rho:=\sum_jr_j<1$, then \eqref{eq:hom} gives $e^{U_{\ell_1^d}(z)}=\rho\,e^{U_{\ell_1^d}(z/\rho)}\leq\rho\gamma_d\leq\gamma_d$, and $e^{U_{\ell_1^d}(0)}=0$. By \eqref{eq:constants}, $\cb(\ell_1^d)\leq\gamma_d$. Finally, the point $z_d^*/d$ has coordinates $r_j=1/d$ and $\theta_j=(j-1)\pi/d$, so that $\normB{z_d^*/d}=1$ and, by the equality case of Lemma~\ref{lem:Bochnak-angles}, $e^{U_{\ell_1^d}(z_d^*/d)}=\gamma_d$. Hence $\cb(\ell_1^d)=\gamma_d$.
    
    Now consider $\linf{d}$ and identify $\C$ with $\R^2$. For $z=(z_j)_{j=1}^d\in\C^d$, put $K_z:=\co\{\pm z_j\colon 1\leq j\leq d\}$. Then
    \[
    h_z(t)=\max_{1\leq j\leq d}|\re(e^{-it}z_j)|
    \]
    is the support function of $K_z$, that is, $h_z(t)=\max_{v\in K_z}\ip{v}{(\cos t,\sin t)}$. We claim that
    \begin{equation}\label{eq:Bochnak-perimeter}
            \normB{z}=\frac12\int_0^\pi h_z(t)\,dt=\frac14\operatorname{per}(K_z).
    \end{equation}
    Here the perimeter of a segment is understood to be twice its length. By \eqref{eq:Bochnak-mean}, it suffices to prove that $\normB{z}\leq\frac12\int_0^\pi h_z(t)\,dt$. Since $K_z$ is a centrally symmetric polygon with at most $2d$ vertices, there exist $m\leq d$ vectors $v_1,\ldots,v_m\in\C$ such that
    \[
    K_z=\sum_{k=1}^m[-v_k,v_k].
    \]
    Indeed, take the half-edge vector corresponding to one edge from each pair of opposite edges. The Minkowski sum of the resulting segments has the same ordered edge vectors as $K_z$, and both polygons are centered at zero. If $K_z$ is a segment, a single vector suffices. For each $1\leq j\leq d$ we can therefore write $z_j=\sum_{k=1}^m s_{jk}v_k$ with $s_{jk}\in[-1,1]$. Setting $u_k=(s_{jk})_{j=1}^d\in B_{\linf{d}}$, we have
    \[
    z=\sum_{k=1}^m v_k u_k,\qquad
    h_z(t)=\sum_{k=1}^m|\re(e^{-it}v_k)|.
    \]
    Consequently, by \eqref{eq:Bochnak-decomposition},
    \[
    \normB{z}\leq\sum_{k=1}^m|v_k|=\frac12\int_0^\pi h_z(t)\,dt.
    \]
    The perimeter formula follows since the edges have lengths $2|v_k|$, each occurring twice. This proves \eqref{eq:Bochnak-perimeter}, including the trivial case $z=0$.
    
    If $\normB{z}=1$, then $\sum_k|v_k|=1$, so Lemma~\ref{lem:Bochnak-angles} and \eqref{eq:constants} give $\cb(\linf{d})\leq\gamma_d$. Moreover, $K_{z_d^*}$ is a regular $2d$-gon of circumradius one (a segment if $d=1$), so \eqref{eq:Bochnak-perimeter} yields $\normB{z_d^*}=d\sin(\pi/(2d))$. By Theorem~\ref{thm:cube} and \eqref{eq:hom},
    \[
    e^{U_{\linf{d}}(z_d^*/\normB{z_d^*})}=\frac{\beta_d}{d\sin(\pi/(2d))}=\gamma_d.
    \]
    This proves the equality.
    
    For $E\in\{\ell_1,\ell_\infty,c_0\}$, the span $F$ of the first $d$ unit vectors is isometric to $\ell_1^d$ or $\linf{d}$, and the coordinate projection $\pi_F\colon E\to F$ has norm one. If $P\in\Pol({}^nF)$, then $\|P\circ\pi_F\|=\|P\|$ and the complexification of $P\circ\pi_F$ coincides with $\tP$ on $\widetilde F$. Since $B_F\subseteq B_E$, \eqref{eq:Bochnak-decomposition} gives $\|z\|_{\mathrm B,E}\leq\|z\|_{\mathrm B,F}$ for $z\in\widetilde F$. Therefore $\cb(n,E)\geq\cb(n,F)$ for every $n$, and hence $\cb(E)\geq\gamma_d$ for every $d\in\N$. Letting $d\to\infty$ and using \eqref{eq:Bochnak-universal} completes the proof.
\end{proof}

\begin{corollary}\label{cor:Bochnak-square}
    We have
    \[
    \cb(\ell_1^2)=\cb(\linf{2})=\frac{e^{2G/\pi}}{\sqrt2} \approx 1.79162.
    \]
\end{corollary}

\begin{proof}
    By Theorem~\ref{thm:cube}, $\beta_2=e^{2G/\pi}$, so \eqref{eq:gamma} gives $\gamma_2=\beta_2/(2\sin(\pi/4))=e^{2G/\pi}/\sqrt2$. The result follows from Theorem~\ref{thm:bochnak}.
\end{proof}

\begin{proposition}\label{rem:Bochnak-ratio}
    Let $d\in\N$ and $E\in\{\ell_1^d,\linf{d}\}$. For every $z\in\C^d=\widetilde E$, we have
    \begin{equation}\label{eq:Bochnak-Taylor-equivalence}
        \normT{z}\leq\normB{z}\leq d\sin\left(\frac{\pi}{2d}\right)\normT{z},
    \end{equation}
    and both constants are optimal. Moreover,
    \[
    \ct(E)=d\sin\left(\frac{\pi}{2d}\right)\cb(E).
    \]
    In particular,
        $$
        \ct(\ell_1^d)=\ct(\linf{d})=\beta_d.
        $$
\end{proposition}

\begin{proof}
    Put $\kappa_d:=d\sin(\pi/(2d))$. The left inequality in \eqref{eq:Bochnak-Taylor-equivalence} holds in every real Banach space, since the Taylor norm is the smallest reasonable norm, and it is an equality for $z\in E$.

    Let $E=\linf{d}$. By \eqref{eq:Bochnak-perimeter}, increasing the radii of the coordinates to one cannot decrease $\normB{z}$. With the notation for the gaps $L_j$ used in the proof of Theorem~\ref{thm:cube}, we get $\normB{z}=\sum_{j=1}^d\sin(L_j/2)$ for $z\in\T^d$. Concavity of $\sin$ on $[0,\pi/2]$ gives $\sup_{\normT{z}\leq1}\normB{z}=\kappa_d$, and the supremum is attained at $z_d^*$.

    Let now $E=\ell_1^d$. We use the bilinear pairing $\ip{z}{w}=\sum_{j=1}^d z_jw_j$ on $\C^d$ and the following duality, valid for every finite-dimensional real space $F$ (it is the identity $(F\otimes_\pi\ell_2^2)^*=F^*\otimes_\varepsilon\ell_2^2$; see~\cite[p.~12]{MST}): for $w=f+ig\in\widetilde{F^*}$,
    \begin{equation}\label{eq:Bochnak-Taylor-duality}
        \sup\left\{|\ip{z}{w}|\colon z\in\widetilde F,\ \|z\|_{\mathrm B,F}\leq1\right\}=\|w\|_{\mathrm T,F^*}.
    \end{equation}
    Indeed, since the Bochnak unit ball is the complex absolutely convex hull of $B_F$, the left-hand side equals
    \[
    \sup_{u\in B_F}|f(u)+ig(u)|=\sup_{u\in B_F}\sup_{t\in\R}\bigl(f(u)\cos t+g(u)\sin t\bigr)=\sup_{t\in\R}\|f\cos t+g\sin t\|.
    \]
    Applying \eqref{eq:Bochnak-Taylor-duality} to $F=\linf{d}$ and, together with the Hahn--Banach theorem, to $F=\ell_1^d$, we obtain for $z\in\C^d$
    \[
    \|z\|_{\mathrm T,\ell_1^d}=\sup_{\|w\|_{\mathrm B,\linf{d}}\leq1}|\ip{z}{w}|,
    \qquad
    \|z\|_{\mathrm B,\ell_1^d}=\sup_{\|w\|_{\mathrm T,\linf{d}}\leq1}|\ip{z}{w}|.
    \]
    If $\|w\|_{\mathrm T,\linf{d}}\leq1$, then $\|w\|_{\mathrm B,\linf{d}}\leq\kappa_d$ by the previous case. Hence $\|z\|_{\mathrm B,\ell_1^d}\leq\kappa_d\|z\|_{\mathrm T,\ell_1^d}$. The constant is attained at $z=z_d^*/d$. Indeed, $\normB{z}=1$, while $h_z(t)=d^{-1}\sum_{k=0}^{d-1}|\cos(t-k\pi/d)|$ and, by the equality case in the proof of Lemma~\ref{lem:Bochnak-angles}, on each interval between consecutive zeros of the cosines $h_z$ equals $A\cos s$ in the centered coordinate, with $2A\sin(\pi/(2d))=2/d$. Thus $\normT{z}=\max h_z=A=1/\kappa_d$.

    Finally, for every real Banach space $E$ for which $\normB{\cdot}\leq\kappa\normT{\cdot}$ on $\widetilde E$, \eqref{eq:constants} and \eqref{eq:hom} give $e^{U_E(z)}\leq\cb(E)\normB{z}\leq\kappa\,\cb(E)\normT{z}$, and hence
    \begin{equation}\label{eq:ct-cb}
        \ct(E)\leq\kappa\,\cb(E).
    \end{equation}
    For $E=\linf{d}$ this is an equality, since $\ct(\linf{d})=\beta_d=\kappa_d\gamma_d=\kappa_d\cb(\linf{d})$ by Theorems~\ref{thm:cube} and~\ref{thm:bochnak}. For $E=\ell_1^d$, \eqref{eq:ct-cb} and Theorem~\ref{thm:bochnak} give $\ct(\ell_1^d)\leq\kappa_d\gamma_d=\beta_d$. Conversely, the point $z=\kappa_dz_d^*/d$ satisfies $\normT{z}=1$ and, by Lemma~\ref{lem:Bochnak-angles} and \eqref{eq:hom}, $e^{U_{\ell_1^d}(z)}=\kappa_d\gamma_d=\beta_d$. Hence $\ct(\ell_1^d)=\beta_d$ by \eqref{eq:constants}.
\end{proof}

\begin{remark}
    For $d\geq3$ the spaces $\ell_1^d$ and $\linf{d}$ are not isometric, but they have the same Taylor and Bochnak complexification constants, namely $\beta_d$ and $\gamma_d$, and the same optimal constant $d\sin(\pi/(2d))$ in \eqref{eq:Bochnak-Taylor-equivalence}. This constant increases to $\pi/2$ as $d\to\infty$. For comparison, every reasonable norm $\|\cdot\|_\nu$ satisfies $\normT{\cdot}\leq\|\cdot\|_\nu\leq2\normT{\cdot}$, and $\normB{e_1+ie_2}=2\normT{e_1+ie_2}$ in $\ell_2^2$ \cite[Proposition~3 and p.~12]{MST}. Thus the optimal constant in $\normB{\cdot}\leq\kappa\normT{\cdot}$ is $2$ for every Hilbert space of dimension at least two, and \eqref{eq:ct-cb} is again an equality there, since $\ct(E)=2$ by Corollary~\ref{cor:Euclidean} and $\cb(E)=1$ by Theorem~\ref{thm:Bochnak-Hilbert}.
\end{remark}

\begin{remark}\label{rem:Bochnak-slice}
    For $d\geq2$, consider the point $z_d^*$ and the subspace $L_d$ of Remark~\ref{rem:slice}. Although $U_{L_d}(z_d^*)=U_{\linf{d}}(z_d^*)$, the two Bochnak norms need not coincide (the Bochnak norm does not respect subspaces in general; see~\cite[p.~15]{MST} and~\cite{FM}). In fact, writing $a_d=\pi/(2d)$, we have
    \[
    \|z_d^*\|_{\mathrm B,L_d}=2\cos a_d,\qquad \|z_d^*\|_{\mathrm B,\linf{d}}=d\sin a_d.
    \]
    The second equality follows from \eqref{eq:Bochnak-perimeter}. For the first one, work in the real coordinates $(s,t)\mapsto sx_d+ty_d$, in which $z_d^*$ corresponds to $(1,i)$ in the complexification and the vertices of $B_{L_d}$ are $\pm u_j/\cos a_d$, where $u_j=(\cos\theta_j,\sin\theta_j)$ and $\theta_j=(2j+1)a_d$ for $0\leq j\leq d-1$. Since
    \[
    (1,i)=\frac2d\sum_{j=0}^{d-1}e^{i\theta_j}u_j,
    \]
    \eqref{eq:Bochnak-decomposition} gives $\|z_d^*\|_{\mathrm B,L_d}\leq2\cos a_d$. Conversely, the real-linear map $(s,t)\mapsto(s-it)\cos a_d$ has modulus at most one on $B_{L_d}$. Its complex-linear extension thus has modulus at most one on the Bochnak unit ball and takes the value $2\cos a_d$ at $(1,i)$. This proves the claimed equality. Consequently, the quotient of the two norms is
    \[
    \frac{\|z_d^*\|_{\mathrm B,L_d}}{\|z_d^*\|_{\mathrm B,\linf{d}}}=\frac4\pi a_d\cot a_d,
    \]
    which is strictly greater than one for $d>2$ and tends to $4/\pi$ as $d\to\infty$.
\end{remark}

\subsection{Bochnak constants and the geometry of Banach spaces}

For $d\in\N$ define
\begin{equation}\label{eq:Bochnak-restricted}
        B_d(E):=\sup\left\{e^{U_E(\sum_{j=1}^d r_j e^{i\theta_j}u_j)}\colon u_j\in B_E,\ \theta_j\in\R,\ r_j\geq0,\ \sum_{j=1}^d r_j=1\right\}.
\end{equation}
By the triangle inequality, every $z=\sum_{j=1}^dr_je^{i\theta_j}u_j$ as in \eqref{eq:Bochnak-restricted} satisfies $h_z(t)\leq\sum_{j=1}^dr_j|\cos(t-\theta_j)|$, so Lemma~\ref{lem:Bochnak-angles} gives $B_d(E)\leq\gamma_d$. Moreover,
\[
B_1(E)=1,\qquad \cb(E)=\sup_{d\in\N}B_d(E).
\]
The first identity follows from \eqref{eq:hom}, since $e^{U_E(e^{i\theta}u)}=\|u\|$ for $u\in E$. For the second one, note first that every $z$ as in \eqref{eq:Bochnak-restricted} satisfies $\normB{z}\leq\sum_jr_j=1$ by \eqref{eq:Bochnak-decomposition}, so that $B_d(E)\leq\cb(E)$ by \eqref{eq:constants}. Conversely, let $\normB{z}\leq1$. By \eqref{eq:hom}, $e^{U_E(z)}=\lim_{\rho\to1^-}e^{U_E(\rho z)}$, so it suffices to bound $e^{U_E(w)}$ for $\normB{w}<1$. By \eqref{eq:Bochnak-decomposition}, such a $w$ has a representation $w=\sum_{j=1}^m a_je^{i\theta_j}u_j$ with $u_j\in B_E$ and cost $s:=\sum_ja_j<1$. If $s=0$, then $w=0$; otherwise $w=s\,w'$, where $w'=\sum_{j=1}^m(a_j/s)e^{i\theta_j}u_j$ has a representation of cost one with $m$ terms, and \eqref{eq:hom} gives $e^{U_E(w)}=s\,e^{U_E(w')}\leq B_m(E)$. By \eqref{eq:constants}, $\cb(E)\leq\sup_dB_d(E)$. We pass through points with $\normB{w}<1$ because, when $E$ is infinite-dimensional, a point with $\normB{z}=1$ need not have a finite representation of cost one.

We shall relate these quantities to $J$-convexity. For $d\in\N$, put
\[
j_d(E):=\sup_{u_1,\ldots,u_d\in B_E}
\min_{1\leq k\leq d}\frac1d\left\|\sum_{j=1}^k u_j-\sum_{j=k+1}^d u_j\right\|.
\]
In the terminology of~\cite{Wenzel}, $E$ is $J(d,\eps)$-convex essentially when $j_d(E)\leq1-\eps$, and the quantity $J_d(E)$ defined there equals $1-j_d(E)$. A theorem of James~\cite[Theorem~5 and Lemma~B]{James72} states that $E$ is superreflexive if and only if $j_d(E)<1$ for some $d\in\N$; see also~\cite[Theorem~1]{Wenzel}.

\begin{theorem}\label{thm:Bochnak-superreflexive}
    Let $E$ be a nonzero real Banach space. For every $d\in\N$, we have $B_d(E)=\gamma_d$ if and only if $j_d(E)=1$. Moreover, $\cb(E)=4/\pi$ if and only if $E$ is not superreflexive.
\end{theorem}

\begin{proof}
	Throughout the proof we use that $e^{i(\theta+\pi)}u=e^{i\theta}(-u)$, so that in any representation as in \eqref{eq:Bochnak-restricted} the angles may be taken in $[0,\pi)$ by absorbing signs into the vectors. We also use that multiplying $z$ by a unimodular scalar $e^{-i\alpha}$ preserves the cost of its representations and the value of $e^{U_E(z)}$, since it only replaces $h_z$ by $h_z(\cdot+\alpha)$ and the angles $\theta_j$ by $\theta_j-\alpha$. Finally, for $s_0\in(0,\pi)$ and $t=s_0+\pi/2$ we have $\cos(t-s)=\sin(s-s_0)$, which, for $s\in[0,\pi]$, vanishes only at $s=s_0$, is negative for $s<s_0$ and positive for $s>s_0$.
	
	Assume that $j_d(E)=1$ and fix $0<\eps<1$. Choose $u_1,\ldots,u_d\in B_E$ such that
	\[
	\left\|\sum_{j=1}^k u_j-\sum_{j=k+1}^d u_j\right\|>d-\eps,
	\]
	for every $1\leq k\leq d$. For each $k$, a norming functional then takes values greater than $1-\eps$ on each of the signed summands. Set $\theta_j=(j-1)\pi/d\in[0,\pi)$ and $z=d^{-1}\sum_{j=1}^d e^{i\theta_j}u_j$. For each $t$, the function $s\mapsto\cos(t-s)$ has exactly one zero in every interval of length $\pi$, so, up to a common sign, the signs of $\cos(t-\theta_j)$ change at most once as $j$ increases. Applying the corresponding norming functional gives
	\[
	\frac{1-\eps}{d}\sum_{j=1}^d|\cos(t-\theta_j)|\leq h_z(t)\leq\frac1d\sum_{j=1}^d|\cos(t-\theta_j)|.
	\]
	The equality case in Lemma~\ref{lem:Bochnak-angles} gives $B_d(E)\geq(1-\eps)\gamma_d$. Letting $\eps\to0^+$ and recalling that $B_d(E)\leq\gamma_d$ for every real Banach space $E$, we obtain $B_d(E)=\gamma_d$.
	
	Conversely, assume that $B_d(E)=\gamma_d$ and choose a sequence $z_l=\sum_{j=1}^d r_{j,l}e^{i\theta_{j,l}}u_{j,l}$ as in \eqref{eq:Bochnak-restricted} such that $e^{U_E(z_l)}\to\gamma_d$, with $\theta_{j,l}\in[0,\pi)$. Passing to a subsequence, we may assume that $r_{j,l}\to r_j$ and $\theta_{j,l}\to\theta_j\in[0,\pi]$ for every $j$. Put $H(t)=\sum_jr_j|\cos(t-\theta_j)|$. The functions $h_{z_l}$ are uniformly bounded and equicontinuous, so, passing to a further subsequence, they converge uniformly to some $h$, and $0\leq h\leq H\leq1$ because $h_{z_l}(t)\leq\sum_jr_{j,l}|\cos(t-\theta_{j,l})|$. By the reverse Fatou inequality and Lemma~\ref{lem:Bochnak-angles},
	\[
	\log\gamma_d\leq\log2+\frac1\pi\int_0^\pi\log h(t)\,dt
	\leq\log2+\frac1\pi\int_0^\pi\log H(t)\,dt\leq\log\gamma_d.
	\]
	The equality case in the lemma implies that $r_j=1/d$ for every $j$ and that $\theta_1,\ldots,\theta_d$ are equally spaced modulo $\pi$; in particular, they are pairwise distinct modulo $\pi$. Multiplying every $z_l$ by $e^{-i\alpha}$ with $\alpha=\theta_1-\pi/(2d)$, and taking again the angles in $[0,\pi)$, we may assume that the limiting angles are $\theta_j\in(0,\pi)$, pairwise distinct, and, after relabelling the indices, $\theta_1<\cdots<\theta_d$; then $\theta_{1,l}<\cdots<\theta_{d,l}$ for large $l$. In particular, $H$ vanishes only at finitely many points and $\log H$ is integrable. Equality in the middle inequality and $\log h\leq\log H$ then give $\log h=\log H$ almost everywhere, and continuity implies $h=H$.
	
	Fix $1\leq k\leq d$, choose $s_0\in(\theta_k,\theta_{k+1})$ if $k<d$ and $s_0\in(\theta_d,\pi)$ if $k=d$, and put $t=s_0+\pi/2$. Then $\cos(t-\theta_j)<0$ for $j\leq k$ and $\cos(t-\theta_j)>0$ for $j>k$, so these signs are, up to a common sign, those of the $k$th signed sum defining $j_d(E)$, and none of these cosines vanishes. For large $l$ the signs of $\cos(t-\theta_{j,l})$ are the same, and all $r_{j,l}|\cos(t-\theta_{j,l})|$ are bounded below by a positive constant. If $f_l\in B_{E^*}$ norms $\sum_j r_{j,l}\cos(t-\theta_{j,l})u_{j,l}$, then
	\[
	\sum_j r_{j,l}|\cos(t-\theta_{j,l})|
	\left(1-\sgn(\cos(t-\theta_{j,l}))f_l(u_{j,l})\right)
	=\sum_jr_{j,l}|\cos(t-\theta_{j,l})|-h_{z_l}(t)\longrightarrow H(t)-h(t)=0.
	\]
	Since all summands are nonnegative, the functional takes values tending to one on each of the signed vectors. The same choice of the vectors $u_{j,l}$ works for each $k$, so $j_d(E)=1$.
	
	Consequently, if $E$ is not superreflexive, then $j_d(E)=1$ for every $d$ and hence $\cb(E)=\sup_d B_d(E)=4/\pi$. For the converse, assume that $\cb(E)=4/\pi$. Choose finite representations of cost one,
	\[
	z_l=\sum_j r_{j,l}e^{i\theta_{j,l}}u_{j,l},
	\qquad
	e^{U_E(z_l)}\longrightarrow\frac4\pi,
	\]
	with $\theta_{j,l}\in[0,\pi)$, and let $\mu_l=\sum_j r_{j,l}\delta_{\theta_{j,l}}$ be the corresponding probability measures on $[0,\pi]$. Passing to a subsequence, we may assume that $\mu_l$ converges weakly to a probability measure $\mu$ on $[0,\pi]$ and that $h_{z_l}$ converges uniformly to $h$. Put $H_l(t)=\int|\cos(t-s)|\,d\mu_l(s)$ and $H(t)=\int|\cos(t-s)|\,d\mu(s)$, so that $h_{z_l}\leq H_l\to H$ pointwise and $h\leq H$. The reverse Fatou inequality and Jensen's inequality give
	\[
	\log\left(\frac2\pi\right)
	\leq\frac1\pi\int_0^\pi\log h(t)\,dt
	\leq\log\left(\frac1\pi\int_0^\pi h(t)\,dt\right)
	\leq\log\left(\frac1\pi\int_0^\pi H(t)\,dt\right)=\log\left(\frac2\pi\right).
	\]
	Thus $h=H=2/\pi$. To identify $\mu$, we use the uniformly convergent Fourier series
	\[
	|\cos u|=\frac2\pi+\frac4\pi\sum_{n=1}^\infty\frac{(-1)^{n+1}}{4n^2-1}\cos(2nu).
	\]
	Writing $\widehat\mu(n)=\int e^{2ins}\,d\mu(s)$, we get
	\[
	H(t)=\frac2\pi+\frac4\pi\sum_{n=1}^\infty\frac{(-1)^{n+1}}{4n^2-1}\re\bigl(e^{2int}\,\overline{\widehat\mu(n)}\bigr).
	\]
	Since $H$ is constant and the Fourier coefficients of a continuous $\pi$-periodic function are unique, $\widehat\mu(n)=0$ for every $n\geq1$. Hence $\int p\,d\mu=\frac1\pi\int_0^\pi p(s)\,ds$ for every trigonometric polynomial $p$ in $e^{2is}$, and, by the Weierstrass approximation theorem, for every continuous function $p$ on $[0,\pi]$ with $p(0)=p(\pi)$. Testing with continuous functions with values in $[0,1]$, equal to one at $0$ and $\pi$ and supported in $[0,\delta)\cup(\pi-\delta,\pi]$, shows that $\mu(\{0,\pi\})\leq2\delta/\pi$ for every $\delta>0$, so $\mu(\{0,\pi\})=0$; and approximating indicators of closed intervals $I\subseteq(0,\pi)$ by continuous functions vanishing near $0$ and $\pi$ shows that $\mu(I)=|I|/\pi$. Thus $\mu$ is the uniform probability measure on $[0,\pi]$.
	
	Fix $d\in\N$ and choose $d$ closed intervals $I_1,\ldots,I_d$ of positive length in $(0,\pi)$, ordered from left to right and separated by open gaps. For each $k$, form the weighted average $v_{k,l}$ of those $u_{j,l}$ whose angle lies in $I_k$, with the weights $r_{j,l}$ normalized by the mass $\mu_l(I_k)$. These averages belong to $B_E$ by convexity. Since $\mu$ has no atoms, $\mu_l(I_k)\to\mu(I_k)=|I_k|/\pi>0$. For each $1\leq k<d$, choose $s_0$ in the gap between $I_k$ and $I_{k+1}$, and, for $k=d$, choose $s_0\in(0,\pi)$ to the right of $I_d$; put $t=s_0+\pi/2$. Then $\cos(t-s)$ is negative on $I_1,\ldots,I_k$, positive on $I_{k+1},\ldots,I_d$, and its absolute value is bounded below on all of them. Since $H_l(t)-h_{z_l}(t)\to H(t)-h(t)=0$, arguing as above with a norming functional shows that the corresponding signed sum of $v_{1,l},\ldots,v_{d,l}$ has norm tending to $d$. As the averages do not depend on $k$, this proves $j_d(E)=1$ for every $d$, which concludes the proof.
\end{proof}

\begin{remark}\label{rem:Bochnak-j2}
    In particular, $B_2(E)=\gamma_2$ if and only if $E$ contains almost isometric copies of $\ell_1^2$, that is, for every $\eps>0$ there is a linear map $T\colon\ell_1^2\to E$ with $(1-\eps)\|w\|_1\leq\|Tw\|\leq\|w\|_1$. Indeed, if $j_2(E)=1$, then for each $0<\eps<1$ there exist $u,v\in B_E$ such that $\|u-v\|,\|u+v\|>2-\eps$; these are the terms with $k=1$ and $k=2$ in the definition of $j_2(E)$. Norming functionals for these two vectors yield
    \[
    (1-\eps)(|s|+|t|)\leq\|su+tv\|\leq|s|+|t|,
    \]
    for every $s,t\in\R$. The converse is immediate, and the assertion follows from Theorem~\ref{thm:Bochnak-superreflexive}.
\end{remark}

For $z=x+iy\in\widetilde E$, consider the quantity introduced in~\cite{FM},
\begin{equation}\label{eq:FM}
    \mathfrak B(z):=\inf_{t\in[0,2\pi]}\bigl(\|x\cos t-y\sin t\|+\|x\sin t+y\cos t\|\bigr).
\end{equation}
Writing $u_t:=x\cos t-y\sin t$ and $v_t:=x\sin t+y\cos t$, we have $e^{it}z=u_t+iv_t$, so that $z=e^{-it}u_t+ie^{-it}v_t$ is a two-term representation of $z$ whose phases differ by $\pi/2$. Hence $\mathfrak B(\lambda z)=\mathfrak B(z)$ for $\lambda\in\T$ and (see also \cite[Proposition~2]{MST}), by \eqref{eq:Bochnak-decomposition}, \eqref{eq:hom} and \eqref{eq:Bochnak-restricted},
\begin{equation}\label{eq:FM-chain}
    \normB{z}\leq\mathfrak B(z),\qquad e^{U_E(z)}\leq B_2(E)\,\mathfrak B(z),
\end{equation}
for $z\in\widetilde E$. It was proved in~\cite{FM} that $\normB{\cdot}=\mathfrak B$ on $\widetilde E$ if and only if $E$ is a Hilbert space. The next theorem relates this characterization to the Bochnak complexification constants.

\begin{theorem}\label{thm:Bochnak-Hilbert}
    For every nonzero real Banach space $E$, the following are equivalent:
    \begin{itemize}
        \item[(i)] $E$ is a Hilbert space.
        \item[(ii)] $\cb(E)=1$.
        \item[(iii)] $B_2(E)=1$.
        \item[(iv)] $e^{U_E(z)}\leq\mathfrak B(z)$ for every $z\in\widetilde E$.
        \item[(v)] $\normB{z}=\mathfrak B(z)$ for every $z\in\widetilde E$.
    \end{itemize}
    Moreover, if $E$ is a Hilbert space, then $e^{U_E(z)}=\normB{z}=\mathfrak B(z)$ for every $z\in\widetilde E$.
\end{theorem}

\begin{proof}
    The equivalence of (i) and (v) is the main result of~\cite{FM}. We prove (i)$\Rightarrow$(ii)$\Rightarrow$(iii)$\Rightarrow$(iv)$\Rightarrow$(i) and the last assertion, which contains (i)$\Rightarrow$(v).

    Assume first that $E$ is a Hilbert space. By multiplying $z=x+iy$ by a unimodular scalar we may assume that $x$ and $y$ are orthogonal. Indeed, if $t_0$ maximizes $\|x\cos t+y\sin t\|^2$, then the derivative at $t_0$ vanishes, which says that the real and imaginary parts of $e^{-it_0}z$ are orthogonal. Writing $a=\|x\|$ and $b=\|y\|$, we have
    \[
    \frac1\pi\int_0^\pi\log|a\cos t+ib\sin t|\,dt=\log\left(\frac{a+b}{2}\right)
    \]
    for $a,b\geq0$, $a+b>0$, by writing the expression inside the modulus as $\frac{a+b}{2}e^{it}+\frac{a-b}{2}e^{-it}$ and  using that $\frac1{2\pi}\int_0^{2\pi}\log|e^{i\theta}-c|\,d\theta=\log\max\{1,|c|\}$ for $c\in\C$ (a special case of Jensen's formula), with $c=-(a-b)/(a+b)$, $|c|\leq1$, after the substitution $\theta=2t$. Hence $e^{U_E(z)}=a+b$. The Bochnak norm of $z$ also equals $a+b$ (see also \cite[Proposition~3]{FM}). Indeed, the decomposition $x+iy$ gives the upper bound, while, when $a,b>0$, the real-linear contraction $F\colon E\to\C$ defined by $F(u)=\ip{u}{x/a}-i\ip{u}{y/b}$ has a complex-linear extension $\widetilde F(v+iw)=F(v)+iF(w)$ of norm at most one for the Bochnak norm. As $\widetilde F(z)=a+b$, the reverse inequality follows. The cases $a=0$ or $b=0$ follow from homogeneity. Finally, taking $t=0$ in \eqref{eq:FM} and using \eqref{eq:FM-chain}, we get $a+b=\normB{z}\leq\mathfrak B(z)\leq\|x\|+\|y\|=a+b$. Since the three quantities are invariant under multiplication by unimodular scalars, this proves $e^{U_E}=\normB{\cdot}=\mathfrak B$ on $\widetilde E$ and, by \eqref{eq:constants}, $\cb(E)=1$. The implication (ii)$\Rightarrow$(iii) is immediate, and (iii)$\Rightarrow$(iv) follows from \eqref{eq:FM-chain}.

    Now assume that (iv) holds. Let $F$ be any real two-dimensional subspace of $E$. Since $U_F$ and the quantity \eqref{eq:FM} computed in $F$ are the restrictions to $\widetilde F$ of $U_E$ and $\mathfrak B$, the space $F$ also satisfies (iv). Identify $F$ with $\R^2$ by choosing Euclidean coordinates, denote its unit ball by $K$, and let $r_K(\theta)$ and $h_K(\theta)$ be its radial and support functions, respectively. Write $e_\theta:=(\cos\theta,\sin\theta)$ and $v_\theta=e_{\theta+\pi/2}$. For each $\theta$, choose $c\in\R$ minimizing $\|v_\theta+ce_\theta\|$. The minimum is $1/h_K(\theta+\pi/2)$, because the line $\{v_\theta+ce_\theta\colon c\in\R\}$ is $\{p\colon\ip{p}{v_\theta}=1\}$ and the largest $v_\theta$ coordinate of a point in $K$ equals $h_K(\theta+\pi/2)$. These minimizing values of $c$ are uniformly bounded by equivalence of norms on $F$.

    Fix $t>0$ and let $\sigma\in(-\pi/2,\pi/2)$ be defined by $\tan\sigma=tc$. For $z=e_\theta+itv_\theta$, the vectors in \eqref{eq:FM} corresponding to the angle $\sigma$ are
    \[
    u_\sigma=e_\theta\cos\sigma-tv_\theta\sin\sigma,\qquad v_\sigma=e_\theta\sin\sigma+tv_\theta\cos\sigma=t\cos\sigma\,(v_\theta+ce_\theta).
    \]
    Since $|\sin\sigma|\leq t|c|$ and $\|e_\theta\|=1/r_K(\theta)$, (iv) gives
    \[
    e^{U_F(e_\theta+itv_\theta)}\leq\|u_\sigma\|+\|v_\sigma\|
    \leq\frac{1}{r_K(\theta)}+t^2|c|\,\|v_\theta\|+\frac{t}{h_K(\theta+\pi/2)}.
    \]
    Hence, for $t>0$,
    \begin{align*}
            U_F(e_\theta+itv_\theta)-\log\|e_\theta\|
            &\leq\log\left(1+t^2|c|\,\|v_\theta\|\,r_K(\theta)+t\frac{r_K(\theta)}{h_K(\theta+\pi/2)}\right)\\
            &\leq t\frac{r_K(\theta)}{h_K(\theta+\pi/2)}+O(t^2),
    \end{align*}
    uniformly in $\theta$. Averaging the left-hand side over $\theta\in[0,2\pi]$ yields $\log(1+t)$. Indeed, for each fixed $s$ the vector $e_\theta\cos s+tv_\theta\sin s$ is a rotation through $\theta$ of a vector of Euclidean length $|\cos s+it\sin s|$. After integrating in $\theta$, the terms involving the logarithm of the norm of the rotating unit vector cancel, and the mean logarithm formula used above, in the form $\frac1\pi\int_0^\pi\log|\cos s+it\sin s|\,ds=\log\frac{1+t}2$, gives the assertion.

    Dividing by $t$ and letting $t\to0^+$, we conclude that
    \[
    1\leq\frac1{2\pi}\int_0^{2\pi}\frac{r_K(\theta)}{h_K(\theta+\pi/2)}\,d\theta
    \leq\frac{\sqrt{|K|\,|K^\circ|}}{\pi}\leq1.
    \]
The second inequality follows from Cauchy--Schwarz and the area formulas
	\[
	|K|=\frac12\int_0^{2\pi}r_K(\theta)^2\,d\theta,\qquad
	|K^\circ|=\frac12\int_0^{2\pi}h_K(\theta)^{-2}\,d\theta,
	\]
where $K^\circ:=\{y\in\R^2\colon\ip{x}{y}\leq1\text{ for every }x\in K\}$ is the polar body of $K$. The second formula holds because the radial function of $K^\circ$ is $r_{K^\circ}(\theta)=1/h_K(\theta)$, since $\rho e_\theta\in K^\circ$ if and only if $\rho h_K(\theta)\leq1$. The last inequality is the Blaschke--Santal\'o inequality $|K|\,|K^\circ|\leq\pi^2$ for centrally symmetric convex bodies~\cite{BK}, whose equality case implies that $K$ is an ellipse. Thus every two-dimensional subspace of $E$ is Euclidean, so the parallelogram identity holds on $E$.

\end{proof}

\begin{remark}\label{rem:FM}
    Conditions (ii)--(iv) are increasingly weak requirements of the same kind: by \eqref{eq:constants} and \eqref{eq:Bochnak-restricted}, they say that $e^{U_E}$ is bounded, respectively, by $\normB{\cdot}$, by the infimum of the costs of all two-term representations, and by the infimum $\mathfrak B$ of the costs of those two-term representations whose phases differ by $\pi/2$. In contrast, (v) compares $\mathfrak B$ with $\normB{\cdot}$ and involves no polynomials. The inequality $\normB{\cdot}\leq\mathfrak B$ may be strict: for $E=\ell_1^2$ and $z=e_1+e_2+ie_2$ we have $\normB{z}=\sqrt2+1$, whereas $\mathfrak B(z)=2\sqrt2$~\cite{FM}.
\end{remark}

\subsection{Optimal Bochnak constants in fixed dimension}\label{sec:dimension}

We next determine the largest possible Bochnak complexification constant among all real Banach spaces of a given finite dimension. We shall use the following auxiliary estimates.

Write $a=2/\pi$ and let $I(H)=\pi^{-1}\int_0^\pi\log H(t)\,dt$. As above, we identify the support function of an origin-symmetric compact convex set $K\subset\R^2$ with the $\pi$-periodic function $H(t)=\max_{v\in K}\ip{v}{(\cos t,\sin t)}$.

\begin{lemma}\label{dim:near}
    Assume $H$ is such a support function, its mean is $a$, and $I(H)\ge\log(\gamma_3/2)$. Then
    \[
    0.523<\min H\le\max H<0.710.
    \]
\end{lemma}
\begin{proof}
    Set $\Phi(v)=v/a-1-\log(v/a)$. Then
    \[
    \frac1\pi\int_0^\pi \Phi(H(t))\,dt=\log a-I(H)
    \le \log\frac{4}{\pi\gamma_3}<0.00091 .
    \]
    Here and below, every decimal bound reduces to the integral of a polynomial with rational coefficients, as detailed at the end of the proof. All of these bounds, in this lemma, in Lemma~\ref{lem:Bochnak-joint} and in the proof of Theorem~\ref{thm:Bochnak-dimension}, are checked in exact rational arithmetic by the script
    \[
    \texttt{verify\_bochnak\_bounds.py},
    \]
    available as an ancillary file with the arXiv version of this paper, which uses only $3.14159<\pi<3.14160$.

    If $\max H\ge M=0.710$, center the angular variable at a maximizing direction. A point of largest Euclidean norm in $K$ gives
    $H(\pm t)\ge M\cos t$. For $0\le t\le0.45$ we thus have
    $H(\pm t)/a-1\ge X(t)>0$, where
    \[
    X(t)=\tfrac{3.14159}{2}M(1-t^2/2)-1.
    \]
    Since $\Phi$ increases above $a$, its mean is at least
    \[
    \frac{2}{3.14160}\int_0^{0.45}
    \left(\frac{X(t)^2}{2}-\frac{X(t)^3}{3}\right)\,dt>0.00095.
    \]
    If $\min H\le m=0.523$, center the variable at a minimizing direction. By the previous case, $\max H<M$, so the set $K$ lies in the disk of radius $M$; it also lies in the strip $|v_1|\le\min H\le m$. If $\min H=m'<m$, the support function of the intersection of the disk with the strip $|v_1|\leq m'$ is bounded by the corresponding expression with $m$, because $m'\cos t+\sqrt{M^2-m'^2}\sin t$ is increasing in $m'$ whenever $M\cos t>m'$. For $0\le t\le 1/4$ the support of their intersection gives
    \[
    H(\pm t)\le m\cos t+\sqrt{M^2-m^2}\sin t
    \le m+0.481t-0.26t^2.
    \]
    Indeed $M\cos t>m$ on this interval, and
    $\cos t\le1-t^2/2+t^4/24$. Put
    $Y(t)=1-\tfrac{3.14160}{2}(m+0.481t-0.26t^2)>0$ there. The mean of $\Phi(H)$ is at least
    \[
    \frac{2}{3.14160}\int_0^{1/4}
    \left(\frac{Y(t)^2}{2}+\frac{Y(t)^3}{3}\right)\,dt>0.00093 .
    \]
    Both estimates contradict the first display.

    For the initial numerical bound use the derivative of $g$ in Lemma~\ref{lem:Bochnak-angles}. With $b=\pi/6$ and $v=1-u\cot u$ we have
    \[
    \log\frac{4}{\pi\gamma_3}
    =\frac1b\int_0^b\bigl(-\log(1-v)-v\bigr)\,du .
    \]
    For $0\le u\le B=3.14160/6$,
    \[
    0\le v=\frac{\int_0^u t\sin t\,dt}{\sin u}
    \le\frac{u^2}{3}\frac{1-u^2/10+u^4/280}{1-u^2/6}
    \le W(u):=\frac{u^2}{3}(1+u^2/13)<0.1,
    \]
    using the sine series and the continuous value at zero. Thus
    $-\log(1-v)-v\le W^2/2+W^3/2.7$. The latter polynomial is increasing, and its mean on $[0,B]$ is less than $0.00091$ by direct integration. Here, as in the other polynomial estimates, the decimal numbers are rational numbers and the two bounds for $\pi$ used are $3.14159<\pi<3.14160$.
\end{proof}

\begin{lemma}\label{dim:group}
    Let $\dim E=D$, $u_j\in B_E$, and let $p_j>0$ sum to one over a finite index set. Define
    \[
    h(t)=\left\|\sum_j p_j\sin(t-\theta_j)u_j\right\|,\qquad
    H(t)=\sum_j p_j|\sin(t-\theta_j)|,\qquad
    \Delta=\int_0^\pi(H-h)\,dt .
    \]
    There is a sum $H_0(t)=\sum_{k=1}^r p'_k|\sin(t-\theta'_k)|$ with
    $r\le D$, $p'_k\ge0$, $H_0\le H$ and $0\le 1-\sum_k p'_k\le2\Delta$.
\end{lemma}
\begin{proof}
    Choose functionals $f_t\in B_{E^*}$ norming the vector in $h(t)$, and set
    $b_j(t)=f_t(u_j)$ and $s_j(t)=\sgn(\sin(t-\theta_j))$. Use
    $f_{t+\pi}=-f_t$. We may take the choice measurable. For example, maximize
    $f(\sum_j p_j\sin(t-\theta_j)u_j)-\varepsilon |f|_2^2$ on the dual ball for an auxiliary Euclidean norm. The unique maximizers depend continuously on $t$ and converge as $\varepsilon\downarrow0$ to the norming functional of least Euclidean norm, by compactness and strict convexity. Since the vector changes sign when $t$ is replaced by $t+\pi$ and the penalty is even, this choice satisfies $f_{t+\pi}=-f_t$. Put
    \[
    d_j=\int_0^\pi |\sin(t-\theta_j)|\,|s_j(t)-b_j(t)|\,dt .
    \]
    Then $\sum_j p_j d_j=\Delta$ since $|s_j-b_j|=1-s_j b_j$ almost everywhere.

    Consider indices with $d_j<2$. We claim that any subset $J$ satisfying
    \begin{equation}\label{dim:sep}
        4(1-\cos(L_{ij}/2))>d_i+d_j
    \end{equation}
    for distinct $i,j\in J$ has at most $D$ elements, where $L_{ij}$ is circular distance modulo $\pi$. In fact the vectors $u_j$ in this subset are linearly independent. This is clear for a singleton since $u_j=0$ would imply $d_j=2$. Otherwise, if
    $\sum_{j\in J}c_j u_j=0$, then $\sum_{j\in J}c_j b_j(t)=0$. If $|J|\geq2$, the phases of the indices in $J$ are pairwise distinct modulo $\pi$, since \eqref{dim:sep} fails when $L_{ij}=0$; hence the two endpoints of each gap below correspond to distinct indices. Write
    $S(t)=\sum_{j\in J} c_j s_j(t)$. On a gap $I$ of length $L$ between successive phases of $J$ modulo $\pi$, $|S|$ has a constant value $S_I$. The integral of $\min_{j\in J}|\sin(t-\theta_j)|$ on this gap is
    $2(1-\cos(L/2))$, by taking the nearer endpoint. Hence,
    \[
    \sum_{j\in J}|c_j|d_j
    \ge \int_0^\pi |S(t)|\min_{j\in J}|\sin(t-\theta_j)|\,dt
    =\sum_I 2(1-\cos(|I|/2))S_I .
    \]
    If any $c_j$ is nonzero, at least one $S_I$ is positive, since the jump of $S$ at $\theta_j$ has modulus $2|c_j|$. The circular distance between the endpoints of a gap is at most its length. Hence, by \eqref{dim:sep}, the last sum is strictly greater than
    $\tfrac12\sum_{j\in J}d_j(S_{I_j^-}+S_{I_j^+})\ge\sum_{j\in J}|c_j|d_j$, where $I_j^-,I_j^+$ are the two adjacent gaps. This is a contradiction.

    Discard indices with $d_j\ge2$. Among the remaining indices choose one with smallest $d_i$ and group it with all indices $j$ for which
    \eqref{dim:sep} fails with $i$. Remove this group and repeat. The representatives satisfy \eqref{dim:sep}, so there are at most $D$ groups. In each group orient the unit phase vectors $v_j=\pm(\cos\theta_j,
    \sin\theta_j)$ towards its representative $v_i$, so
    $\ip{v_i}{v_j}=\cos L_{ij}$. Replace their weighted sum of absolute projections by the absolute projection of $\sum_j p_jv_j$ on
    $(\sin t,-\cos t)$. This gives $H_0\le H$. The loss of weight per group is
    \[
    \sum_j p_j-\left|\sum_j p_jv_j\right|_2
    \le\sum_j p_j(1-\cos L_{ij})\le2\sum_j p_jd_j
    \]
    because $1-\cos L\le4(1-\cos(L/2))\le d_i+d_j\le2d_j$ for grouped indices. Each discarded weight satisfies $p_j\leq p_jd_j/2\leq2p_jd_j$.
\end{proof}

\begin{lemma}\label{lem:Bochnak-joint}
    Assume $H$ is a support function as above with mean $a=2/\pi$ and $I(H)\geq\log(\gamma_2/2)$. Then
    \begin{equation}\label{dim:joint}
        \max H\left(\frac{2}{\min H}-0.994\pi\right)<1.
    \end{equation}
\end{lemma}

\begin{proof}
    Put $\Phi(v)=v/a-1-\log(v/a)$. The mean of $\Phi(H)$ is at most $\log(4/(\pi\gamma_2))<0.0051$. Indeed, in Lemma~\ref{dim:near} take $B=3.14160/4$ and use the same polynomial $W$, which still bounds $v$ and satisfies $W<0.23$ on $[0,B]$. The mean of $\sum_{k=2}^5 W^k/k+W^6/(6\cdot0.77)$ on this interval is less than $0.0051$. In particular $\pi\gamma_2/4>0.994$.

    If $L\le\max H\le M$ and $\min H\le m$, the contributions from $H>a$ and $H<a$ to the mean of $\Phi(H)$ are at least $A$ and $C$ respectively, where
    \begin{align*}
        X(t)&=(3.14159/2)L(1-t^2/2)-1,\\
        Y(t)&=1-(3.14160/2)\left(m(1-t^2/2+t^4/24)+qt\right),\\
        A&=\frac{2}{3.14160}\int_0^u (X^2/2-X^3/3)\,dt,\qquad
        C=\frac{2}{3.14160}\int_0^v \sum_{k=2}^5Y^k/k\,dt .
    \end{align*}
    As in Lemma~\ref{dim:near}, the following table uses
    $q\ge\sqrt{M^2-m^2}$, $M\cos v>m$, and positivity of $X,Y$ on their integration intervals of positive length. As there, the bound with $m$ remains valid when $\min H<m$, and the two contributions come from disjoint sets of directions because $X>0$ forces $H>a$ while $Y>0$ forces $H<a$. The final column is a lower bound obtained by direct polynomial integration.
    \[
    \begin{array}{cc|cccc|c}
    L&M&m&q&u&v&A+C\text{ exceeds}\\ \hline
    .635&.686&.4367&.5291&0&.46&.00515\\
    .686&.699&.4393&.5438&.37&.43&.00515\\
    .699&.710&.4414&.5562&.42&.41&.00514\\
    .710&.723&.4439&.5707&.45&.39&.00514\\
    .723&.744&.4478&.5942&.48&.36&.00514\\
    .744&.790&.4558&.6453&.53&.31&.00530
    \end{array}
    \]
    Also $\max H\ge a>.635$, and $\max H\ge.790$ is excluded by
    $A>.00529$ with $L=.790$ and $u=.62$. In the applicable row we therefore have $\min H>m$. Since $M(2/m-0.994\pi)<1$ in each row, this proves \eqref{dim:joint}.
\end{proof}

\begin{theorem}\label{thm:Bochnak-dimension}
    Let $E$ be a real Banach space of dimension $D\in\N$. Then $\cb(E)\leq\gamma_D$. Moreover, the following are equivalent.
    \begin{itemize}
        \item[(i)] $\cb(E)=\gamma_D$.
        \item[(ii)] $j_D(E)=1$.
        \item[(iii)] There exists a basis $u_1,\ldots,u_D$ of $E$ such that
        \begin{align*}
            &\left\{s\in\R^D\colon\sum_{j=1}^D|s_j|\leq1\right\}
            \subseteq\left\{s\in\R^D\colon\left\|\sum_{j=1}^D s_j u_j\right\|\leq1\right\}\\
            &\qquad\subseteq\left\{s\in\R^D\colon\max_{1\leq k\leq D}\left|\sum_{j=1}^k s_j-\sum_{j=k+1}^D s_j\right|\leq1\right\}.
        \end{align*}
    \end{itemize} In particular, $\ell_1^D$ and $\linf{D}$ attain the upper bound. When $D=2$, the upper bound is attained only by spaces linearly isometric to $\ell_1^2$.
\end{theorem}

\begin{proof}
    The one-dimensional case is immediate, so assume that $D\geq2$. Fix $z\in\widetilde E$ with $\normB{z}=1$. By compactness, the complex absolutely convex hull of $B_E$ is closed and hence we can choose a representation $z=\sum_j p_j e^{i\theta_j}u_j$ with $p_j>0$, $\sum_j p_j=1$ and $u_j\in B_E$. In fact, the representation can be chosen with at most $2D-1$ terms. To see this, take a norm-one complex linear functional $F$ on $(\widetilde E,\normB{\cdot})$ with $F(z)=1$. By taking real parts of $1=\sum_j p_jF(e^{i\theta_j}u_j)$, we get $F(e^{i\theta_j}u_j)=1$ for each $j$. Thus $z$ belongs to the convex hull of the atoms in the real affine space $F^{-1}(1)$, of dimension $2D-2$, and the assertion follows from Carath\'eodory's theorem.

    Use the notation of Lemma~\ref{dim:group}, so that $h(t)=h_z(t-\pi/2)$ and $I(h)=U_E(z)-\log2$. We first show that if $I(h)\geq\log(\gamma_D/2)$, then $\Delta=0$. By Jensen's inequality,
    \[
    0\leq\Delta=2-\int_0^\pi h(t)\,dt
    \leq2\left(1-\frac{\pi\gamma_D}{4}\right).
    \]
    Set $T=\log(\gamma_D/2)$ and assume that $\Delta>0$. Lemma~\ref{dim:group} yields a function $H_0\leq H$ given by at most $D$ terms with loss of weight $b=1-\sum_k p'_k\leq2\Delta$.

    When $D=2$, we may improve this estimate to $b\leq\Delta$. Indeed, if the representation has at most two terms, take $H_0=H$. Otherwise there are three terms. If some $d_j\geq2$, discarding the corresponding term gives the desired bound since $p_j\leq p_jd_j\leq\Delta$. If not, there must exist a pair $i,j$ for which \eqref{dim:sep} fails, since three vectors cannot be linearly independent in $E$. Orient the corresponding phase vectors toward each other, as in the proof of Lemma~\ref{dim:group}, and replace these two terms by the absolute projection of their weighted sum. Writing $L=L_{ij}$ and $R$ for the Euclidean length of this sum, projection onto the angle bisector gives $R\geq(p_i+p_j)\cos(L/2)$. Therefore,
    \begin{align*}
        b&=p_i+p_j-R
        =\frac{2p_i p_j(1-\cos L)}{p_i+p_j+R}\\
        &\leq\frac{4p_ip_j}{p_i+p_j}(1-\cos(L/2))
        \leq p_i d_i+p_j d_j\leq\Delta.
    \end{align*}
    Here we used $4(1-\cos(L/2))\leq d_i+d_j$ for the pair in question.

    In either case, $b<1$. Indeed, $\pi\gamma_2/4>e^{-0.0051}$ and $\pi\gamma_3/4>e^{-0.00091}$ by the preceding lemmas, and $\gamma_D\geq\gamma_3$ for $D\geq3$ by Lemma~\ref{lem:Bochnak-angles}. Hence $b\leq\Delta\leq2(1-\pi\gamma_2/4)<0.0102$ when $D=2$, and $b\leq2\Delta\leq4(1-\pi\gamma_3/4)<0.0037$ when $D\geq3$. For $0\leq s\leq1$, set
    \[
    J_s:=\frac{(1-s)h+sH_0}{1-sb},\qquad K_s:=\frac{J_s}{\rho_s},
    \qquad\rho_s:=\frac12\int_0^\pi J_s(t)\,dt,
    \]
    where $\rho_s=1-\frac{(1-s)\Delta}{2(1-sb)}$. The function $h$ is, up to rotation, the support function of the image of $B_{E^*}$ under $f\mapsto(f(\re z),f(\im z))$. Since $H_0$ is also a support function, so is $K_s$, whose mean is $a=2/\pi$. Observe that $0<\rho_s\leq1$. By Lemma~\ref{lem:Bochnak-angles}, $I(J_1)\leq T$. The function $s\mapsto I(J_s)$ is continuous on $[0,1]$ since $J_s\geq\min(h,H_0)$ and the logarithms of $h$ and $H_0$ are integrable. Moreover, $h$ is strictly positive because $I(h)\geq T$ and $\gamma_D>1$ (a point $z$ with dependent real and imaginary parts has $e^{U_E(z)}=\normB{z}=1$). Consequently the derivative exists for $0\leq s<1$, with the right derivative at zero.

    For every such $s$ for which $I(J_s)\geq T$, Jensen's inequality gives $\rho_s\geq\pi\gamma_D/4$, and $I(K_s)=I(J_s)-\log\rho_s\geq T$ since $\rho_s\leq1$. Since $(1-s)h+sH_0=(1-sb)\rho_sK_s$, differentiation under the integral sign gives
    \[
    \frac{d}{ds}I(J_s)=\frac1\pi\int_0^\pi\frac{H_0-h}{(1-sb)\rho_sK_s}\,dt+\frac{b}{1-sb}.
    \]
    Writing $m_s=\min K_s$ and $M_s=\max K_s$, we have
    \begin{align*}
        \pi\rho_s(1-sb)\frac{d}{ds}I(J_s)
        &=\pi\rho_s b+\int_0^\pi\frac{(H-h)-(H-H_0)}{K_s}\,dt\\
        &\geq\frac{\Delta}{M_s}-b\left(\frac2{m_s}-\pi\rho_s\right),
    \end{align*}
    where we used $H-h\geq0$, $H-H_0\geq0$ and $\int_0^\pi(H-H_0)(t)\,dt=2b$. The quantity on the right is strictly positive. When $D=2$, this follows from $b\leq\Delta$, $\rho_s>0.994$ and Lemma~\ref{lem:Bochnak-joint} applied to $K_s$; if $b=0$, it suffices that $\Delta>0$. When $D\geq3$, we have $\rho_s\geq\pi\gamma_D/4\geq\pi\gamma_3/4>0.99909$, and Lemma~\ref{dim:near} applies to $K_s$ because $I(K_s)\geq T\geq\log(\gamma_3/2)$. It gives $m_s>0.523$ and $M_s<0.710$. Thus
    \[
    2M_s\left(\frac2{m_s}-\pi\rho_s\right)
    <2\cdot0.710\left(\frac2{0.523}-0.99909\pi\right)<1,
    \]
    which, together with $b\leq2\Delta$, gives the assertion.

    As $I(J_0)=I(h)\geq T$, let $s^*$ be the supremum of those $s\in[0,1)$ such that $I(J_r)\geq T$ for every $r\in[0,s]$. If $s^*<1$, continuity gives $I(J_{s^*})\geq T$, and the positivity of the derivative on $[0,s^*]$ gives $I(J_{s^*})>T$ (when $s^*>0$) or $I(J_s)>T$ for small $s>0$ (when $s^*=0$). In both cases continuity contradicts the definition of $s^*$. Hence $I(J_s)\geq T$ on $[0,1)$, and $I(J_s)$ is strictly increasing there. By continuity, $I(J_1)\geq I(J_{1/2})>I(J_0)\geq T$, a contradiction. This proves that $\Delta=0$.

    It follows that, whenever $I(h)\geq T$, we have $h=H$ and $d_j=0$ for every $j$ in the notation of Lemma~\ref{dim:group}. Choosing one representative for each distinct phase modulo $\pi$, we obtain at most $D$ phases by \eqref{dim:sep} and the linear independence argument in that lemma. After absorbing signs into the $u_j$ and grouping terms with equal phase by taking weighted averages of their vectors, we have a representation of cost one with at most $D$ terms. Applying Lemma~\ref{lem:Bochnak-angles} now yields $I(h)\leq T$ and hence $e^{U_E(z)}\leq\gamma_D$. In view of \eqref{eq:constants}, this proves the upper bound.

    For the equivalences, if (i) holds, compactness of the Bochnak unit ball and Lemma~\ref{lem:continuity-U} give a point $z$ attaining the supremum in \eqref{eq:constants}. Necessarily $\normB{z}=1$, since otherwise \eqref{eq:hom} would give a point of the Bochnak unit ball at which $e^{U_E}$ exceeds $\gamma_D$. As just shown, it has a representation of cost one with at most $D$ terms, so that $B_D(E)=\gamma_D$. Theorem~\ref{thm:Bochnak-superreflexive} then gives (ii). The reverse implication also follows from that theorem and the upper bound.

    Assume (ii). By compactness there are $u_1,\ldots,u_D\in B_E$ for which every signed sum in the definition of $j_D(E)$ has norm $D$. A norming functional $f_k\in S_{E^*}$ for the $k$th sum satisfies $f_k(u_j)=1$ for $j\leq k$ and $f_k(u_j)=-1$ for $j>k$. The matrix $(f_k(u_j))_{k,j=1}^D$ is invertible, as can be seen by subtracting consecutive rows, so $(u_j)_{j=1}^D$ is a basis of $E$. The triangle inequality and the functionals $f_k$ give the inclusions in (iii), respectively. Conversely, testing the signed sums in (iii) shows that each has norm $D$, which gives (ii).

    The assertion about $\ell_1^D$ and $\linf{D}$ follows from Theorem~\ref{thm:bochnak}. Finally, when $D=2$, the two outer sets in (iii) coincide since $\max\{|s_1+s_2|,|s_1-s_2|\}=|s_1|+|s_2|$.
\end{proof}

\begin{corollary}\label{cor:Bochnak-polarization}
    Let $E$ be a real Banach space of dimension $D\in\N$. If $\mathfrak c(E)$ denotes its asymptotic polarization constant, namely
    \[
    \mathfrak c(E):=\limsup_{n\to\infty}\left(\sup_{P\in\Pol({}^nE)\setminus\{0\}}\frac{\|L_P\|}{\|P\|}\right)^{1/n},
    \]
    where $L_P$ is the polar of $P$, that is, the symmetric $n$-linear form associated with $P$, then $\mathfrak c(E)\leq\gamma_D$. In particular,
    \[
    \mathfrak c(\ell_1^D)=\mathfrak c(\linf{D})=\gamma_D.
    \]
\end{corollary}

\begin{proof}
    By \cite[Proposition~2.7]{DGR}, $\mathfrak c(E)=\cb(E)$ for finite-dimensional real Banach spaces. The result follows from Theorem~\ref{thm:Bochnak-dimension}.
\end{proof}

\begin{remark}\label{rem:Bochnak-polarization}
    Corollary~\ref{cor:Bochnak-polarization} improves the bound $\mathfrak c(E)\leq2$ of \cite[Proposition~2.7]{DGR}, since $\gamma_D<4/\pi$. For $D=2$ it gives the exact value $\mathfrak c(\ell_1^2)=e^{2G/\pi}/\sqrt2$, which lies between the bounds $\sqrt[4]{2}\leq\mathfrak c(\ell_1^2)\leq\sqrt2$ obtained in \cite[Proposition~2.6]{DGR}.
\end{remark}

%%%%%%%%%%%%%%%%%%%%%%%%%%%%%
%%%%%%%%%%%%%%%%%%%%%%%%%%%%%
%%%%%%%%%%%%%%%%%%%%%%%%%%%%%
%%%%%%%%%%%%%%%%%%%%%%%%%%%%%
%%%%%%%%%%%%%%%%%%%%%%%%%%%%%

\section{Polynomial Bohnenblust--Hille constants}\label{sec:BH}

In this section, we apply our results on Taylor complexification constants from Section~\ref{sec:cubes} to the polynomial Bohnenblust--Hille inequality over the real field. We will determine the asymptotic behavior of its optimal constants in each fixed dimension and construct an explicit sequence of polynomials that is asymptotically extremal in dimension two.

For $\mathbb K\in \{\R,\C\}$, let $P(x)=\sum_{|\alpha|=n}a_\alpha x^\alpha \in \mathcal P({}^n\linf{d}(\mathbb K))$, and recall the \textit{coefficient $\ell_p$-norms} with $p\in [1,\infty)$ given by
    \[
    |P|_p:=\left(\sum_{|\alpha|=n}|a_\alpha|^p\right)^{1/p},
    \]
and the \textit{Bohnenblust--Hille constant for $n$-homogeneous polynomials in $d$ variables}
    $$
    D_{\mathbb K,n}(d) := \sup_{P\ne0} \frac{|P|_{p_n}}{\|P\|},
    $$
where $p_n:=\frac{2n}{n+1}$. The polynomial Bohnenblust--Hille inequality asserts that the \textit{(dimension-free) Bohnenblust--Hille constant for $n$-homogeneous polynomials}
    $$
    D_{\mathbb K,n} := \sup_{d\in \N} D_{\mathbb K,n}(d)
    $$
is finite~\cite{BH,DFOOS,CJMPS}.

The following theorem determines the exponential growth of the optimal real Bohnenblust--Hille constants in fixed dimension. It also describes the asymptotic behavior of the coefficient norms obtained by taking powers of a fixed polynomial. We will use the notation of \cite{JMMS}.

\begin{theorem}\label{thm:BH}
For each $d\in \N$, we have
    \[
    \bhd(d) := \lim_{n\to\infty}D_{\R,n}(d)^{1/n} = \beta_d.
    \]
Moreover, for every nonzero real $n$-homogeneous polynomial $P$ in $d$ variables, we have
    \begin{equation}\label{eq:powers}
        \lim_{k\to\infty}\left(\frac{|P^k|_{p_{nk}}}{\|P^k\|}\right)^{1/(nk)}
        =\left(\frac{\|\tP\|_{\T^d}}{\|P\|}\right)^{1/n}.
    \end{equation}
\end{theorem}

\begin{proof}
Let $P$ be a real $n$-homogeneous polynomial in $d$ variables, and put
    \[
    N:=\binom{n+d-1}{d-1},
    \]
the number of monomials of degree $n$ in $d$ variables. By H\"older's inequality we obtain $|P|_1\leq N^{1-1/p_n}|P|_{p_n} = N^{(n-1)/(2n)}|P|_{p_n}$ and $|P|_{p_n} \leq N^{1/p_n-1/2}|P|_2 = N^{1/(2n)}|P|_2$. Moreover, triangle inequality and Parseval's identity for
normalized Haar measure on $\T^d$ yield $\|\tP\|_{\T^d}\leq |P|_1$ and $|P|_2=\|\tP\|_{L^2(\T^d)}\leq\|\tP\|_{\T^d}$. Combining these inequalities, we obtain 
    $$
    N^{-(n-1)/(2n)}\|\tP\|_{\T^d} \leq |P|_{p_n} \leq N^{1/(2n)}\|\tP\|_{\T^d}.
    $$
Dividing by $\|P\|$ and taking the supremum over all nonzero real
$n$-homogeneous polynomials $P$ give
\begin{equation}\label{eq:BHcomparison}
    N^{-(n-1)/(2n)}\ct(n,\linf{d})
    \leq D_{\R,n}(d)
    \leq N^{1/(2n)}\ct(n,\linf{d}).
\end{equation}
Here we use the maximum modulus principle to identify
$\|\tP\|_{\T^d}$ with the supremum of $|\tP|$ on the complex unit
polydisk, which is the unit ball of the Taylor complexification of
$\linf{d}$.

For fixed $d\in \N$, the number $N$ grows at most polynomially in $n$.
Consequently, the factors involving $N$ in~\eqref{eq:BHcomparison}
tend to one after taking $n$-th roots. Theorem~\ref{thm:cube} then
yields
\[
\lim_{n\to\infty}D_{\R,n}(d)^{1/n}
=\ct(\linf{d})=\beta_d,
\]
proving the first assertion.

Finally, let $P$ be a nonzero real $n$-homogeneous polynomial and
apply the preceding coefficient estimates to $P^k$, which has degree
$nk$. Writing
\[
N_k:=\binom{nk+d-1}{d-1},
\]
and using $\|P^k\|=\|P\|^k$ and
$\|\widetilde{P^k}\|_{\T^d}=\|\tP\|_{\T^d}^k$, we obtain
\[
N_k^{-(nk-1)/(2nk)}
\left(\frac{\|\tP\|_{\T^d}}{\|P\|}\right)^k
\leq
\frac{|P^k|_{p_{nk}}}{\|P^k\|}
\leq
N_k^{1/(2nk)}
\left(\frac{\|\tP\|_{\T^d}}{\|P\|}\right)^k.
\]
Since $N_k$ grows at most polynomially in $k$, taking $(nk)$-th
roots and letting $k\to\infty$ gives~\eqref{eq:powers}.
\end{proof}

In particular, $\bhd(2)=e^{2G/\pi}<2$, answering the question in~\cite[Section~3]{JMMS}. Formula~\eqref{eq:powers} identifies the limit of the method of taking powers of a fixed polynomial used there.

In \cite{CJMPS}, it was proven that $\limsup_{n\to\infty} D_{\R,n}^{1/n}=2$, and subsequently in \cite[Theorem~1.1]{RT} that the limit exists. The following corollary provides an alternative proof of the latter result as a direct consequence of Theorem~\ref{thm:BH}.

\begin{corollary}\label{cor:unrestricted}
We have 
    $$
    \lim_{n\to\infty} D_{\R,n}^{1/n}=2.
    $$
\end{corollary}

\begin{proof}
Since $D_{\R,n}(d)\leq D_{\R,n}$ for every $d,n\in\N$,
Theorem~\ref{thm:BH} and the fact that $\beta_d\to2$ when $d\to\infty$ we obtain
    \[
    \liminf_{n\to\infty}D_{\R,n}^{1/n} \geq 2
    \]
This concludes the proof in view of the paragraph preceding Corollary~\ref{cor:unrestricted}.
\end{proof}

Theorem~\ref{thm:point} determines the exponential growth rate of $m_{n,\linf{2}}(1,i)$, and hence guarantees the existence of an asymptotically extremal sequence of polynomials. We will now construct such a sequence explicitly. This construction will be based on a probability measure whose density was previously obtained in \cite[Theorem~1(b)]{FP}. The following proposition shows the properties of this measure that we will need.

Now, for simplicity, put 
    $$
    V(\zeta) := U_{\linf{2}}((1,\zeta)).
    $$
Note that 
    \begin{equation}\label{equ:Vx}
        V(x)=\log\max\{1,|x|\}
    \end{equation}
for every $x\in \R$. For $\zeta=x+iy$ with $y>0$, the definition of $U_{\linf{2}}$ gives
    \begin{align}\label{eq:poisson}
    V(\zeta) & = \log2+\frac1\pi\int_{-\pi/2}^{\pi/2} \log\max\left\{|\cos t|,|x\cos t+y\sin t|\right\}\,dt\\
    & = \log2+\frac1\pi\int_{-\pi/2}^{\pi/2} \log\left(|\cos t|\max\left\{1,|x+y\tan t|\right\}\right)\,dt \nonumber\\
    & = \log2+\frac1\pi\int_{-\pi/2}^{\pi/2} \log|\cos t|\,dt
    +\frac1\pi\int_{-\pi/2}^{\pi/2} \log\max\left\{1,|x+y\tan t|\right\}\,dt \nonumber\\
    & = \frac1\pi\int_{\R} \frac{y\log\max\left\{1,|s|\right\}}{(s-x)^2+y^2}\,ds \nonumber\\
    & = \frac1\pi\int_{|s|>1} \frac{y\log|s|}{(s-x)^2+y^2}\,ds, \nonumber
    \end{align}
where we used the change of variables $s=x+y\tan t$. Thus, $V$ is harmonic on the upper half-plane and, using the first equality of \eqref{eq:poisson} we obtain that $V$ is invariant under conjugation, so $V$ is also harmonic on the lower half-plane.
Hence, $V$ is harmonic on $\C\setminus \R$. Furthermore, $V$ is continuous on $\C$ by Lemma~\ref{lem:continuity-U} and subharmonic on $\C$ by Lemma~\ref{lem:psh}. Finally, interchanging the coordinates in $\linf{2}$ and using \eqref{eq:hom}, for every $\zeta\ne0$, it yields $e^{V(\zeta)} = e^{U_{\linf{2}}((1,\zeta))} = e^{U_{\linf{2}}((\zeta,1))} = |\zeta|e^{V(1/\zeta)}$. Hence,
    \begin{equation}\label{eq:inversion}
        V(\zeta)=\log|\zeta|+V\left(\frac{1}{\zeta}\right),
    \end{equation}
for every $\zeta\in \C\setminus \{0\}$.

\begin{proposition}\label{prop:measure}
The function $\rho:\R \to [0,\infty)$ given by
    \[
    \rho(t)=
    \begin{cases}
        \dfrac1{\pi^2t}\log\left|\dfrac{1+t}{1-t}\right|, & \text{if } t\notin \{-1,0,1\}\\[3mm]
        \dfrac2{\pi^2}, & \text{if } t=0,\\[3mm]
        0, & \text{if } t\in \{-1,1\}
    \end{cases}
    \]
is the density of a probability measure $\mu$ invariant under $t\mapsto-t$ and $t\mapsto1/t$. Moreover,
    \[
    V(\zeta)=\int_{\R}\log|\zeta-t|\,d\mu(t)
    \]
for every $\zeta\in \C$, and
    \[
    \mu([0,x])=\frac2{\pi^2}\chi_2(x),
    \]
for every $0\leq x\leq 1$, where
    $$
    \chi_2(x) := \sum_{k=0}^\infty \frac{x^{2k+1}}{(2k+1)^2}
    $$
is Legendre's chi function.
\end{proposition}

\begin{proof}
It is easy to see that $\rho$ is measurable, even and nonnegative. Moreover, 
    \begin{equation}\label{equ:inversion}
        \rho\left(\frac{1}{t}\right)\frac1{t^2}=\rho(t)
    \end{equation}
for every $t\in\R\setminus\{0\}$. Thus, the measure $d\mu(t):=\rho(t)\,dt$ is invariant under the change of variables $t\mapsto1/t$ on $\R\setminus \{0\}$. For $0\leq x<1$, the expansion
    \[
    \log\frac{1+t}{1-t} = 2\sum_{k=0}^{\infty} \frac{t^{2k+1}}{2k+1},
    \]
for every $0\leq t<1$, and term-by-term integration yield
    \[
    \mu([0,x]) = \frac{2}{\pi^2} \sum_{k=0}^{\infty} \frac{x^{2k+1}}{(2k+1)^2} = \frac{2}{\pi^2}\chi_2(x).
    \]
Since $\chi_2(1)=\pi^2/8$, monotone convergence gives
    \[
    \mu([0,1]) = \lim_{x\to1^-}\mu([0,x]) = \frac14.
    \]
By inversion invariance, it yields $\mu([1,\infty))=\mu((0,1])=1/4$.
Finally, as $\rho$ is even, we conclude that $\mu(\R)=2\mu([0,\infty)) =1$. Therefore, $\rho$ is the density of a probability measure.

Since $V$ is harmonic on $\C\setminus \R$, its distributional Laplacian is supported on $\R$. We will first compute its restriction to $(-1,1)$. For $|x|<1$, we have $V(x)=0$ by \eqref{equ:Vx}. Moreover, for $y>0$ and $|s|>1$, note that
    \[
    0\leq\frac{\log|s|}{(s-x)^2+y^2}
    \leq\frac{\log|s|}{(s-x)^2},
    \]
where the function on the right is integrable over $\{|s|>1\}$. Thus, by \eqref{eq:poisson}, dominated convergence, and integration by parts, we obtain
    \begin{align*}
    \frac{\partial V}{\partial y}(x,0^+) & = \lim_{y\to0^+} \frac{V(x+iy)-V(x)}{y} = \frac1\pi\lim_{y\to0^+} \int_{|s|>1} \frac{\log|s|}{(s-x)^2+y^2}\,ds\\
    & = \frac1\pi\int_{|s|>1} \frac{\log|s|}{(s-x)^2}\,ds = \frac1{\pi x} \log\frac{1+x}{1-x} = \pi\rho(x).
    \end{align*}
where the value at $x=0$ is understood by continuity. As $V$ is invariant under conjugation, we have
    \begin{equation}\label{equ:partials}
        \frac{\partial V}{\partial y}(x,0^-) = -\frac{\partial V}{\partial y}(x,0^+) = -\pi\rho(x)
    \end{equation}
Thus, the jump of the normal derivative across $(-1,1)$ is
    \[
    \frac{\partial V}{\partial y}(x,0^+) - \frac{\partial V}{\partial y}(x,0^-) = 2\pi\rho(x).
    \]
Now let $|x|>1$. Differentiating the inversion formula \eqref{eq:inversion} at $x$ from
the upper half-plane gives
    \[
    \frac{\partial V}{\partial y}(x,0^+) = -\frac1{x^2}\frac{\partial V}{\partial y} \left(\frac1x,0^-\right) = \frac{\pi}{x^2}\rho\left(\frac1x\right) = \pi\rho(x).
    \]
Indeed, the derivative at $1/x$ is taken from below since inversion maps the upper half-plane onto the lower half-plane, while the derivative of $\log|x+iy|$ with respect to $y$ at $y=0$ is zero. The second equality follows from $|1/x|<1$ and \eqref{equ:partials}, and the last from \eqref{equ:inversion}. As before, by conjugation invariance, the jump of the normal derivative at $x$ is also $2\pi\rho(x)$.

We claim that the normal derivatives of $V$ converge uniformly to the boundary values computed above on each compact subinterval of $\R\setminus\{-1,1\}$. Indeed, let $K\subseteq(-1,1)$ be compact. For $x\in K$, $y>0$ and $|s|>1$, we have
    \begin{align}\label{equ:deruniform}
        \left|\frac{\partial}{\partial y}\left(\frac{y\log|s|}{(s-x)^2+y^2}\right)\right| & = \left|\frac{\left((s-x)^2-y^2\right)\log|s|}{\left((s-x)^2+y^2\right)^2}\right| \leq \frac{\log|s|}{(s-x)^2+y^2} \\
        & = \frac{\left((s-x)^2+y^2\right)\log|s|}{\left((s-x)^2+y^2\right)^2} \leq \frac{\log|s|}{(s-x)^2} \leq \frac{\log|s|}{\dist(s,K)^2}, \nonumber
    \end{align}
where the last expression is integrable over $\{|s|>1\}$. Hence, differentiation under the integral sign in~\eqref{eq:poisson} gives
    \[
    \frac{\partial V}{\partial y}(x,y) = \frac1\pi\int_{|s|>1}\frac{\left((s-x)^2-y^2\right)\log|s|}{\left((s-x)^2+y^2\right)^2}\,ds
    \]
for every $x\in K$ and $y>0$. By \eqref{equ:deruniform}, the latter integrand is dominated uniformly for every $x\in K$ and $y>0$ by an integrable function of $s$. Moreover, for every $x\in K$, we have
    \[
    \left|\frac{(s-x)^2-y^2}{\left((s-x)^2+y^2\right)^2}
    -\frac1{(s-x)^2}\right| \leq \frac{3y^2}{(s-x)^4} \leq \frac{3y^2}{\dist(s,K)^4}.
    \]
Since
    \[
    \int_{|s|>1}\frac{\log|s|}{\dist(s,K)^4}\,ds<\infty,
    \]
it follows that
    \[
    \frac{\partial V}{\partial y}(x,y)\longrightarrow \frac1\pi\int_{|s|>1} \frac{\log|s|}{(s-x)^2}\,ds = \pi\rho(x)
    \]
as $y\to0^+$, uniformly for $x\in K$. The corresponding convergence from the lower half-plane follows from conjugation invariance. And the inversion formula \eqref{eq:inversion} gives the same conclusion on compact subintervals of $\R\setminus[-1,1]$. 

Since $V$ is subharmonic, its distributional Laplacian is a positive Radon measure (see \cite{Ransford}). We will use the normalized Riesz measure
    \[
    \nu_V:=\frac1{2\pi}\Delta V.
    \]
Now let $I\subseteq \R$ be an open interval whose closure does not intersect $\{-1,1\}$, and let $\varphi\in C_c^\infty(\C)$ be supported in a sufficiently small neighborhood of $I$. Applying Green's formula on the two sides of the real axis and using the continuity of $V$, we obtain
    \begin{align*}
    2\pi\int_{\C} \varphi(\zeta)\,d\nu_V(\zeta) & = \int_{\C} V(\zeta)\Delta\varphi(\zeta)\,dA(\zeta) \\
    & = \int_I \left(
    \frac{\partial V}{\partial y}(x,0^+)
    -\frac{\partial V}{\partial y}(x,0^-)
    \right)\varphi(x,0)\,dx \\
    & = 2\pi\int_I \rho(x)\varphi(x,0)\,dx.
    \end{align*}
It follows that
    \[
    d\nu_V(x)=\rho(x)\,dx,
    \]
on $\R\setminus\{-1,1\}$. It remains to consider the points $\pm1$. Assume, by means of contradiction, that $\nu_V$ has an
atom of mass $c>0$ at one of these points, say $a$. By the Riesz
decomposition theorem~\cite[Theorem~3.7.9]{Ransford}, we can write
locally around $a$
\[
V(\zeta)=c\log|\zeta-a|+v(\zeta),
\]
where $v$ is locally bounded above. Since
$c\log|\zeta-a|\to-\infty$ as $\zeta\to a$, this contradicts the
continuity of $V$ at $a$. Thus
$\nu_V(\{-1\})=\nu_V(\{1\})=0$. Since $\mu$ also has no atoms at these points, we conclude that
$\nu_V=\mu$, or equivalently,
    \begin{equation}\label{equ:deltaV}
        \Delta V=2\pi\mu
    \end{equation}
in the sense of distributions.

Now define
    \[
    W(\zeta):=\int_{\R}\log|\zeta-t|\,d\mu(t) = \int_{\R}\log|\zeta-t|\rho(t)\,dt.
    \]
We will first show that $W$ is well defined and continuous on $\C$. The density $\rho$ is locally square integrable as it is continuous away from $\pm1$ and has only logarithmic singularities at those points. Moreover, $\rho(t)=O(|t|^{-2})$ as $|t|\to\infty$. For $\zeta$ in a bounded subset of $\C$, the tail of the integral defining $W$ is uniformly controlled by
    \[
    \int_{|t|>R}(1+\log|t|)\rho(t)\,dt \longrightarrow 0
    \]
as $R\to\infty$. Fix $R>0$. For $\zeta,\zeta_0\in\C$, the Cauchy--Schwarz inequality gives
    \begin{align*}
        & \left| \int_{-R}^{R}\log|\zeta-t|\,\rho(t)\,dt-\int_{-R}^{R}\log|\zeta_0-t|\,\rho(t)\,dt\right| \\
        & \qquad \leq \|\rho\|_{L^2([-R,R])} \left(\int_{-R}^{R} \left|\log|\zeta-t|-\log|\zeta_0-t|\right|^2\,dt\right)^{1/2}.
    \end{align*}
The first factor is finite since $\rho$ is locally square integrable. The second tends to zero as $\zeta\to\zeta_0$. Indeed, if $\zeta_0\notin\R$, the logarithmic kernels converge uniformly on $[-R,R]$. If $\zeta_0\in\R$, continuity of translations in $L^2$ handles the variation of the real part, while dominated convergence deals with the variation of the imaginary part, using the local square integrability of the logarithm. Therefore, the integral over $[-R,R]$ depends continuously on $\zeta$. Hence, the uniform tail estimate then shows that $W$ is well defined and continuous on $\C$.

Since $\rho$ is bounded near zero and $\rho(t)=O(|t|^{-2})$ as $|t|\to\infty$, we obtain
    \[
    \int_{\R}|\log|t||\,d\mu(t) < \infty.
    \]
Given that $\mu$ is invariant under inversion, we have
    \[
    \int_{\R}\log|t|\,d\mu(t) = \int_{\R}\log\left|\frac1t\right|\,d\mu(t) = -\int_{\R}\log|t|\,d\mu(t).
    \]
Thus,
    \begin{equation}\label{equ:W0}
        W(0)=\int_{\R}\log|t|\,d\mu(t)=0.
    \end{equation}
Also, for $\zeta\ne0$, the identity
    \[
    \log|\zeta-t| = \log|\zeta|+\log|t|+\log\left|\frac1\zeta-\frac1t\right|
    \]
holds for $\mu$-almost every $t$. Using inversion invariance once again and the fact that $\mu$ is a probability measure, it is easy to show that
    \begin{equation}\label{equ:inversionW}
        W(\zeta)=\log|\zeta|+W\left(\frac{1}{\zeta}\right).
    \end{equation}

Finally, since $\Delta\log|\zeta-t|=2\pi\delta_t$ in the sense of distributions, we have $\Delta W=2\pi\mu$. By \eqref{equ:deltaV} and the linearity of the distributional Laplacian give $\Delta(V-W)=0$ in the sense of distributions. Moreover, $V-W$ is continuous on $\C$. Hence, by Weyl's lemma, $V-W$ is harmonic on $\C$. By \eqref{equ:Vx}, \eqref{eq:inversion}, \eqref{equ:W0} and \eqref{equ:inversionW}, together with the continuity of $V$ and $W$ at zero, yield
    \[
    \lim_{|\zeta|\to\infty}(V-W)(\zeta) = \lim_{|\zeta|\to\infty}(V-W)\left(\frac{1}{\zeta}\right) = (V-W)(0) = 0.
    \]
By Liouville's theorem for harmonic functions, it follows that $V-W$ is identically zero. Therefore, $V=W$, as required.
\end{proof}

\begin{figure}[ht]
\centering
\begin{tikzpicture}[>=Stealth,font=\footnotesize]
% (a) distance to the line y=tx
\begin{scope}[scale=1.35]
  \draw[cA,thick,fill=cA!12] (-1,-1) rectangle (1,1);
  \draw[cG,->] (-1.35,0)--(1.4,0) node[right,black]{$x$};
  \draw[cG,->] (0,-1.35)--(0,1.4) node[above,black]{$y$};
  \pgfmathsetmacro{\ang}{atan(0.4)}
  \draw[cB,thick] (\ang+180:1.45)--(\ang:1.75) node[above,cB!70!black]{$y=tx$};
  \coordinate (p) at (0.45,1);
  \pgfmathsetmacro{\pr}{0.45*cos(\ang)+sin(\ang)}
  \coordinate (f) at (\ang:\pr);
  \draw[densely dashed,thick] (p)--(f);
  \draw ($(f)!0.1cm!(p)$) -- ++(\ang:0.1cm) -- ($(f)+(\ang:0.1cm)$);
  \fill (p) circle (1.2pt) node[above right=-1pt]{$(x,y)$};
  \node[left=1pt] at ($(p)!0.5!(f)$) {$|L_t(x,y)|$};
  \node[below] at (0,-1.55) {(a)};
\end{scope}
% (b) quantile directions of mu
\begin{scope}[xshift=5.0cm,scale=1.35]
  \begin{scope}
  \clip (-1,-1) rectangle (1,1);
  \fill[cA!12] (-1,-1) rectangle (1,1);
  \foreach \a in {4.41,12.95,20.76,27.57,33.27,37.90,41.52,44.15}{
    \foreach \b in {\a,90-\a,-\a,\a-90}{
      \draw[cB!55,thin] (\b:-1.5)--(\b:1.5);}}
  \end{scope}
  \foreach \a in {4.41,12.95,20.76,27.57,33.27,37.90,41.52,44.15}{
    \foreach \b in {\a,90-\a,-\a,\a-90,180+\a,270-\a,180-\a,90+\a}{
      \pgfmathsetmacro{\r}{1/max(abs(cos(\b)),abs(sin(\b)))}
      \fill[cB!70!black] (\b:\r) circle (1.2pt);}}
  \draw[cA,thick] (-1,-1) rectangle (1,1);
  \foreach \c in {(1,1),(-1,1),(-1,-1),(1,-1)} \fill[cA!70!black] \c circle (1.2pt);
  \node[below] at (0,-1.55) {(b)};
\end{scope}
% (c) angular density of mu
\begin{scope}[xshift=8.3cm,yshift=-1.1cm]
  \begin{scope}
  \clip (-0.1,-0.05) rectangle (4.2,2.45);
  \draw[cB,thick] plot[smooth] coordinates {(0.000,0.405) (0.089,0.406) (0.178,0.408) (0.267,0.411) (0.356,0.416) (0.445,0.422) (0.533,0.430) (0.622,0.440) (0.711,0.451) (0.800,0.465) (0.889,0.481) (0.978,0.500) (1.067,0.522) (1.156,0.548) (1.244,0.579) (1.333,0.616) (1.422,0.661) (1.511,0.716) (1.600,0.785) (1.689,0.876) (1.778,1.003) (1.867,1.202) (1.956,1.641)};
  \draw[cB,thick] plot[smooth] coordinates {(4.000,0.405) (3.911,0.406) (3.822,0.408) (3.733,0.411) (3.644,0.416) (3.555,0.422) (3.467,0.430) (3.378,0.440) (3.289,0.451) (3.200,0.465) (3.111,0.481) (3.022,0.500) (2.933,0.522) (2.844,0.548) (2.756,0.579) (2.667,0.616) (2.578,0.661) (2.489,0.716) (2.400,0.785) (2.311,0.876) (2.222,1.003) (2.133,1.202) (2.044,1.641)};
  \draw[cB,thick] (1.956,1.641)--(1.99,2.45); \draw[cB,thick] (2.044,1.641)--(2.01,2.45);
  \end{scope}
  \draw[cG,->] (0,0)--(4.3,0) node[right,black]{$\varphi$};
  \draw[cG,->] (0,0)--(0,2.55) node[above,black]{density};
  \foreach \x/\l in {0/0,1/{\pi/8},2/{\pi/4},3/{3\pi/8},4/{\pi/2}} \draw[cG] (\x,0.05)--(\x,-0.05) node[below,black]{$\l$};
  \draw[cG,densely dotted] (2,0)--(2,2.45);
  \node[below] at (2,-0.45) {(c)};
\end{scope}
\end{tikzpicture}
\caption{Geometric reading of $\mu$. (a) The unit ball of $\linf{2}$, a line $y=tx$ and a point $(x,y)$ of the unit sphere of $\ell_\infty^2$; $|L_t(x,y)|$ is its Euclidean distance to the line. By the computation above, the geometric mean of these distances with respect to $\mu$ is the same for all points of the unit sphere. (b) The lines $y=t_kx$, where $t_k$ are the quantiles of order $(2k-1)/64$, $k=1,\ldots,32$, of $\mu$: they accumulate towards the diagonals, and the points where they meet the unit sphere (dots) become denser near the corners of the square. (c) The density of $\mu$ in the angle $\varphi=\arctan t\in[0,\pi/2]$, namely $\frac{2\log\tan(\pi/4+\varphi)}{\pi^2\sin2\varphi}$; it equals $2/\pi^2$ at $0$ and $\pi/2$ and has an integrable logarithmic singularity (truncated in the picture) at $\varphi=\pi/4$, the direction of the corner $(1,1)$.}\label{fig:mu}
\end{figure}
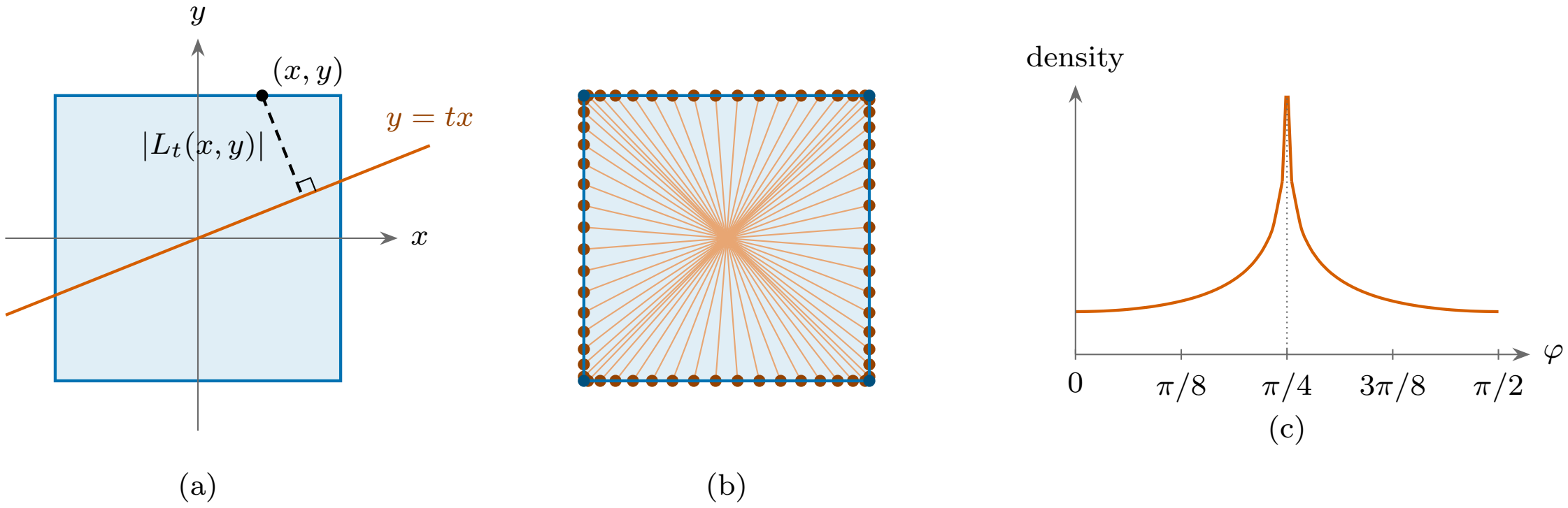

\begin{remark}
The measure $\mu$ can be interpreted as a distribution of directions in the plane, where each $t\in\R$ determines the line $y=tx$. Its invariance under the transformations $t\mapsto-t$ and $t\mapsto1/t$ reflects the geometric symmetries of the square. For each $t\in\R$, consider the linear functional
    \[
    L_t(x,y):=\frac{y-tx}{\sqrt{1+t^2}},
    \]
so that $|L_t(x,y)|$ is the Euclidean distance from $(x,y)$ to the line $y=tx$. By Proposition~\ref{prop:measure} and \eqref{equ:Vx}, we have
    \begin{align*}
    \int_{\mathbb R}\log|L_t(x,y)|\,d\mu(t)
    & = \int_{\mathbb R}\log|y-tx|\,d\mu(t)
    -\int_{\mathbb R}\log|i-t|\,d\mu(t)\\
    & = \log|x|+\int_{\mathbb R}\log\left|\frac yx-t\right|\,d\mu(t)-V(i)\\
    & = \log|x|+V\left(\frac yx\right)-V(i)\\
    & = \log|x|+\log\max\left\{1,\left|\frac yx\right|\right\}-V(i)\\
    & = \log\|(x,y)\|_\infty-V(i).
    \end{align*}
for every $(x,y)\in\R^2\setminus\{(0,0)\}$. If $x=0$ and $y\neq0$, the same equality follows. Hence, the geometric mean with respect to $\mu$ of the distances from a point to these lines is constant along the boundary of the unit ball of $\linf{2}$. Moreover, observe that $|\widetilde L_t(1,i)|=1$ for every $t\in\R$ (see Figure~\ref{fig:mu}). These observations motivate the construction of homogeneous polynomials as products of linear factors whose roots are distributed according to $\mu$, with the aim of controlling their norm on the real unit ball while attaining the optimal exponential growth at $(1,i)$. This is the underlying idea of the following theorem.

The same structure is suggested by the numerical extremal polynomials for $D_{\R,m}(2)$, $2\leq m\leq10$, found in~\cite[Section~3]{JMMS}. A direct computation from the coefficients given there shows that, for each of them, all the roots of $P(1,\zeta)$ are real and come in pairs $\{s,1/s\}$, together with $\pm1$ or $0,\infty$, and that for even $m$ the set of roots is also symmetric with respect to the origin. Moreover, the maximum of $|\tP|$ on $\T^2$ is attained at, or very close to, $(1,i)$, and the rates $(|\tP(1,i)|/\|P\|)^{1/m}$ increase from $1.365$ for $m=2$ to $1.656$ for $m=10$; by~\eqref{eq:powers}, these are the limits of the lower bounds obtained in~\cite{JMMS} by taking powers. The polynomials below keep these features and place the roots at the quantiles of $\mu$, in the same way as the Chebyshev nodes $-\cos\frac{(2j-1)\pi}{2n}$ are the quantiles of order $\frac{2j-1}{2n}$ of the arcsine law $\frac{dx}{\pi\sqrt{1-x^2}}$ on $[-1,1]$, which is the equilibrium measure of $[-1,1]$ and the limit distribution of the zeros of the Chebyshev polynomials.
\end{remark}

We are now ready to construct an asymptotically extremal sequence
of polynomials. Let $n=4J+2$ where $J\in\N\cup\{0\}$. If $J\geq1$, choose
$0<t_1<\cdots<t_J<1$ such that
    \begin{equation}\label{eq:quantiles}
    \mu([0,t_j])=\frac{2j-1}{2n},
    \end{equation}
for every $1\leq j\leq J$, or equivalently,
    \[
    \chi_2(t_j)=\frac{\pi^2(2j-1)}{4n},
    \]
for every $1\leq j\leq J$. Such numbers exist and are unique since $\mu([0,1])=1/4$ and the distribution function is strictly increasing on $[0,1]$. When $J=0$, no points are chosen, and the product in the definition
of $P_n$ below is understood to be equal to $1$. Define
    $$
    P_n(x,y) := (y^2-x^2)\prod_{j=1}^J
    (y^2-t_j^2x^2)(t_j^2y^2-x^2)
    $$

\begin{theorem}\label{thm:family}
For the sequence $(P_n)_{n=4J+2}$ defined above, we have
    \[
    \lim_{J\to\infty} \left(\frac{|\widetilde P_n(1,i)|}{\|P_n\|}\right)^{1/n} = \lim_{J\to\infty} \left(\frac{\|\widetilde P_n\|_{\mathrm T}}{\|P_n\|}\right)^{1/n} = e^{2G/\pi}.
    \]
\end{theorem}

\begin{proof}
Let $\lambda$ be the restriction of $\mu$ to $[-1,1]$ and define the measures
    $$
    \lambda_n:=\frac{1}{n}\sum_{j=1}^J(\delta_{t_j}+\delta_{-t_j}).
    $$
We claim that the measures $(\lambda_n)_n$ converge weakly to $\lambda$ on $[-1,1]$, that is,
    \[
    \int_{-1}^{1} f(s)\,d\lambda_n(s) \longrightarrow \int_{-1}^{1} f(s)\,d\lambda(s),
    \]
for every $f\in C[-1,1]$. Indeed, let $F$ be the distribution function of $\mu$ restricted to $[0,1]$. Then, \eqref{eq:quantiles} gives
    \[
    t_j=F^{-1}\left(\frac{j-\tfrac12}{n}\right).
    \]
Since $F$ is continuous and strictly increasing, it follows that
    \begin{align*}
    \int_{-1}^{1}f(s)\,d\lambda_n(s) & = \frac1n\sum_{j=1}^{J}
    \left[f\left(F^{-1}\left(\frac{j-\tfrac12}{n}\right)\right)+f\left(-F^{-1}\left(\frac{j-\tfrac12}{n}\right)\right)\right]\\
    & \longrightarrow \int_0^{1/4} \left(f(F^{-1}(u))+f(-F^{-1}(u))\right)\,du = \int_{-1}^{1} f(s)\,d\lambda(s),
    \end{align*}
as $J\to \infty$, where the limit follows from the midpoint Riemann sums and the last equality from the evenness of $\mu$. To see that the omitted mass tends to zero, observe that the $J$ midpoint terms on the positive side correspond to $J$ intervals of length $1/n$ in the distribution variable. Hence, the masses of the intervals add up to $J/n$. Since $\mu([0,1])=1/4$ and $n=4J+2$, the remaining mass on the positive side is $1/4-J/n=1/(2n)$. By the evenness of $\mu$, the same amount is omitted on the negative
side.

By the factorization of $P_n$, we have
    \begin{align}\label{eq:logfamily}
    \frac1n & \log|\widetilde P_n(1,\zeta)|\\
    & = \frac{1}{n} \log|\zeta^2-1|
    +\frac1n \sum_{j=1}^{J}
    \left(\log|\zeta^2-t_j^2|+\log|t_j^2\zeta^2-1|\right)\nonumber\\
    & = \frac1n\log|\zeta^2-1|
    +\frac1n\sum_{j=1}^{J}\left(
    \log|\zeta-t_j|+\log|\zeta+t_j|+\log|1-t_j\zeta|+\log|1+t_j\zeta|
    \right)\nonumber\\
    & = \frac1n\log|\zeta^2-1|
    +\int_{-1}^1\left(\log|\zeta-s|+\log|1-s\zeta|\right)
    \,d\lambda_n(s).\nonumber
    \end{align}
On the other hand, inverting the part of the integral in Proposition~\ref{prop:measure} over $|t|>1$ gives
    \begin{align*}
    \int_{-1}^{1} & \left(\log|\zeta-s|+\log|1-s\zeta|\right)\,d\lambda(s)\\
    & = \int_{-1}^{1}\log|\zeta-s|\,d\lambda(s)+\int_{-1}^{1}\log\left|\zeta-\frac1s\right|\,d\lambda(s)+\int_{-1}^{1}\log|s|\,d\lambda(s)\\
    & = \int_{|t|\leq1}\log|\zeta-t|\,d\mu(t)+\int_{|t|>1}\log|\zeta-t|\,d\mu(t)+\int_{-1}^{1}\log|s|\,d\lambda(s)\\
    & = V(\zeta)+\int_{-1}^{1}\log|s|\,d\lambda(s).
    \end{align*}
At $\zeta=i$, the function $s\mapsto\log|i-s|+\log|1-is|$ is continuous on $[-1,1]$. By weak convergence, \eqref{eq:logfamily} yields
    \begin{equation}\label{equ:limpol}
        \lim_{n\to\infty} \frac1n\log|\widetilde P_n(1,i)| = V(i)+\int\log|s|\,d\lambda(s) = \frac{2G}{\pi}+\int\log|s|\,d\lambda(s),
    \end{equation}
where the limit is taken over $n=4J+2$ as $J\to\infty$ and the last equality follows from Theorem~\ref{thm:cube} since $e^{V(i)}=e^{U_{\linf{2}}(z_2^*)}=e^{2G/\pi}$.

It is easy to see that $\|P_n\|=\max_{|t|\le1}|P_n(1,t)|$. Choose a subsequence along which $n^{-1}\log\|P_n\|$ converges to its upper limit. For each $n$ in this subsequence, choose $u_n\in[-1,1]$ such that $\|P_n\|=|P_n(1,u_n)|$. Passing to a further subsequence if necessary, we may assume that $u_n\to u\in[-1,1]$. Since $|u_n^2-1|\leq1$, the first term on the right-hand side of \eqref{eq:logfamily} is nonpositive at $\zeta=u_n$. Moreover, for each $M>0$, the function $(s,t)\mapsto
    \max\left\{\log|t-s|+\log|1-st|,-M\right\}$
is continuous on $[-1,1]^2$, so uniformly continuous on $[-1,1]^2$. Hence, by weak convergence and \eqref{eq:logfamily}, we obtain
    \begin{align*}
    \limsup_{n\to\infty}\frac1n\log\|P_n\|
    & \leq \lim_{M\to\infty} \lim_{n\to\infty}
    \int_{-1}^{1} \max\left\{\log|u_n-s|+\log|1-su_n|,-M\right\}\,d\lambda_n(s)\\
    & = \lim_{M\to\infty} \int_{-1}^{1} \max\left\{\log|u-s|+\log|1-su|,-M\right\}\,d\lambda(s)\\
    & = \int_{-1}^{1}
    \left(\log|u-s|+\log|1-su|\right)\,d\lambda(s)\\
    & = V(u)+\int_{-1}^{1} \log|s|\,d\lambda(s)\\
    & = \int_{-1}^{1} \log|s|\,d\lambda(s).
    \end{align*}
By \eqref{equ:limpol} and the latter inequality, we have
    \[
    \liminf_{n\to\infty} \frac1n\log\frac{|\widetilde P_n(1,i)|}{\|P_n\|} \geq \frac{2G}{\pi}.
    \]
The upper bound follows from Corollary~\ref{cor:square} since
$(1,i)$ belongs to the unit ball of the Taylor complexification of
$\linf{2}$. This completes the proof.
\end{proof}

%%%%%%%%%%%%%%%%%%%%%%%%%%%%%
%%%%%%%%%%%%%%%%%%%%%%%%%%%%%
%%%%%%%%%%%%%%%%%%%%%%%%%%%%%
%%%%%%%%%%%%%%%%%%%%%%%%%%%%%
%%%%%%%%%%%%%%%%%%%%%%%%%%%%%

\section{Constants of analyticity}\label{sec:analyticity}

In this section, using Theorem~\ref{thm:point} and the results of Section~\ref{sec:Bochnak}, we express the constant of analyticity
in terms of $B_2(E)$. This yields an optimal universal lower bound
and a characterization of the spaces for which it is attained.

\begin{theorem}\label{thm:analyticity}
    For every nonzero real Banach space $E$, we have
    \begin{equation}\label{eq:analyticity}
        \calA(E)=\frac1{B_2(E)}.
    \end{equation}
    In particular,
    \begin{equation}\label{eq:analyticity-bounds}
    0.7893 \approx \sqrt2 e^{-2G/\pi} \leq \calA(E) \leq 1.
    \end{equation}
    Moreover, equality in the lower bound holds if and only if $E$ contains almost isometric copies of $\ell_1^2$, whereas equality in the upper bound holds if and only if $E$ is a Hilbert space.
\end{theorem}

\begin{proof}
By \eqref{eq:hom} and \eqref{eq:Bochnak-restricted}, note that
\begin{equation}\label{eq:analyticity-restricted}
    B_2(E)=\sup\left\{e^{U_E(a+\lambda u)}\colon a,u\in E,\ \|a\|+\|u\|\leq1,\ \lambda\in\T\right\}.
\end{equation}
Indeed, on the one hand, each point in \eqref{eq:Bochnak-restricted} for $d=2$ can be written as $e^{i\theta_1}(a+\lambda u)$, with $a=ru_1$ and $u=(1-r)u_2$ satisfy $\|a\|+\|u\|\leq1$ and $\lambda=e^{i(\theta_2-\theta_1)}\in \T$. Conversely, if $0<\|a\|+\|u\|\leq1$, then
    \[
    a+\lambda u = (\|a\|+\|u\|)\left(\frac{\|a\|}{\|a\|+\|u\|}\frac{a}{\|a\|}
    +\lambda\frac{\|u\|}{\|a\|+\|u\|}\frac{u}{\|u\|}
    \right),
    \]
which is $\|a\|+\|u\|\leq1$ times a point as in \eqref{eq:Bochnak-restricted} (if $a=0$ or $u=0$, the corresponding term is omitted), so \eqref{eq:hom} gives $e^{U_E(a+\lambda u)}\leq B_2(E)$. The case $a=u=0$ is immediate.
    
Hence, for every $P\in\Pol({}^nE)$, $a,u\in E$ and $\zeta\in\C$, we obtain by Theorem~\ref{thm:point} and \eqref{eq:hom} that
    \begin{equation}\label{eq:analyticity-polynomial}
    |\tP(a+\zeta u)|\leq\|P\| e^{nU_E(a+\zeta u)}\leq\|P\|B_2(E)^n\left(\|a\|+|\zeta|\|u\|\right)^n.
    \end{equation}

We will first show that $\calA(E)\geq1/B_2(E)$. Let $f=\sum_{n=0}^\infty P_n$ be a power series about the origin with $R(f,0)=1$. Fix $a\in E$ with $\|a\|<1/B_2(E)$ and take
    \begin{equation}\label{equ:choicer}
        0<r<\frac{1}{B_2(E)}-\|a\|
    \end{equation}
For each $u\in B_E$ and $\zeta\in \C$ with $|\zeta|\leq r$, \eqref{eq:analyticity-polynomial} gives
    \[
    |\widetilde{P_n}(a+\zeta u)|\leq\|P_n\|B_2(E)^n(\|a\|+r)^n.
    \]
By \eqref{equ:choicer} and $R(f,0)=1$, we have that the series
    $$
    C_r := \sum_{n=0}^\infty \|P_n\|B_2(E)^n(\|a\|+r)^n
    $$
converges. Thus, $\sum_{n=0}^\infty\widetilde{P_n}(a+\zeta u)$ converges uniformly for $u\in B_E$ and $\zeta \in \C$ with $|\zeta|\leq r$.

For each $n\in\N\cup\{0\}$, let $L_n$ denote the polar of $P_n$, that is, the symmetric $n$-linear form associated with $P_n$. By the multilinear formula, we have
    \[
    \widetilde{P_n}(a+\zeta u)
    =\sum_{k=0}^n\binom{n}{k}
    L_n(a^{n-k},u^k)\zeta^k.
    \]
For each $k\in\N\cup\{0\}$, let $P_{n,k}^a(u)$ denote the coefficient of $\zeta^k$ in the latter expansion, and set $P_{n,k}^a:=0$ if $k>n$. Thus, for $0\leq k\leq n$, we obtain
    \[
    P_{n,k}^a(u) = \binom{n}{k}L_n(a^{n-k},u^k),
    \]
so $P_{n,k}^a\in\Pol({}^kE)$. Now, by Cauchy's estimates, it yields
    \[
    \left\|P_{n,k}^a\right\|\leq \frac{\|P_n\|B_2(E)^n(\|a\|+r)^n}{r^k}
    \]
on the disk centered at $0$ of radius $r$ in $\C$.

It follows that, for every $k\in\N\cup\{0\}$, the series $Q_k:=\sum_{n=k}^\infty P_{n,k}^a$ converges in $\Pol({}^kE)$ and $\|Q_k\|\leq C_r/r^k$. In particular, if $0<s<r$, then
    \[
    \sum_{k=0}^\infty \sum_{n=k}^\infty\left\|P_{n,k}^a\right\|s^k \leq C_r \sum_{k=0}^\infty \left(\frac{s}{r}\right)^k < \infty.
    \]
Therefore, rearranging the absolutely convergent double series yields $f(a+x)=\sum_{k=0}^\infty Q_k(x)$ for every $\|x\|\leq s$. Hence, this is the Taylor series of $f$ at $a$ and $R(f,a)\geq r$. As $r$ can be chosen arbitrarily close to $1/B_2(E)-\|a\|$, we conclude that
    \[
    R(f,a)\geq\frac{1}{B_2(E)}-\|a\|.
    \]
On the other hand, if $1/B_2(E)\leq\|a\|<1$, we trivially have $\|a\|+R(f,a)\geq1/B_2(E)$. Therefore, $R_{\mathrm A}(f,0)\geq1/B_2(E)$, which proves 
    $$
    \calA(E) \geq \frac{1}{B_2(E)}.
    $$

Let us now prove the reverse inequality. If $B_2(E)=1$, the result is immediate, so assume otherwise, i.e., $B_2(E)>1$. Fix $0<\eps<B_2(E)-1$. By Theorem~\ref{thm:point} and \eqref{eq:analyticity-restricted}, there exist $a,u\in E$ with $\|a\|+\|u\|\leq1$, $\lambda\in\T$ and $P\in\Pol({}^nE)$ with $\|P\|=1$ for some $n\in\N$ such that
    \[
    q:=|\tP(a+\lambda u)|^{1/n}>B_2(E)-\eps>1.
    \]
In particular, $u\ne0$ since otherwise it is easy to see that $q$ would be less or equal than 1. Let $w:=q^{-n}\tP(a+\lambda u)\in\T$ and consider the rational function
    \[
    F(s):=\frac1{1-2\re(w)s+s^2}=\frac1{(1-ws)(1-\overline w s)}.
    \]
The Taylor series $F(s)=\sum_{k=0}^\infty b_ks^k$ about the origin has real coefficients and radius of convergence one, since its poles are $w$ and $\overline w$. In particular, $\limsup_{k\to\infty}|b_k|^{1/k}=1$. Now put $f:=F\circ P$ on the open unit ball of $E$. Since $\|P^k\|=1$ for every $k\in\N$, the expansion
    \[
    f(x)=\sum_{k=0}^\infty b_k P(x)^k
    \]
is a power series about the origin whose nonzero homogeneous terms have distinct degrees $nk$, and its radius of uniform convergence is exactly one since
    \[
    \limsup_{k\to\infty}\|b_k P^k\|^{1/(nk)}=\limsup_{k\to\infty}|b_k|^{1/(nk)}=1.
    \]

Consider the complex variable function given by
    \[
    g(\zeta):=F\left(\tP\left(\frac aq+\zeta\frac u{\|u\|}\right)\right).
    \]
This is a rational function that is analytic near the origin since $\|a/q\|<1$. Moreover, by homogeneity of $\tP$, we obtain
    \[
    \tP\left(\frac aq+\frac{\lambda\|u\|}{q}\frac u{\|u\|}\right)=q^{-n}\tP(a+\lambda u)=w.
    \]
Thus, notice that $g$ has a pole at $\lambda\|u\|/q$. Since $g$ agrees with $s\mapsto f(a/q+su/\|u\|)$ for real $s$ sufficiently close to zero, its Taylor series at zero is obtained by restricting the Taylor series of $f$ at $a/q$ to the direction $u/\|u\|$. If the latter series converges uniformly on $rB_E$ for some $r>0$, then the restricted series converges for every real $s\in[-r,r]$. Thus, its radius of convergence is at least $r$. Since $g$ has a pole at $\lambda\|u\|/q$, its Taylor series has radius of convergence at most $\|u\|/q$. Taking the supremum over all such $r$, we obtain
    \[
    R\left(f,\frac{a}{q}\right)\leq\frac{\|u\|}{q}.
    \]
Thus, we obtain
    \[
    \calA(E)\leq R_{\mathrm A}(f,0)\leq\frac{\|a\|}{q}+R\left(f,\frac{a}{q}\right)\leq\frac{\|a\|+\|u\|}{q}\leq\frac1q<\frac1{B_2(E)-\eps}.
    \]
Letting $\eps\to0^+$ proves 
    $$
    \calA(E) \leq \frac{1}{B_2(E)},
    $$
and concludes the proof of \eqref{eq:analyticity}.

Finally, $1\leq B_2(E)\leq\gamma_2=e^{2G/\pi}/\sqrt2$ by Lemma~\ref{lem:Bochnak-angles} and Corollary~\ref{cor:Bochnak-square}. Hence, \eqref{eq:analyticity-bounds} follows from \eqref{eq:analyticity}. The two equality cases are a consequence of Remark~\ref{rem:Bochnak-j2} and Theorem~\ref{thm:Bochnak-Hilbert}, respectively.
\end{proof}

As a consequence of the latter theorem, we obtain the exact value of the constant of analyticity for the following classical spaces. In particular, it gives the exact value of $\calA(\ell_1^2)$, refining the estimates in~\cite[Theorem~2.1]{Rodriguez-anal}.

\begin{corollary}\label{cor:analyticity-classical}
    For every $d\in \N\setminus \{1\}$, we have
    \[
    \calA(\ell_1^d) = \calA(\linf{d}) = \calA(\ell_1) = \calA(\ell_\infty) = \calA(c_0) = \sqrt2 e^{-2G/\pi}.
    \]
\end{corollary}

\begin{proof}
    Since each of these spaces contains an isometric copy of $\ell_1^2$, the result follows by Theorem~\ref{thm:analyticity}.
\end{proof}

\begin{remark}\label{rem:analyticity-planes}
Theorem~\ref{thm:analyticity} also shows that the constant of analyticity is determined by subspaces of dimension at most two. Moreover, it allows us to compare the constant with the reciprocal of the Bochnak complexification constant. Indeed, since $U_E$ restricted to the complexification of a real subspace $L\subseteq E$ coincides with $U_L$, it follows from \eqref{eq:Bochnak-restricted} that
    \[
    B_2(E)=\sup\left\{B_2(L)\colon L\subseteq E,\ 1\leq\dim L\leq2\right\}.
    \]
By Theorem~\ref{thm:analyticity}, we have
    \[
    \calA(E)=\inf\left\{\calA(L)\colon L\subseteq E,\ 1\leq\dim L\leq2\right\}.
    \]
On the other hand, the inequality $B_2(E)\leq\cb(E)$ gives $\calA(E)\geq1/\cb(E)$. This inequality may be strict. Indeed, for $E\in \{\ell_1^d,\linf{d}\}$ with $d\geq3$, Theorem~\ref{thm:bochnak} and Corollary~\ref{cor:analyticity-classical} give
    \[
    \frac1{\cb(E)}=\frac1{\gamma_d}<\frac1{\gamma_2}=\calA(E),
    \]
where we used the strict monotonicity of $(\gamma_d)_{d=1}^\infty$ from Lemma~\ref{lem:Bochnak-angles}.
\end{remark}

\begin{remark}
The constant of analyticity does not change if one considers power series taking values in an arbitrary fixed nonzero real Banach space $Y$. Indeed, for a continuous $n$-homogeneous polynomial $P\colon E\to Y$, applying \eqref{eq:analyticity-polynomial} and the subsequent Cauchy estimates to $y^*\circ P$ for every $y^*\in B_{Y^*}$ gives the same estimate for the norm of the coefficients $P_{n,k}^a$. Hence, the lower bound $1/B_2(E)$ remains valid for $Y$-valued power series. Conversely, multiplying the real-valued power series constructed in the proof of Theorem~\ref{thm:analyticity} by a fixed vector in $S_Y$ preserves both radii, giving the reverse inequality.
\end{remark}

%%%%%%%%%%%%%%%%%%%%%%%%%%%%%
%%%%%%%%%%%%%%%%%%%%%%%%%%%%%
%%%%%%%%%%%%%%%%%%%%%%%%%%%%%
%%%%%%%%%%%%%%%%%%%%%%%%%%%%%
%%%%%%%%%%%%%%%%%%%%%%%%%%%%%

\section*{AI Declaration}
The authors used ChatGPT-6.1 Terra (OpenAI) and Claude Fable 5.2 (Anthropic) for language editing, manuscript organization and literature search. Figures~\ref{fig:Bochnak-geometric} and~\ref{fig:Bochnak-vertex} were obtained using Claude Fable 5.2 (Anthropic), and Figures~\ref{fig:Clausen}, \ref{fig:slice} and~\ref{fig:mu} and the script \texttt{verify\_bochnak\_bounds.py} accompanying Lemma~\ref{dim:near} using Claude Opus 5.5 (Anthropic).

The first mathematical result obtained by the authors was Corollary~\ref{cor:square} and the last part of Proposition~\ref{rem:Bochnak-ratio} using Claude Opus 5.5 (Anthropic). The authors then used Claude Fable 5.2 (Anthropic) to arrive at nearly the current results of Section~\ref{sec:point}, together with weaker versions of the results in the subsequent sections. However, the proofs it provided for Section~\ref{sec:point}, on which the remaining results depend, were seriously flawed. This applies in particular to Lemma~\ref{lem:psh}, which is essential for the main result of the paper, Theorem~\ref{thm:point}. Nonetheless, the authors noted that the underlying idea was salvageable, and used ChatGPT-6.3 Astra (OpenAI) to build on it. Through iterative conversations with ChatGPT-6.3 Astra (OpenAI), the authors obtained the results presented in this paper. In Sections~\ref{sec:point}, \ref{sec:cubes}, \ref{sec:BH} and \ref{sec:analyticity}, the authors used ChatGPT-6.1 Terra (OpenAI), and in Section~\ref{sec:Bochnak}, Claude Fable 5.2 (Anthropic), to fill in the remaining nontrivial parts and to carry out the more tedious calculations.

All the remarks presented in this paper have been developed by the authors, only using Claude Opus 5.5 (Anthropic) and ChatGPT-6.2 Sol (OpenAI) for language editing.

The authors have reviewed all mathematical arguments and take full responsibility for the content of this paper.

%%%%%%%%%%%%%%%%%%%%%%%%%%%%%
%%%%%%%%%%%%%%%%%%%%%%%%%%%%%
%%%%%%%%%%%%%%%%%%%%%%%%%%%%%
%%%%%%%%%%%%%%%%%%%%%%%%%%%%%
%%%%%%%%%%%%%%%%%%%%%%%%%%%%%


\begin{thebibliography}{99}
    
    \bibitem{AO}
    \textsc{A.~Alexiewicz, and W.~Orlicz}, \emph{Analytic operations in real Banach spaces}, Studia Math. \textbf{14} (1953), 57--78. DOI \href{https://doi.org/10.4064/sm-14-1-57-78}{10.4064/sm-14-1-57-78}.

    \bibitem{Banach}
    \textsc{S.~Banach}, \emph{\"Uber homogene Polynome in $(L^2)$}, Studia Math. \textbf{7} (1938), 36--44. DOI \href{https://doi.org/10.4064/sm-7-1-36-44}{10.4064/sm-7-1-36-44}.

    \bibitem{Baran}
    \textsc{M.~Baran}, \emph{Homogeneous extremal function for a ball in $\R^2$}, Ann. Polon. Math. \textbf{71} (1999), no.~2, 141--150. DOI \href{https://doi.org/10.4064/ap-71-2-141-150}{10.4064/ap-71-2-141-150}.
    
    \bibitem{BK}
    \textsc{G.~Bianchi, and M.~Kelly}, \emph{A Fourier analytic proof of the Blaschke--Santal\'o inequality}, Proc. Amer. Math. Soc. \textbf{143} (2015), no.~11, 4901--4912. DOI \href{https://doi.org/10.1090/proc/12785}{10.1090/proc/12785}.

    \bibitem{Bochnak}
    \textsc{J.~Bochnak}, \emph{Analytic functions in Banach spaces}, Studia Math. \textbf{35} (1970), 273--292. DOI \href{https://doi.org/10.4064/sm-35-3-273-292}{10.4064/sm-35-3-273-292}.

    \bibitem{BochnakSiciak}
    \textsc{J.~Bochnak, and J.~Siciak}, \emph{Polynomials and multilinear mappings in topological vector spaces}, Studia Math. \textbf{39} (1971), 59--76. DOI \href{https://doi.org/10.4064/sm-39-1-59-76}{10.4064/sm-39-1-59-76}.

    \bibitem{BH}
    \textsc{H.~F.~Bohnenblust, and E.~Hille}, \emph{On the absolute convergence of Dirichlet series}, Ann. of Math. (2) \textbf{32} (1931), no.~3, 600--622. DOI \href{https://doi.org/10.2307/1968255}{10.2307/1968255}.
    
    \bibitem{BRS}
    \textsc{C.~Boyd, R.~A.~Ryan, and N.~Snigireva}, \emph{Radius of analyticity of analytic functions on Banach spaces}, J. Math. Anal. Appl. \textbf{463} (2018), no.~1, 40--49. DOI \href{https://doi.org/10.1016/j.jmaa.2018.03.004}{10.1016/j.jmaa.2018.03.004}.

    \bibitem{CJMPS}
    \textsc{J.~R.~Campos, P.~Jim\'enez-Rodr\'iguez, G.~A.~Mu\~noz-Fern\'andez, D.~Pellegrino, and J.~B.~Seoane-Sep\'ulveda}, \emph{On the real polynomial Bohnenblust--Hille inequality}, Linear Algebra Appl. \textbf{465} (2015), 391--400. DOI \href{https://doi.org/10.1016/j.laa.2014.09.040}{10.1016/j.laa.2014.09.040}.

    \bibitem{Chae}
    \textsc{S.~B.~Chae}, \emph{Holomorphy and Calculus in Normed Spaces}, Pure and Applied Mathematics 92, Marcel Dekker, 1985. DOI \href{https://doi.org/10.1201/9781003065296}{10.1201/9781003065296}.

    \bibitem{DFOOS}
    \textsc{A.~Defant, L.~Frerick, J.~Ortega-Cerd\`a, M.~Ouna\"ies, and K.~Seip}, \emph{The Bohnenblust--Hille inequality for homogeneous polynomials is hypercontractive}, Ann. of Math. (2) \textbf{174} (2011), no.~1, 485--497. DOI \href{https://doi.org/10.4007/annals.2011.174.1.13}{10.4007/annals.2011.174.1.13}.

    \bibitem{DGR}
    \textsc{V.~Dimant, D.~Galicer, and J.~T.~Rodr\'iguez}, \emph{The polarization constant of finite dimensional complex spaces is one}, Math. Proc. Cambridge Philos. Soc. \textbf{172} (2022), no.~1, 105--123. DOI \href{https://doi.org/10.1017/S030500412100013X}{10.1017/S030500412100013X}.

    \bibitem{FM}
    \textsc{J.~Ferrera, and G.~A.~Mu\~noz}, \emph{A characterization of real Hilbert spaces using the Bochnak complexification norm}, Arch. Math. (Basel) \textbf{80} (2003), no.~4, 384--392. DOI \href{https://doi.org/10.1007/s00013-003-0471-3}{10.1007/s00013-003-0471-3}.
    
    \bibitem{FP}
    \textsc{P. Fili, and C. Petsche}, \emph{Energy integrals over local fields and global height bounds}, Int. Math. Res. Not. IMRN (2015), no. 5, 1278--1294. DOI \href{https://doi.org/10.1093/imrn/rnt250}{10.1093/imrn/rnt250}.

    \bibitem{Firey}
    \textsc{W.~J.~Firey}, \emph{Shapes of worn stones}, Mathematika \textbf{21} (1974), no.~1, 1--11. DOI \href{https://doi.org/10.1112/S0025579300005714}{10.1112/S0025579300005714}.

    \bibitem{GuanNi}
    \textsc{P.~Guan, and L.~Ni}, \emph{Entropy and a convergence theorem for Gauss curvature flow in high dimension}, J. Eur. Math. Soc. (JEMS) \textbf{19} (2017), no.~12, 3735--3761. DOI \href{https://doi.org/10.4171/JEMS/752}{10.4171/JEMS/752}.

    \bibitem{HJ}
    \textsc{P. H\'ajek, and M. Johanis}, \emph{Smooth Analysis in Banach Spaces}, De Gruyter Series in Nonlinear Analysis and Applications 19, De Gruyter, Berlin, 2014. DOI \href{https://doi.org/10.1515/9783110258998}{10.1515/9783110258998}.

    \bibitem{HLP}
    \textsc{G.~H.~Hardy, J.~E.~Littlewood, and G.~P\'olya}, \emph{Inequalities}, 2nd ed., Cambridge University Press, Cambridge, 1952.
    
    \bibitem{James72}
    \textsc{R.~C.~James}, \emph{Some self-dual properties of normed linear spaces}, in: Symposium on Infinite-Dimensional Topology (Baton Rouge, 1967), Ann. of Math. Studies \textbf{69}, Princeton Univ. Press, Princeton, 1972, 159--175.
    
    \bibitem{JMMS}
    \textsc{P.~Jim\'enez-Rodr\'iguez, G.~A.~Mu\~noz-Fern\'andez, M.~Murillo-Arcila,
    and J.~B.~Seoane-Sep\'ulveda},
    \emph{Sharp values for the constants in the polynomial Bohnenblust--Hille inequality}, Linear Multilinear Algebra \textbf{64} (2016), no.~9, 1731--1749. DOI \href{https://doi.org/10.1080/03081087.2015.1115810}{10.1080/03081087.2015.1115810}.

    \bibitem{JoosLangi}
    \textsc{A.~Jo\'os, and Z.~L\'angi}, \emph{Isoperimetric problems for zonotopes}, Mathematika \textbf{69} (2023), no.~2, 508--534. DOI \href{https://doi.org/10.1112/mtk.12191}{10.1112/mtk.12191}.

    \bibitem{K}
    \textsc{M.~Klimek}, \emph{Pluripotential Theory}, Oxford University Press, Oxford, 1991.
    
    \bibitem{Lewin}
    \textsc{L.~Lewin}, \emph{Polylogarithms and Associated Functions},
    North-Holland, New York, 1981.
    
    \bibitem{LT}
    \textsc{J.~Lindenstrauss, and L.~Tzafriri}, \emph{Classical Banach Spaces I}, Springer, Berlin, 1977. DOI \href{https://doi.org/10.1007/978-3-662-53294-2}{10.1007/978-3-662-53294-2}.

    \bibitem{MST}
    \textsc{G.~Mu\~noz, Y.~Sarantopoulos, and A.~Tonge}, \emph{Complexifications of real Banach spaces, polynomials and multilinear maps}, Studia Math. \textbf{134} (1999), no.~1, 1--33. DOI \href{https://doi.org/10.4064/sm-134-1-1-33}{10.4064/sm-134-1-1-33}.

    \bibitem{Nguyen}
    \textsc{T.~Nguyen}, \emph{A lower bound on the radius of analyticity of a power series in a real Banach space}, Studia Math. \textbf{191} (2009), 171--179. DOI \href{https://doi.org/10.4064/sm191-2-5}{10.4064/sm191-2-5}.

    \bibitem{PS}
    \textsc{M. K. Papadiamantis, and Y. Sarantopoulos}, \emph{Radius of analyticity of a power series on real Banach spaces}, J. Math. Anal. Appl. \textbf{434} (2016), no. 2, 1281--1289. DOI \href{https://doi.org/10.1016/j.jmaa.2015.09.067}{10.1016/j.jmaa.2015.09.067}.
    
    \bibitem{Ransford}
    \textsc{T.~Ransford}, \emph{Potential Theory in the Complex Plane}, London Math. Soc. Student Texts 28, Cambridge University Press, Cambridge, 1995. DOI \href{https://doi.org/10.1017/CBO9780511623776}{10.1017/CBO9780511623776}.

    \bibitem{RT}
    \textsc{A. Raposo Jr., and K. B. Teixeira}, \emph{On real-valued homogeneous polynomials with many variables}, Proc. Amer. Math. Soc. \textbf{151} (2023), no. 8, 3529--3533. DOI \href{https://doi.org/10.1090/proc/16406}{10.1090/proc/16406}.
    
    \bibitem{Rodriguez-anal}
    \textsc{J.~T.~Rodr\'iguez}, \emph{A $2$-dimensional real Banach space with constant of analyticity less than one}, J. Math. Anal. Appl. \textbf{541} (2025), no.~1, Paper No.~128718. DOI \href{https://doi.org/10.1016/j.jmaa.2024.128718}{10.1016/j.jmaa.2024.128718}.
    
    \bibitem{Rodriguez}
    \textsc{J.~T.~Rodr\'iguez}, \emph{On the norm of the complexification of polynomials}, Studia Math. \textbf{282} (2025), no.~1, 1--23. DOI \href{https://doi.org/10.4064/sm230615-15-4}{10.4064/sm230615-15-4}.

    \bibitem{Schneider}
    \textsc{R.~Schneider}, \emph{Convex Bodies: The Brunn--Minkowski Theory}, 2nd expanded ed., Encyclopedia of Mathematics and its Applications 151, Cambridge University Press, Cambridge, 2014. DOI \href{https://doi.org/10.1017/CBO9781139003858}{10.1017/CBO9781139003858}.
    
    \bibitem{Siciak}
    \textsc{J.~Siciak}, \emph{Extremal plurisubharmonic functions in $\C^N$}, Ann. Polon. Math. \textbf{39} (1981), 175--211. DOI \href{https://doi.org/10.4064/ap-39-1-175-211}{10.4064/ap-39-1-175-211}.
    
    \bibitem{Taylor}
    \textsc{A.~E.~Taylor}, \emph{Additions to the theory of polynomials in normed linear spaces}, T\^ohoku Math. J. \textbf{44} (1938), 302--318.

    \bibitem{Wenzel}
    \textsc{J.~Wenzel}, \emph{Superreflexivity and $J$-convexity of Banach spaces}, Acta Math. Univ. Comenian. (N.S.) \textbf{66} (1997), no.~1, 135--147.
    
\end{thebibliography}
\end{document}